\documentclass[11pt,a4paper]{article}

\usepackage[utf8]{inputenc}
\usepackage[T1]{fontenc}
\usepackage{lmodern}
\usepackage[english]{babel}
\usepackage[dvipsnames]{xcolor}
\usepackage{tikz}
\usetikzlibrary{arrows.meta,positioning,calc,fit,shapes.geometric,patterns}
\usepackage{pgfplots}
\pgfplotsset{compat=1.18}
\usepgfplotslibrary{groupplots}
\definecolor{starpBlue}{HTML}{245B83}
\definecolor{starpOrange}{HTML}{CE7837}
\definecolor{starpTeal}{HTML}{258A83}

\usepackage[a4paper,margin=1in]{geometry}
\usepackage{setspace}
\usepackage{threeparttable}

\usepackage{amsmath,amssymb,amsthm}

\usepackage{graphicx}
\usepackage{booktabs}
\usepackage{multirow}
\usepackage{threeparttable}
\usepackage{subcaption}
\usepackage{float}
\usetikzlibrary{patterns.meta}

\usepackage[ruled,linesnumbered,vlined]{algorithm2e}

\usepackage[colorlinks=true,linkcolor=blue,citecolor=blue,urlcolor=blue]{hyperref}
\usepackage[nameinlink,capitalize,noabbrev]{cleveref}
\usepackage{natbib}
\crefalias{equation}{equation}
\crefname{equation}{constraint}{constraints}
\Crefname{equation}{Constraint}{Constraints}
\creflabelformat{constraint}{#2\textup{(#1)}#3} 
\crefname{equation}{equation}{equations}
\Crefname{equation}{Equation}{Equations}
\crefname{Proposition}{Proposition}{Propositions}
\usepackage{pdflscape}
\usepackage{etoolbox}
\usepackage{pifont}
\usepackage{rotating}
\usepackage{placeins}
\usepackage{array}
\usepackage{tabularx}
\AtBeginEnvironment{thebibliography}{\small\setstretch{1.0}}

\theoremstyle{plain}

\newtheorem{proposition}{Proposition}

\newtheorem{lemma}{Lemma}

\theoremstyle{definition}

\theoremstyle{remark}

\SetKwComment{Comment}{// }{}

\title{\Large Integrated Shunting Task Assignment, Sequencing, and Routing in Railway Marshalling Yards: A Branch-Price-and-Cut Approach}

\author{%
Peiran Han$^{1,2}$, Lingyun Meng$^{1,2,*}$, Xiaojie Luan$^{1,2}$,
Jianrui Miao$^{1,2}$,\\
Zhengwen Liao$^{1,2}$, Ranfei Zheng$^{1,2}$, Andrea D'Ariano$^{3}$\\[1em]
\small $^{1}$\,Beijing Key Laboratory of Infrastructure Adaptation and\\
\small Intelligent Coordinated Operations for Regional Rail Transport Networks,\\
\small Beijing Jiaotong University,\\
\small No.~3 Shangyuancun, Haidian District, Beijing 100044, China\\[0.5em]
\small $^{2}$\,School of Traffic and Transportation, Beijing Jiaotong University,\\
\small No.~3 Shangyuancun, Haidian District, Beijing 100044, China\\[0.5em]
\small $^{3}$\,Department of Civil, Computer Science and Aeronautical Technologies Engineering,\\
\small Roma Tre University, Via Vito Volterra 62, 00146 Rome, Italy\\[0.5em]
\small $^{*}$\,Corresponding author. Email:
\href{mailto:lym@bjtu.edu.cn}{\nolinkurl{lym@bjtu.edu.cn}}%
}

\date{}

\begin{document}

\onehalfspacing

\crefname{equation}{constraint}{constraints}
\Crefname{equation}{Constraint}{Constraints}
\maketitle

\begin{abstract}
In Chinese railway marshalling yards, three-hour stage plans specify preliminary locomotive assignments, while detailed movement instructions are typically issued 10--20 minutes before execution. Assignments and service sequences determine repositioning movements, and competition for shared
track circuits can force locomotives to wait, delaying later services and making planned duties infeasible. Microscopic yard-routing studies typically take locomotive assignments and service sequences as given. We jointly optimize these decisions with microscopic routes and movement times within a stage plan to minimize total locomotive operating time.

We formulate an arc-based mixed-integer program (MIP) on a time-expanded network and an equivalent path-based formulation with complete locomotive schedules as columns, solved by branch-price-and-cut (BPC) with rounded resource cuts. A label-setting pricing algorithm selects and sequences requests while routing and timing movements under route locking and sectional release. Our dominance conditions account for both locks that can
constrain later movements and past circuit occupation that can affect reduced costs through rounded resource cuts even after release.

On 15 instances from one large marshalling yard, BPC finds feasible schedules for all, whereas the MIP does so for 13. On these 13, the mean time to the first feasible solution is \(205\)~s for BPC versus \(3{,}171\)~s for the MIP, and BPC matches all nine optimal objective values the MIP certifies. In four comparisons on two instances, the best schedules found with fixed assignments or fixed service priorities have operating times \(3.85\%\)--\(27.87\%\) higher than the best integrated
schedules.
\end{abstract}

\begin{quote}
\end{quote}


\section{Introduction}
\label{sec:intro}

Marshalling yards consolidate rail freight flows by receiving inbound trains, disassembling and sorting railcars, and assembling outbound trains \citep{Bohlin2016}. These operations take place across receiving, classification, and departure yards, and are supported by yard locomotives, line locomotive movements, and depot-related activities \citep{Scheffler2020,Bosi2023}. 

Marshalling-yard planning typically follows a rolling horizon process. A stage plan specifies the main tasks and receiving/departure track use, including train makeup \citep{HAN2025partb,Zhang2026} and classification operations \citep{Zhang2024}. In Chinese yards, the stage plans typically cover three hours and provide preliminary locomotive assignments and broad service windows, without fully resolving microscopic route conflicts. Detailed routes are selected only 10--20 minutes before execution. During execution, updated information on task progress often requires revisions to these assignments. Dispatchers therefore coordinate task allocation with detailed route selection.

Assignment and sequencing determine which locomotive must reach each pickup location and the repositioning movements between requests, while route choice and timing determine whether those connections are feasible and when shared circuits are available. For example, equal nominal workloads can require different repositioning movements or bring two locomotives to a shared throat at overlapping times. With fixed assignments and service order, routing optimizes paths and waiting for the prescribed duties. Joint optimization also compares alternative assignments and service orders through the costs of their complete, executable schedules.

Existing yard-planning studies address classification, railcar connections, and task scheduling \citep{Bohlin2016,Boysen2015,Ruf2021}. The closest microscopic routing studies jointly optimize routes and times for duties whose yard-engine assignments and prescribed service precedences come from upstream plans \citep{Zhao2024,xiang2026}. We bring compatible locomotive--request assignment and service sequencing into that microscopic decision layer within a given stage-plan context, taking train makeup and traffic associations as inputs to the computational study. We call this the integrated shunting task assignment, sequencing, and routing problem (STARP).

Because assignment and sequencing must be evaluated through their microscopic execution, we represent complete feasible locomotive schedules as columns in a branch-price-and-cut (BPC) framework. Each column specifies the served requests, their order, routes, and timing, together with the operating-time contribution and circuit--time occupation. The master selects one schedule per locomotive to cover requests and respect shared-resource capacities. The number of candidate schedules grows combinatorially with the request subsets, service orders, route chains, and start times. Pricing generates improving schedules under the current master duals.

Under route locking and sectional release (RLSR), circuits locked by an earlier movement can constrain subsequent movements until they are released. Once released, an occupation ceases to restrict future movements but may still affect active cut coefficients and the reduced cost of a completed schedule. We develop sufficient dominance conditions that compare partial duties through the occupation affecting future feasibility, while retaining the historical information required by active cuts and node restrictions to preserve improving continuations.

The main contributions of this paper are threefold:
\begin{itemize}
    \item \textbf{Integrated shunting task assignment, sequencing and microscopic routing.}
    We formulate STARP to jointly optimize compatible locomotive--request assignments, service sequences, and microscopic routing and timing within a given stage-plan context. Assignment and sequencing induce repositioning requirements, while microscopic execution determines the feasibility and operating costs of the resulting schedules under route locking and sectional release (RLSR). We establish the equivalence of the arc-based and schedule-column formulations.

    \item \textbf{Schedule pricing and conflict-guided cuts.} 
    We generate complete locomotive schedules by selecting and sequencing requests and constructing the associated timed service and repositioning movements under interlocking constraints. We use violated path cliques to identify circuit--time cells for rounded resource cuts. Pricing updates rounded-cut coefficients during label extension and evaluates retained path-clique coefficients on complete schedules. The dominance conditions distinguish occupation that can constrain future movements from occupation history that can affect reduced costs through active cuts.

    \item \textbf{Operational implications for yard planning.}
    The operating cost of assigning a request depends on how it fits into the locomotive's duty, including the empty approach to pickup and the connection after delivery. In our policy comparisons, accounting for these connections when choosing assignments and service sequences yields lower operating times, even when routes and movement times are optimized under each policy.
\end{itemize}

The remainder of this paper is organized as follows. \Cref{sec:review} reviews the related literature. \Cref{sec: problem statement} presents the problem statement, and \Cref{sec:formulation} gives the mathematical formulation. \Cref{sec:algo} introduces the solution algorithm. \Cref{sec:case study} presents the computational study, followed by concluding remarks and future directions in \Cref{sec:conclusion}.

\section{Literature}
\label{sec:review}

Microscopic railway routing represents how movements occupy shared infrastructure, while freight-yard planning determines the tasks and duties that generate those movements. Vehicle-routing and multi-agent methods provide schedule decompositions and conflict-coordination techniques relevant to their joint optimization. We review these streams to distinguish models with prescribed duties from those that optimize assignment and sequencing, and to identify the resource and pricing states needed when those decisions are combined in STARP.

\subsection{Train routing in passenger railway stations}
\label{subsec: passenger_reveiew}

Microscopic station-routing research represents movements through switches, track sections, and platforms and prevents simultaneous use of incompatible infrastructure. Early route-setting and platforming models use route-pair incompatibilities and set-packing formulations \citep{Zwaneveld1996,Zwaneveld2001,Caprara2011}. Other formulations describe conflicts through resource-occupation intervals or pairwise precedence relations, including constraint-programming, alternative-graph, and mixed-integer models \citep{Rodriguez2007,DAriano2008,Corman2009,Caimi2012}. Set-packing and branch-and-price have also been used to select conflict-free train paths at junctions \citep{Lusby2013}. \citet{Makik2025TS} formulate conflict cliques over complete train paths and use column generation with MIP pricing to account for clique membership. Alternative routes are generated or enumerated for each movement, and the optimization model coordinates their occupation of shared infrastructure. Fully disaggregated models explicitly represent route locking and temporal interaction. Using macro- and mesoscopic representations, rolling-horizon solution, and multi-resolution schemes reduces the number of route and conflict decisions \citep{Sels2014,Lu2022,zhangqin2025}.

Turnaround, coupling, splitting, and shunting have been represented through linked activities, virtual trains, job-shop structures, and space--time--state networks \citep{Pellegrini2014,Burggraeve2017,Mannino2023,Zhang2023}. These formulations show how route feasibility can be linked across successive train activities, but the locomotive or train unit associated with an activity is normally determined outside the microscopic routing model. The train unit shunting problem coordinates movements between passenger services and storage tracks, including matching, parking, track assignment, routing, and service dependencies \citep{Freling2005,Kroon2008,Haahr2017}. \citet{Xu2022} jointly optimize train parking, routing, and service scheduling in a high-speed railway depot. Passenger train units are generally self-propelled. Freight-yard service instead requires an independent locomotive to reach a consist and remain spatially continuous with subsequent duties, introducing locomotive assignment and repositioning decisions beyond the movement of the serviced consist.

\subsection{Train routing in freight yards}
\label{subsec: routing in yard}

Marshalling-yard planning has traditionally focused on the transformation of inbound railcars into outbound trains. The principal decisions include assigning railcars or blocks to classification tracks, sequencing sorting and humping operations, and coordinating train formation over several processing stages \citep{Boysen2015,Bohlin2016,zhang2025single}. Integrated yard-planning models extend this scope to several connected production decisions and seek to reduce dwell time, shunting effort, or resource use \citep{He2003,Shi2015,Ruf2021}. These models describe the flow of railcars and the timing of yard activities, but detailed movements over ladders, switches, and track circuits are generally aggregated or omitted. As a result, movement time and route interaction are represented through processing times, headways, or aggregate capacities rather than through explicit route occupation \citep{Deleplanque2022}.

At the task-planning level, \citet{Adlbrecht2015_AnswerSet} formulate the assembly of one outbound train by a single shunting engine as a routing problem that sequences pull-out movements between source tracks and a building track. Production-scheduling models allow several yard tasks to be assigned and sequenced within a broader classification plan \citep{Preis2018,Ruf2021}. \citet{Preis2023} study the rescheduling of yard operations and the allocation of tracks, locomotives, and personnel as arrival times and resource availability change. These studies develop endogenous locomotive and shunting decisions at the task-planning level. \citet{HAN2025partb} integrate train makeup with resource scheduling, optimizing yard-operation time windows subject to aggregate constraints on shunting-locomotive availability. 

In railcar sorting, assembling the required train formation can involve a sequence of shunting moves by the same locomotive
(e.g., \citealp{Han2026FlatYard}). A single move may require several consecutive interlocking routes, and the locomotive may need to reposition before its next move. The selected routes and their timing determine when shared track circuits are locked and released.

\citet{Adlbrecht2015} use Answer Set Programming to select consistent routes for train and locomotive movements over an actual shunting-yard layout. The approach represents yard-specific movement rules and alternative paths in a routing decision-support component. \citet{Zhao2024} develop a microscopic model for jointly routing and scheduling train and engine movements in receiving and departure yards, with pattern expansion and rolling-horizon procedures. \citet{xiang2026} introduce a compact key-section resource representation and an exact branch-and-Benders-cut algorithm for these movements. These two studies coordinate routes, timing, and shared-infrastructure occupation for locomotive duties supplied by upstream plans. STARP complements these advances by making compatible locomotive--request assignments and service sequences endogenous, so candidate duties can adapt to repositioning requirements and route conflicts. The latter two routing studies measure weighted deviations from reference task times, whereas STARP minimizes total locomotive operating time, including service, movement, repositioning, and modeled waiting. 

\subsection{Vehicle routing and multi-agent planning}
\label{subsec: VRP and Multi}

Pickup--delivery routing assigns requests to compatible vehicles and sequences their service under pickup--delivery precedence and time windows. Set-partitioning formulations represent complete vehicle routes as columns, with labeling-based pricing, valid inequalities, and branching used for exact solution \citep{Roberto2011,Aerts2024}. This decomposition preserves vehicle continuity within a column and coordinates request coverage in the master. Standard pickup--delivery models usually summarize travel between locations by time or cost. Railway route chains additionally impose exclusive circuit occupation under route-locking and sectional-release rules. Pricing must expose the occupation generated by service, repositioning, waiting, and depot movements, and account for master cuts and branching decisions that act on these resources. Resource-constrained shortest-path methods use resource states and sufficient dominance conditions to preserve feasible continuations \citep{Irnich2005,Ropke2009}; specialized labeling handles compartment attributes in pickup--delivery routing \citep{Aerts2024}. Additional state dimensions can also represent operational dependencies in a time-expanded network \citep{mahmoudi2016zhou,Zhang2023}. Limited-memory rank-1 cuts address the burden of non-robust cut coefficients on pricing \citep{Pecin2017Memory}.

Multi-agent path finding coordinates conflict-free trajectories on a shared network \citep{stern2019multi}. Multi-agent pickup-and-delivery models also integrate task allocation and sequencing through branch-cut-and-price \citep{lam2025}. \citet{Lam2025Intervals} further use time-interval search within multi-agent branch-and-cut-and-price. In STARP, heterogeneous locomotive duties connect successive requests through service, repositioning, and waiting movements. Their circuit--time occupation under RLSR extends beyond the locomotive's instantaneous position and must be represented consistently in feasibility checks and schedule pricing.

\subsection{Research gaps and methodological contributions}
\label{subsec:gap}

As summarized in \Cref{tab:literature_comparison}, yard-planning models coordinate operation times and resource allocation at the task level \citep{Ruf2021,HAN2025partb}, whereas microscopic yard-routing models coordinate routes and movement times for locomotive duties supplied by upstream plans
\citep{Zhao2024,xiang2026}. This paper brings locomotive assignment and service sequencing into the microscopic routing model within a given stage plan. The choice of locomotive and service order determines which delivery and pickup locations must be connected. Alternative duties are therefore evaluated through the feasible repositioning routes, waiting times, and occupation of shared track circuits that those connections entail. We reformulate the time-expanded arc model using complete locomotive
schedules as columns, preserving feasibility and cost on the same discrete domain (\Cref{subsubsec:m1_m2_equivalence}).

Column generation has been applied to railway crew rescheduling using feasible duties as columns \citep{Huisman2007} and to microscopic railway routing using timed paths for individual trains \citep{Lusby2013,Makik2025TS}. In pickup-and-delivery routing, pricing selects and sequences requests on a network with specified arc travel times and costs \citep{Ropke2009}.
In our pricing problem for complete locomotive duties, selecting the next request determines which repositioning and service movements must be routed and timed under interlocking constraints. Under route locking and sectional release, circuits locked by earlier movements can restrict subsequent movements. Even after the circuits have been released, their previous occupation can affect the reduced-cost increment of an extension through rounded resource cuts. We develop a labeling procedure that jointly constructs service sequences and their timed movements. The dominance conditions compare the occupation that can still constrain future movements and retain the occupation history needed to evaluate the effect of rounded cuts on reduced cost (\Cref{prop:wait_effective_dominance}).

Fractional combinations of schedules can satisfy individual circuit--time capacity constraints while violating path-clique inequalities. 
We use the schedules in violated cliques to construct compact sets of circuit--time cells for rounded resource cuts.
The fractional values of the clique columns guide which cells enter each set. 
A rounded-cut coefficient depends on how many cells in the set a schedule occupies, so we can update it during label extension and evaluate it for newly generated columns.
For retained path-clique cuts, we compute coefficients on complete schedules and use conservative pruning bounds while pricing extends partial schedules (\Cref{subsec:cut_separation}). 
With both cut
families accounted for in reduced costs, exact pricing over all locomotive blocks provides valid node lower bounds even when improving columns remain.
\providecommand{\cmark}{\ensuremath{\checkmark}}
\providecommand{\lmark}{\ensuremath{\triangle}}
\providecommand{\nmark}{\textemdash}

\begin{sidewaystable}[p]
\centering
\scriptsize
\caption{Comparison of related studies.}
\label{tab:literature_comparison}
\begin{threeparttable}
\setlength{\tabcolsep}{2pt}
\renewcommand{\arraystretch}{1.08}

\begin{tabular}{@{}>{\raggedright\arraybackslash}p{0.19\textheight}c>{\centering\arraybackslash}p{0.08\textheight}>{\centering\arraybackslash}p{0.12\textheight}>{\centering\arraybackslash}p{0.075\textheight}>{\centering\arraybackslash}p{0.075\textheight}>{\centering\arraybackslash}p{0.075\textheight}>{\centering\arraybackslash}p{0.075\textheight}>{\centering\arraybackslash}p{0.07\textheight}>{\centering\arraybackslash}p{0.075\textheight}@{}}
\toprule
\multirow{2}{*}{Ref.}
& \multirow{2}{*}{Yard type}
& \multicolumn{3}{c}{Routing}
& \multicolumn{3}{c}{Operational scope}
& \multicolumn{2}{c}{Methodological} \\
\cmidrule(lr){3-5}\cmidrule(lr){6-8}\cmidrule(l){9-10}
&
& Movement level
& Conflict representation
& Route selection
& C/D consistency
& Shunting movement
& Shunting task assignment
& Model
& Algorithm \\
\midrule
\citet{Zwaneveld1996} & P & Micro & Route-pair incompat. & Multiple
& \lmark & \nmark & \nmark & BILP & B\&C \\

\citet{Zwaneveld2001} & P & Micro & Route-pair incompat. & Multiple
& \nmark & \lmark & \nmark & BILP & B\&C \\

\citet{Rodriguez2007} & P & Micro & Resource occupancy & Multiple
& \nmark & \nmark & \nmark & CP & Heu. \\

\citet{DAriano2008} & P & Micro & Resource occupancy & Multiple
& \nmark & \nmark & \nmark & AG & B\&B \\

\citet{Corman2009} & P & Micro & Pairwise precedence & Given
& \nmark & \nmark & \nmark & AG & B\&B \\

\citet{Caprara2011} & P & Macro & Pattern incompat. & Multiple
& \nmark & \nmark & \nmark & BILP & B\&C\&P \\

\citet{Caimi2012} & P & Micro & Resource occupancy & Multiple
& \nmark & \nmark & \nmark & BILP & Solver \\

\citet{Lusby2013} & P & Micro & Resource occupancy & Multiple
& \nmark & \nmark & \nmark & BILP & B\&P \\

\citet{Pellegrini2014} & P & Micro & Resource occupancy & Multiple
& \lmark & \nmark & \nmark & MILP & Solver \\

\citet{Sels2014} & P & Macro & Route-pair incompat. & Unique
& \lmark & \nmark & \nmark & MILP & Solver \\

\citet{Burggraeve2017} & P & Micro & Resource occupancy & Multiple
& \lmark & \nmark & \nmark & ILP/MILP & Solver \\

\citet{Lu2022} & P & Micro & Pairwise precedence & Multiple
& \nmark & \nmark & \nmark & MILP & RHA \\

\citet{Mannino2023} & P & Micro & Pairwise precedence & Multiple
& \lmark & \lmark & \nmark & MILP & DVCG \\

\citet{Zhang2023} & P & Micro & Resource occupancy & Multiple
& \cmark & \cmark & \nmark & BILP & ADMM \\

\citet{Zhong2023} & P & Micro & Resource occupancy & Multiple
& \nmark & \cmark & \nmark & MIP & ADMM \\

\citet{zhangqin2025} & P & Meso & Resource occupancy & Unique
& \nmark & \nmark & \nmark & MIP & LR \\

\midrule

\citet{Adlbrecht2015} & M & Micro & Path feasibility & Multiple
& \nmark & \cmark & \nmark & ASP & Solver \\

\citet{Preis2018} & M & \nmark & \nmark & \nmark
& \cmark & \cmark & \cmark & MILP & Heu. \\

\citet{Ruf2021} & M & \nmark & \nmark & \nmark
& \cmark & \cmark & \cmark & MILP & ALNS \\

\citet{Zhao2024} & M & Micro & Resource occupancy & Multiple
& \cmark & \cmark & \nmark & BILP & RHA \\

\citet{xiang2026} & M & Micro & Resource occupancy & Multiple
& \cmark & \cmark & \nmark & MILP & BBC \\

This study & M & Micro & Resource occupancy & Multiple
& \cmark & \cmark & \cmark & BILP & BPC \\
\bottomrule
\end{tabular}

\begin{tablenotes}[flushleft]
\footnotesize
\item P = passenger station; M = marshalling yard.
\item \cmark{} indicates that the feature is explicitly modeled as a decision, movement, or assignment process;
\lmark{} indicates that the feature is considered only in an aggregate or consistency sense;
\nmark{} indicates that the feature is not considered.
C/D consistency refers to coupling/decoupling or rolling-stock consistency constraints.
Shunting movement indicates whether physical shunting movements, routes, or related resource occupations are represented.
\item BILP = binary integer linear programming; ILP = integer linear programming; MILP = mixed-integer linear programming; MIP = mixed-integer programming;
CP = constraint programming; AG = alternative graph; ASP = answer set programming;
B\&B = branch-and-bound; B\&C = branch-and-cut; B\&C\&P = branch-and-cut-and-price; B\&P = branch-and-price; BPC = branch-price-and-cut;
BBC = branch-and-Benders-cut; Heu. = heuristic; RHA = rolling horizon algorithm; DVCG = delayed variable-and-constraint generation;
ADMM = alternating direction method of multipliers; ALNS = adaptive large neighborhood search; LR = Lagrangian relaxation.
\end{tablenotes}
\end{threeparttable}
\end{sidewaystable}

\section{Problem statement}
\label{sec: problem statement}

STARP combines a \emph{request layer}, which describes locomotive-service requests and the associated assignment and precedence decisions, with a \emph{resource layer}, which represents infrastructure constraints and time-dependent routing feasibility. \Cref{subsec: operational_elements} introduces yard movements, locomotive duties, and routing feasibility. \Cref{subsec: integrated_problem} defines the integrated planning problem.

We use ``task'' for an operational movement or service in the stage plan. A task whose service is optimized is represented in the model
by a request \(r\in\mathcal R\). A \emph{service sequence} is the order in which a locomotive serves its requests, and a \emph{locomotive schedule} is the complete modeled realization of an operational duty, including this sequence, its routes, timing, and waits.

\subsection{Yard operations and routing}
\label{subsec: operational_elements}

\subsubsection{Typical yard movements}
\label{subsubsec: movements}

\begin{figure}[htbp!]
    \centering
    \includegraphics[width=1\textwidth,keepaspectratio]{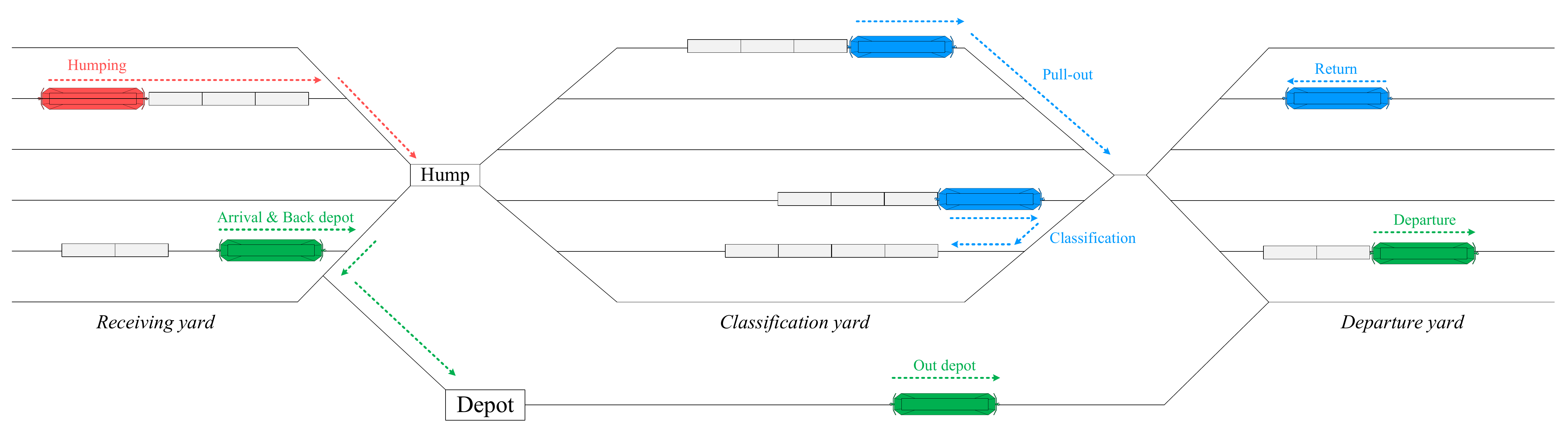}
    \caption{Illustration of typical movements}
    \label{fig:movement}
\end{figure}

Humping, pull-out, and line locomotives perform different movements for railcar sorting and train arrival or departure. Their routes are determined by the yard topology, operational roles, and zone assignments shown in \Cref{fig:movement}. \Cref{tab:move type} classifies typical yard movements by locomotive type, moving unit, origin location, and destination location. A locomotive-served operation typically begins with empty movement to a pickup location, continues with coupling and movement of the consist to its delivery location, and ends with decoupling before the locomotive connects to its next operation. These movements form the building blocks of shunting tasks, and concurrent operations may compete for the same infrastructure resources.

\begin{table}[htbp!]
    \centering
    \small
    \caption{Typical movements within the marshalling yard}
    \label{tab:move type}
    \begin{threeparttable}
        \begin{tabularx}{\textwidth}{@{} l l l X X @{}}
            \toprule
            Type & Locomotive type & Moving unit & Origin location & Destination location  \\
            \midrule
            Arrival & Line locomotive & Train & Home signal & Receiving track \\
            Return & Line locomotive & Locomotive & Receiving track & Depot  \\
            Coupling & Humping locomotive & Locomotive & Pushing track & Receiving track  \\
            Pushing & Humping locomotive & Train & Receiving track & Hump \\
            Humping & - & Railcar & Hump & Classification track \\
            Sorting & Pull-out locomotive & Railcar & Classification track & Classification track  \\
            Pulling & Pull-out locomotive & Train & Classification track & Departure track \\
            Decoupling & Pull-out locomotive & Locomotive & Departure track & Classification track  \\
            Dispatch & Line locomotive & Locomotive & Depot & Departure track \\
            Departure & Line locomotive & Train & Departure track & Starter signal  \\
            \bottomrule
        \end{tabularx}
    \end{threeparttable}
\end{table}

Humping and pull-out locomotives generally operate within their respective zones. Line locomotives mainly travel between the depot
and the receiving and departure yards.

\subsubsection{Request layer: Pickup--delivery structure and assignment}
\label{subsec: task_layer}

An arrival route in \Cref{tab:move type} is a single movement between two fixed points. A shunting request groups the pickup, coupling, consist movement, and delivery described above into one service unit with temporal and spatial precedence. It therefore follows a pickup--delivery structure: the locomotive must visit a pickup node before serving the corresponding delivery node. Requests assigned to the same locomotive form a continuous service sequence, requiring a feasible connection from each delivery location to the next pickup location. The assignment and sequence decisions are evaluated jointly with resource-layer routing, subject to task precedence, repositioning time, and temporal compatibility between successive operations.

\subsubsection{Resource layer: Infrastructure and routing feasibility}
\label{subsec: resource_layer}

In marshalling yards, the interlocking mechanism typically follows the RLSR principle.
Setting a route locks all its track circuits exclusively for the associated movement.
The circuits remain unavailable to other movements until the locomotive traverses the corresponding sections and sectional release makes them available again.
The resulting resource-occupation set extends beyond the locomotive's instantaneous physical position and couples concurrent movements through shared locks. Yard locomotives can stop at permitted intermediate locations, wait on pulling tracks, or temporarily occupy auxiliary segments to avoid conflicts or connect successive tasks. These choices expand the feasible trajectories and the interlocking decisions needed to coordinate them. Interlocking must maintain safe separation during partial occupation and sectional release, including when locomotives wait or change routes. Routing feasibility therefore requires time-dependent resource allocation that captures route locking, release times, residual occupation, and permitted waiting.

\subsection{Integrated shunting task assignment, sequencing, and routing problem (STARP)}
\label{subsec: integrated_problem}

\subsubsection{Infrastructure representation}
\label{infra rep}

\begin{figure}[hpbt!]
\centering
\begin{tikzpicture}[
    x=1.05cm, y=1.05cm,
    nodept/.style={circle, fill=black, inner sep=1.8pt},
    edge/.style={thick},
    circuit/.style={draw, dashed, thick, rounded corners},
    font=\small
]

\node[nodept] (mL)  at (0,0) {};
\node[nodept] (m1)  at (2,0) {};
\node[nodept] (m2)  at (3,0) {};
\node[nodept] (m3)  at (5,0) {};
\node[nodept] (m4)  at (7,0) {};
\node[nodept] (m5)  at (9,0) {};
\node[nodept] (m6)  at (10,0) {};
\node[nodept] (mR) at (12,0) {};

\draw[edge] (mL)--(m1)--(m2)--(m3)--(m4)--(m5)--(m6)--(mR);

\coordinate (uA) at (4,1) {};
\node[nodept] (uB) at (5,1) {};
\node[nodept] (uC) at (7,1) {};
\coordinate (uD) at (8,1) {};

\draw[edge] (m2) -- (uA);
\draw[edge] (uA) -- (uB) -- (uC) -- (uD);
\draw[edge] (uD) -- (m5);

\node[nodept] (lL) at (0,-1) {};
\node[nodept] (l1) at (1,-1) {};
\node[nodept] (l21) at (2,-1) {};
\node[nodept] (l2) at (3,-1) {};
\node[nodept] (l3) at (5,-1) {};
\node[nodept] (l4) at (7,-1) {};
\node[nodept] (l5) at (9,-1) {};
\node[nodept] (l6) at (10,-1) {};
\node[nodept] (l7) at (11,-1) {};
\node[nodept] (lR) at (12,-1) {};

\draw[edge] (lL)--(l1)--(l2)--(l21)--(l3)--(l4)--(l5)--(l6)--(l7)--(lR);

\draw[edge] (l1) -- (m1);
\node[nodept] (s1) at (1.5,-0.5) {};
\draw[edge] (m6) -- (l7);
\node[nodept] (s2) at (10.5,-0.5) {};

\node[nodept] (j1) at (2.5,0) {};
\node[nodept] (j2) at (9.5,0) {};

\coordinate (b1) at (4,-2) {};
\node[nodept] (b2) at (5,-2) {};
\node[nodept] (b3) at (7,-2) {};
\coordinate (b4) at (8,-2) {};
\draw[edge] (l2) -- (b1) -- (b2) -- (b3) -- (b4) -- (l5);

\node[
  draw,
  dashed,
  minimum width=2.7cm,
  minimum height=1.5cm
] at (8.5,-1.5) {};

\node[font=\small, align=center]
at (11,-1.7)
{track circuit\\$c \in \mathcal{C}$};

\node[font=\small] at (4.9,1.3) {node $v\in\mathcal V$};
\node[font=\small, align=center] at (9.3,0.75) {edge \\ $(i,j)\in\mathcal E$};

\end{tikzpicture}
\caption{Physical network and track-circuit aggregation.}
\label{fig:infra_complex}
\end{figure}
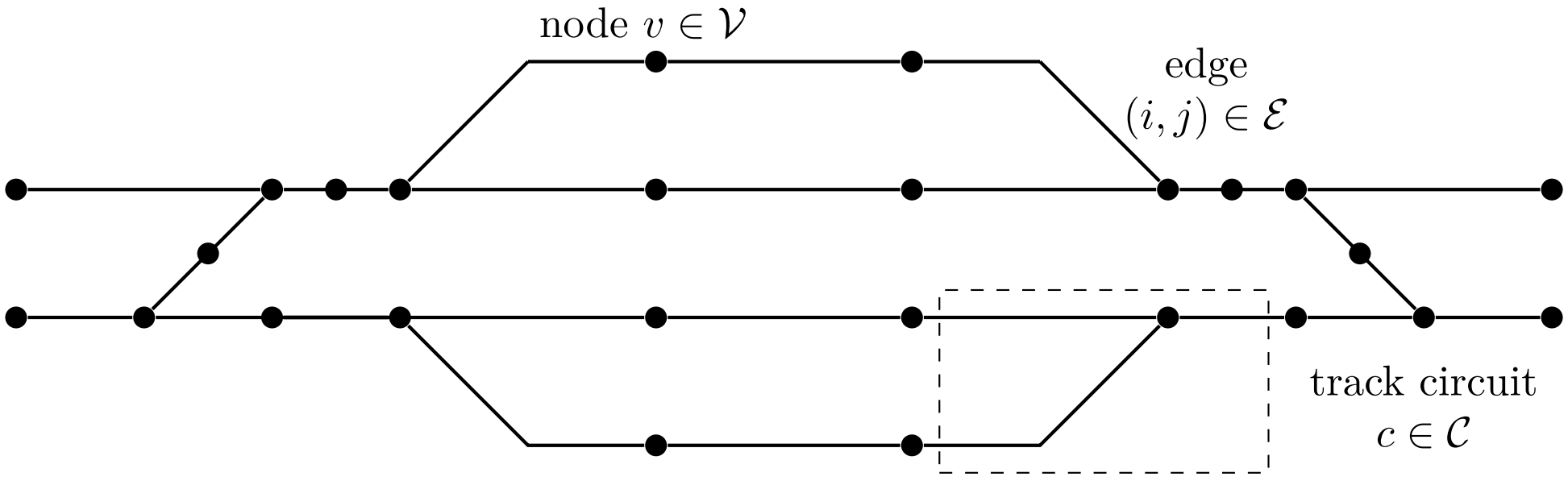

A marshalling yard is represented by a directed physical graph $\mathcal{G}=(\mathcal{V},\mathcal{E})$,
where $\mathcal{V}$ is the set of infrastructure nodes (tracks, switches, signals, and boundary points) and $\mathcal{E}\subseteq \mathcal{V}\times\mathcal{V}$ is the set of directed physical edges (see \Cref{fig:infra_complex}).
The graph captures the connectivity of individual infrastructure elements.
The interlocking system partitions the infrastructure into a set of track circuits $\mathcal{C}$, each of which constitutes an indivisible locking and occupation unit \citep{Meng2014}.
Specifically, each circuit $c\in\mathcal{C}$ corresponds to a subset $\mathcal{E}(c)\subseteq\mathcal{E}$, and $\{\mathcal{E}(c)\}_{c\in\mathcal{C}}$ forms a partition of $\mathcal{E}$.
The resulting circuit states provide the resource representation for route locking and occupation. For the optimization model, let \(\mathcal N\subseteq\mathcal C\) be the locomotive state-location set formed by route-chain endpoints and permitted waiting circuits. The subset \(\mathcal N^{\mathrm{wait}}\subseteq\mathcal N\) contains the locations at which waiting is allowed.

\subsubsection{Shunting request representation}
\label{task rep}

Let $\mathcal{R}$ be the set of operational requests requiring locomotive service over the discrete planning horizon $\mathcal{T}=\{0,\ldots,T\}$. Each request $r\in\mathcal{R}$ is characterized by:

\begin{itemize}
\item admissible pickup-location set $\mathcal{V}_r^p\subseteq\mathcal{N}$,
\item admissible delivery-location set $\mathcal{V}_r^d\subseteq\mathcal{N}$,
\item earliest pickup/service-start time $e_r\in\mathcal{T}$,
\item planned latest completion time $\ell_r\in\mathcal{T}$.
\end{itemize}

The sets \(\mathcal{V}_r^p\) and \(\mathcal{V}_r^d\) contain admissible state locations in \(\mathcal{N}\). A service realization selects one
pickup location and one delivery location from these sets, an admissible route chain between them, and a service-start time at or after \(e_r\). The planned latest completion time \(\ell_r\) provides the reference for measuring completion-time deviations.

A service or repositioning movement may require several consecutive interlocking routes. We represent each movement by an admissible
route chain, defined as an ordered sequence of one or more routes from the yard's route database. The model takes a finite set of such chains as input for each movement.
Let \(\mathcal{P}_r=\{P_r^1,\ldots,P_r^{H_r}\}\) denote the finite set of admissible service route chains for request $r$, where each chain has its own start node in $\mathcal{V}_r^p$ and end node in $\mathcal{V}_r^d$. Each route chain is represented at the circuit granularity by an ordered circuit sequence
$P_r^h = (c_{r,1}^h, c_{r,2}^h, \dots, c_{r,m_{r,h}}^h)$, which prescribes the spatial order in which circuits must be traversed during the service movement.
Here, \(H_r=|\mathcal P_r|\), and \(m_{r,h}\) denotes the length of the circuit sequence of \(P_r^h\).
The same convention is used for repositioning between the selected delivery location of request $r$ and the selected pickup location of a subsequent request $r'$, for which \(\mathcal{P}_{r,r'}\) denotes a finite set of admissible repositioning route chains formed from database routes.
For fixed request endpoints, routing selects service and repositioning chains from these finite sets and schedules their circuit-level occupation.

\begin{figure}[htbp!]
\centering
\begin{tikzpicture}[
  font=\small,
  task/.style={draw, rounded corners, align=left, inner sep=5pt},
  loco/.style={draw, rounded corners, align=left, inner sep=5pt},
  route/.style={draw, rounded corners, align=center, inner sep=4pt},
  setbox/.style={draw, rounded corners, inner sep=6pt},
  arr/.style={-Latex, thick},
  comp/.style={-Latex, thick},
  det/.style={-Latex, thick, dashed}
]

\node[loco] (l1) at (0,2) {$l_1$};
\node[loco] (l2) at (0,-1) {$l_2$};

\node[
  setbox, dashed, fit=(l1)(l2),
  label={[font=\small]above: Locomotive $\mathcal L$}
] (Lset) {};

\node[task] (r1) at (5,3)
{$r_1$\\
$v_{r_1}^p \rightarrow v_{r_1}^d$\\
$e_{r_1},\ell_{r_1}$};

\node[task, below=10mm of r1] (r2)
{$r_2$\\
$v_{r_2}^p \rightarrow v_{r_2}^d$\\
$e_{r_2},\ell_{r_2}$};

\node[task, below=10mm of r2] (r3)
{$r_3$\\
$v_{r_3}^p \rightarrow v_{r_3}^d$\\
$e_{r_3},\ell_{r_3}$};

\node[
  setbox, dashed, fit=(r1)(r2)(r3),
  label={[font=\small]above:Request $\mathcal R$}
] (Rset) {};

\draw[comp] (l1.east) -- node[above] {$\Gamma$} (r1.west);
\draw[comp] (l1.east) -- (r2.west);
\draw[comp] (l2.east) -- (r2.west);
\draw[comp] (l2.east) -- (r3.west);

\node[route, right=7mm of r1] (p1)
{$P_{r_1}$\\
$c_{1,1}\!\to\!c_{1,2}\!\to\!\cdots\!\to\!c_{1,m_1}$};

\node[route, right=7mm of r2] (p2)
{$P_{r_2}$\\
$c_{2,1}\!\to\!c_{2,2}\!\to\!\cdots\!\to\!c_{2,m_2}$};

\node[route, right=7mm of r3] (p3)
{$P_{r_3}$\\
$c_{3,1}\!\to\!c_{3,2}\!\to\!\cdots\!\to\!c_{3,m_3}$};

\draw[arr] (r1.east) -- (p1.west);
\draw[arr] (r2.east) -- (p2.west);
\draw[arr] (r3.east) -- (p3.west);

\draw[det] (r1.south east) to[bend right=20]
  node[midway, left=2pt] {\footnotesize reposition}
  (r2.north east);

\node[route, right=7mm of r2, yshift=12.5mm] (pd12)
{$P_{r_1,r_2}$\\
$c_{1,m_1}\!\to\!\cdots\!\to\!c_{2,1}$};

\draw[det]
  ($(r1.south east)!0.5!(r2.north east)$) -- (pd12.west);

\node[font=\small, align=center] at (8.4,4)
{Route chain\\(circuit sequence)};

\end{tikzpicture}
\caption{STARP request compatibility and route connections.}
\label{fig:task_rep_A}
\end{figure}
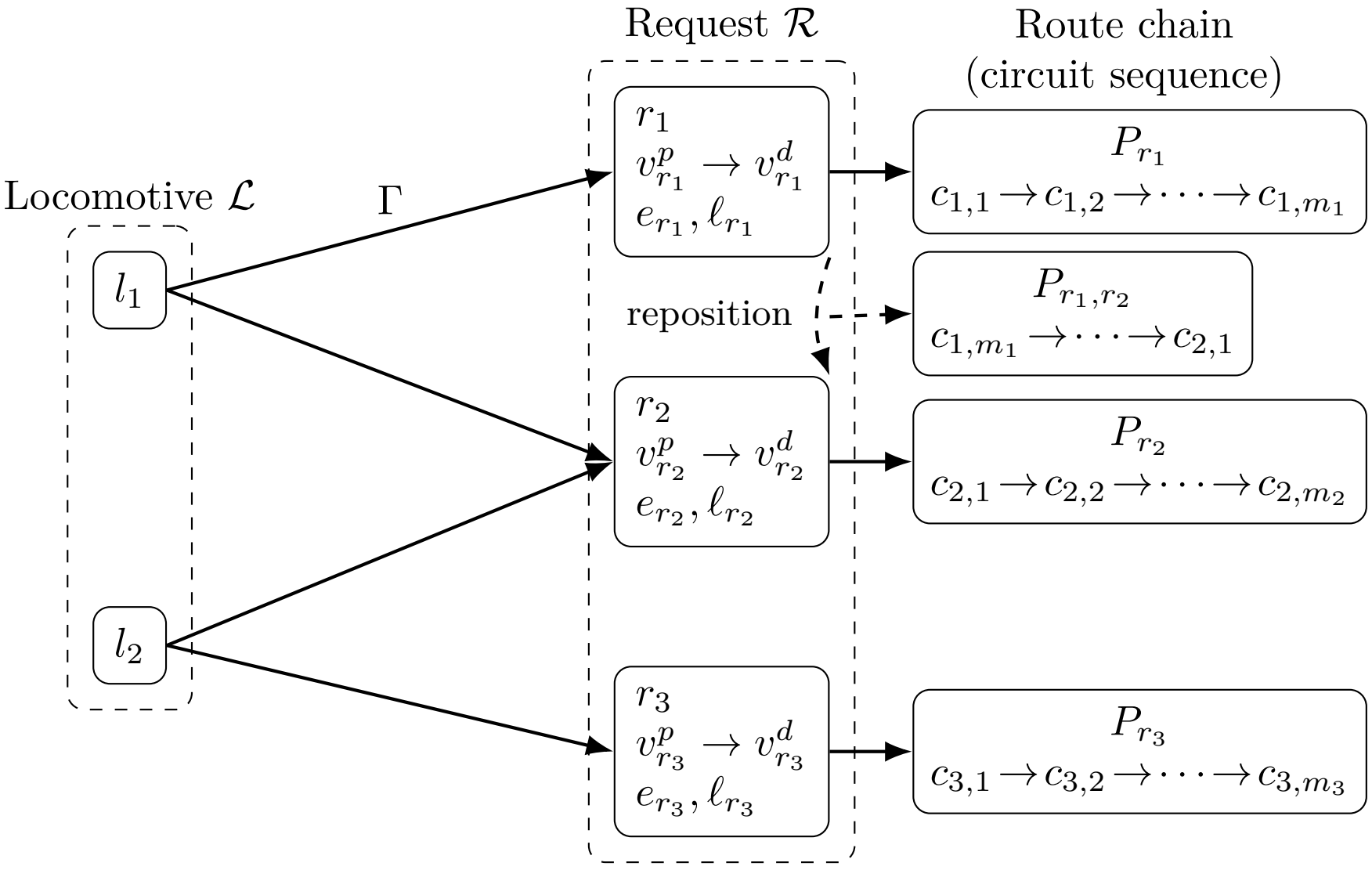

Let $\mathcal{L}$ denote the set of locomotives. Compatibility between locomotives and requests is defined by $\Gamma \subseteq \mathcal{L} \times \mathcal{R}$, which is determined by locomotive types. For example, a humping locomotive cannot serve requests in the departure bowl. For each locomotive $l \in \mathcal{L}$, define the set of compatible requests as
\[
\mathcal{R}_l = \{ r \in \mathcal{R} \mid (l,r) \in \Gamma \},
\]
as illustrated in \Cref{fig:task_rep_A}.

\subsubsection{Problem definition}
\label{subsubsec: problem_definition}

Based on the infrastructure representation and the shunting task structure introduced above, the integrated shunting task assignment, sequencing, and routing problem (STARP) is defined over a finite planning horizon on a directed physical infrastructure $\mathcal{G}=(\mathcal{V},\mathcal{E})$ with track circuits~$\mathcal{C}$. The input consists of a set of locomotives $\mathcal{L}$ with admissible duty-entry conditions, a set of operational requests requiring locomotive service $\mathcal{R}$, and a compatibility relation $\Gamma \subseteq \mathcal{L}\times\mathcal{R}$ specifying which locomotives can serve which requests. Yard locomotives have known initial waiting locations, while directly represented line-locomotive duties enter through their admissible first modeled states or an associated inbound movement. Each request has admissible pickup and delivery locations, an earliest pickup/service-start time, a planned latest completion time, and a finite set of admissible circuit-level route chains. Repositioning movements between consecutive requests are represented in the same physical network.

The upstream stage plan supplies train makeup and inbound--outbound traffic associations through the task set and its timing references. STARP thereby coordinates all modeled movements over shared resources while optimizing the locomotive assignment and service sequence of the shunting requests. 

A feasible solution assigns every request to a compatible locomotive and constructs continuous schedules that specify service order, routes, timing, and waiting. Feasibility requires locomotive flow continuity from each admissible duty-entry state and circuit-level conflict avoidance across service, repositioning, and waiting movements. Each request \(r\) starts at or after \(e_r\) and finishes by \(\ell_r+D^{\max}\), where \(D^{\max}\) is the maximum permitted delay relative to the planned latest completion time.
Assignment and sequence choices set the endpoints of each repositioning movement; its route and timing then affect when the next service can begin. 

A locomotive remains committed to its duty during both travel and
intervening waits, such as a stop on a pullback lead
\citep{Adlbrecht2015_AnswerSet,LinCheng2011}.
The objective is to minimize total locomotive operating time,
including service, repositioning, deadheading, waiting, and required return movements. Shunting-locomotive time is counted from the start of the planning horizon, whereas eligible line-locomotive duties follow a free-start convention. Post-completion idle time is excluded.

We make the following assumptions:

\textbf{A1.} Route traversal and circuit-occupation times are deterministic and given for each admissible route chain.

\textbf{A2.} For each shunting request, feasible physical pickup--delivery and repositioning movements are selected from finite sets of admissible route chains formed from predefined routes in the yard's existing route database.

\textbf{A3.} In the model, route-chain occupation does not vary with the number of railcars attached during a request; route alternatives and occupation-time parameters are pre-generated.

\textbf{A4.} The routing model covers regular locomotive movements within the designated operating zones. The modeled push ends at the hump, and a dedicated hump control system governs movements over and beyond the hump. Rare cross-zone moves and irregular operations, including auxiliary pushing, special handling of railcars unable to pass the hump, and temporary retrieval tasks, lie outside the modeled task set.

\section{Mathematical formulation}
\label{sec:formulation}

Assignments and service sequences determine which movements must be linked into a locomotive duty, while route choice and timing determine whether those links respect circuit-level occupation constraints. We represent these decisions on a time-expanded network built from the infrastructure and requests in \Cref{sec: problem statement}. \Cref{subsec:timespace} defines the network, and \Cref{subsec:arc_mip_formulation} gives the arc-based MIP benchmark that selects continuous locomotive trajectories on it. The notation is summarized in Appendix~\ref{app:m1_details}.

\subsection{Time-expanded network}
\label{subsec:timespace}

\begin{figure}[t]
\centering
\begin{tikzpicture}[
    font=\small,
    >=Latex,
    x=0.65cm, y=0.65cm,
    nodept/.style={circle, fill=gray!40, draw=black, inner sep=1pt},
    axis/.style={-Latex, thick},
    gridline/.style={gray!55, dashed, line width=0.35pt},
    train_wait/.style={->, densely dotted, NavyBlue, line width=0.7pt},
    train_move/.style={->, NavyBlue, line width=0.7pt},
    loco_wait/.style={->, densely, dotted, OrangeRed, line width=0.7pt},
    loco_travel/.style={->, solid, OrangeRed, line width=0.7pt},
    loco_service/.style={->, dashed, OrangeRed, line width=0.7pt},
    virt/.style={->, dashed, OrangeRed, bend left=35,line width=0.7pt}
]

\def\Tmax{20}
\def\Smax{7}

\draw[axis] (0,0) -- (\Tmax+0.8,0) node[right] {time};
\draw[axis] (0,0) -- (0,\Smax+0.8) node[above] { space};

\node[font=\large, anchor=east] at (-0.2,0) {$c_1$};
\node[font=\large, anchor=east] at (-0.2,1) {$c_2$};
\node[font=\large, anchor=east] at (-0.2,2) {$c_3$};
\node[font=\large, anchor=east] at (-0.2,3) {$c_4$};
\node[font=\large, anchor=east] at (-0.2,4) {$c_5$};
\node[font=\large, anchor=east] at (-0.2,5) {$c_6$};
\node[font=\large, anchor=east] at (-0.2,6) {$c_7$};
\node[font=\large, anchor=east] at (-0.2,7) {$c_8$};

\foreach \t in {1,...,\Tmax}{
  \draw[gridline] (\t,0) -- (\t,\Smax);
}
\foreach \s in {1,...,\Smax}{
  \draw[gridline] (0,\s) -- (\Tmax,\s);
}

\foreach \t in {0,...,\Tmax}{
  \foreach \s in {0,...,\Smax}{
    \node[nodept] (n-\t-\s) at (\t,\s) {};
  }
}

\draw[train_move] (n-2-1) to (n-3-2);
\draw[train_move] (n-3-2) to (n-4-3);

\foreach \t [evaluate=\t as \tnext using int(\t+1)] in {4,...,6}{
  \draw[train_wait] (n-\t-3) -- (n-\tnext-3);
}

\draw[train_move] (n-7-3) to (n-8-6);

\node[
    circle,
    draw,
    fill=none,
    inner sep=1.1pt,
    label={[align=center]right:{\scriptsize
        $v_1^O$\\
        \tiny \textcolor{NavyBlue}{Arrival}
    }}
] (source 1) at (1,-1) {};

\node[
    circle,
    draw,
    fill=none,
    inner sep=1.1pt,
    label={[align=center]right:{\scriptsize
        $v_1^S$\\
        \tiny \textcolor{NavyBlue}{Return to depot}
    }}
] (sink 1) at (9,8) {};

\node[
    text=NavyBlue,
    font=\tiny
] at (5.5,2.5) {Decoupling};

\node[
    text=OrangeRed,
    font=\tiny
] at (9,2.5) {Coupling};

\node[
    text=OrangeRed,
    font=\tiny
] at (13,0.5) {Decoupling};

\node[
    text=OrangeRed,
    font=\tiny
] at (16,3.5) {Coupling};

\node[
    text=OrangeRed,
    font=\tiny
] at (19,3.7) {Decoupling};

\draw[virt, bend left=25, NavyBlue] (source 1) to (n-2-1);
\draw[virt, bend left=15, NavyBlue] (n-8-6) to (sink 1);

\draw[loco_travel] (n-6-5) to (n-7-4);
\draw[loco_travel] (n-7-4) to (n-8-3);

\foreach \t [evaluate=\t as \tnext using int(\t+1)] in {8,...,9}{
  \draw[loco_service] (n-\t-3) -- (n-\tnext-3);
}

\draw[loco_travel] (n-10-3) to (n-11-2);
\draw[loco_travel] (n-11-2) to (n-12-1);

\foreach \t [evaluate=\t as \tnext using int(\t+1)] in {12,...,13}{
  \draw[loco_service] (n-\t-1) -- (n-\tnext-1);
}

\draw[loco_travel,Green] (n-14-1) to (n-15-2);
\draw[loco_travel,Green] (n-15-2) to (n-16-3);
\foreach \t [evaluate=\t as \tnext using int(\t+1)] in {16}{
  \draw[loco_service] (n-\t-3) -- (n-\tnext-3);
}

\draw[loco_travel] (n-17-3) to (n-18-4);
\foreach \t [evaluate=\t as \tnext using int(\t+1)] in {18}{
  \draw[loco_service] (n-\t-4) -- (n-\tnext-4);
}

\node[
    circle,
    draw=OrangeRed,
    fill=none,
    inner sep=1.1pt,
    label={[align=center]above:{\scriptsize
        $v_2^O$\\
        \scriptsize \textcolor{OrangeRed}{Dispatch from depot}
    }}
] (source 2) at (4,8) {};

\node[circle,draw=OrangeRed,fill=none,inner sep=1.1pt,label=left:{\scriptsize{$v_2^S$}}
] (sink 2)at (20,8) {};

\draw[virt, bend left=25, OrangeRed] (source 2) to (n-6-5);
\draw[virt, bend left=15, OrangeRed] (n-19-4) to (sink 2);

\node[
  fill=red!40,
  inner sep=2pt,
  font=\scriptsize
] at (10.5,1.5) {$r_1$};

\node[
  fill=red!40,
  inner sep=2pt,
  font=\scriptsize
] at (17.8,3) {$r_2$};

\node[
  fill=Green!40,
  inner sep=2pt,
  font=\tiny
] at (16.1,1.5) {reposition};

\end{tikzpicture}
\caption{Representative paths in the time-expanded network. The blue path depicts an inbound movement, waiting, and depot return; the red path serves requests \(r_1\) and \(r_2\), connected by the green repositioning movement. Virtual arcs delimit each modeled duty.}
\label{fig:timespace_grid}
\end{figure}
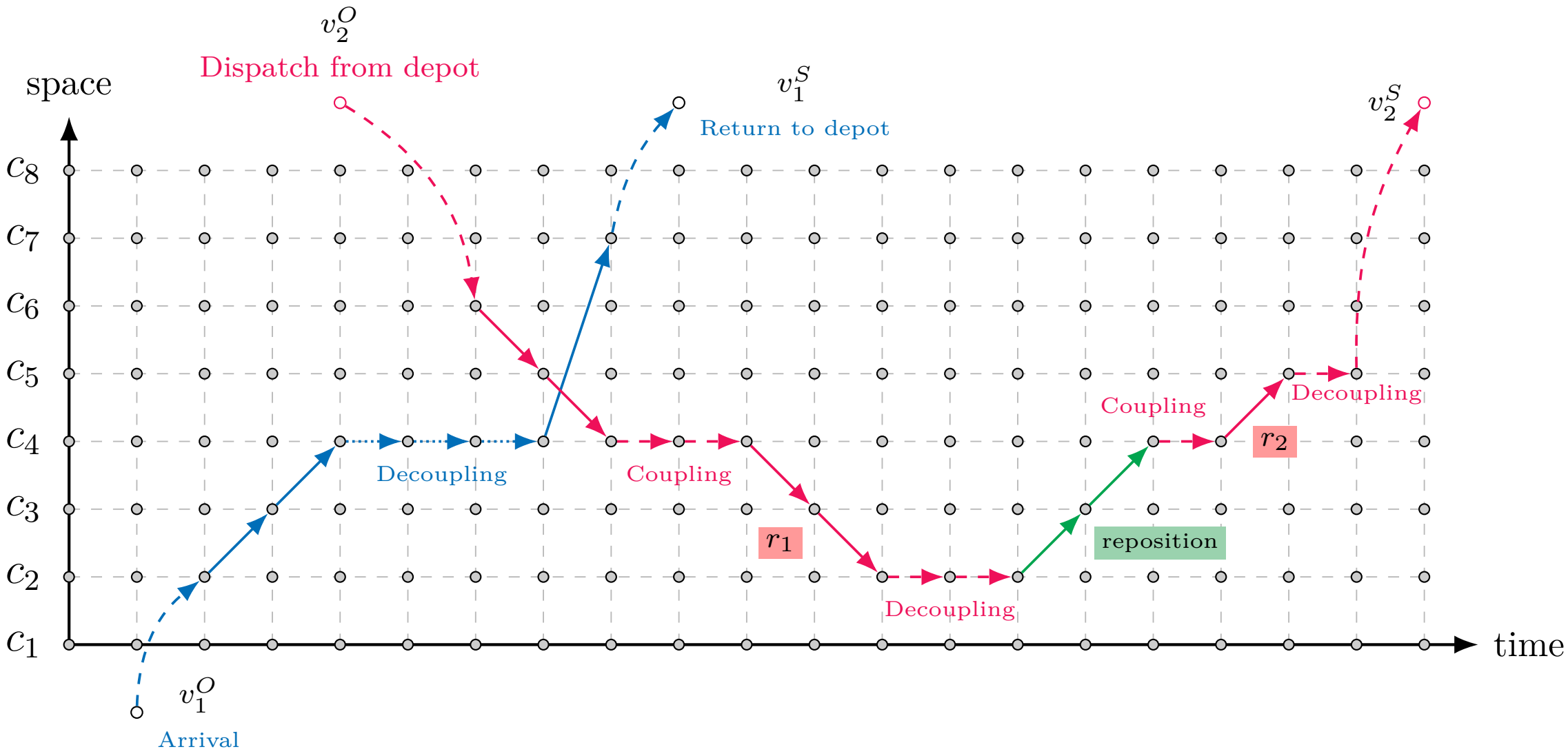

The time-expanded network represents movement, service, and waiting decisions on a common time axis. In \Cref{fig:timespace_grid}, the horizontal axis is time and the vertical axis identifies circuit-level state locations. For example, the blue path illustrates an inbound movement, waiting,
and depot return for a line locomotive. The red path illustrates a yard locomotive serving two requests, linked by the green repositioning movement. Virtual source and sink arcs delimit each duty.
Let $\mathcal{T} = \{0,1,\dots,T\}$ denote the discretized time index set. The time-expanded node set is $\mathcal{N}^T = \mathcal{N} \times \mathcal{T}$, where each node $(n,t) \in \mathcal{N}^T$ represents a locomotive being at state location $n$ at time $t$. For each locomotive $l \in \mathcal{L}$, a virtual source node $v_l^O$ and a virtual sink node $v_l^S$ are introduced.

\paragraph{Arc set.}
The arc set $\mathcal{A}^T$ contains movement, waiting, service, and virtual arcs.

\begin{itemize}
\item \textbf{Movement arcs.}
Let \(\tau_{n,n'}\) denote the traversal time of an admissible
movement from state location \(n\) to \(n'\). For every such
movement and \(t\in\mathcal T\) satisfying \(t+\tau_{n,n'}\le T\), a travel arc \(((n,t),(n',t+\tau_{n,n'}))\) is included in
\(\mathcal A^T\).

\item \textbf{Waiting and service arcs.}
  \begin{itemize}
    \item \emph{Waiting arcs:} For each \(n\in\mathcal N^{\mathrm{wait}}\) and $t < T$,
      an arc $((n,t),(n,t+1))$ models idling and occupies circuit--time
      resource \((n,t)\).
    \item \emph{Service arcs:}
      The service-start domain \(\mathcal{T}_r^{\mathrm{serv}}\) contains start times no earlier than \(e_r\) that permit request completion by \(\ell_r+D^{\max}\).
      For each admissible request route chain and service-start time $t\in\mathcal T_r^{\mathrm{serv}}$, a pickup arc $((v,t),(v,t))$ at its start location belongs to $\mathcal A_{r,p}^{\mathrm{serv}}$. The first route forms a service-movement arc in $\mathcal A_r^{\mathrm{load}}$. A delivery arc in $\mathcal A_{r,d}^{\mathrm{serv}}$ carries any remaining routes and their inter-route waiting; for a single-route chain, it marks completion at the end of the service-movement arc. The pickup and delivery arcs mark the corresponding service events. The prescribed service durations include coupling and decoupling times where applicable.
  \end{itemize}

\item \textbf{Virtual arcs.}
  For each $l\in\mathcal{L}$, source arcs connect \(v_l^O\) only to its admissible duty-entry states. For a dynamically scheduled yard locomotive, these states begin at its given initial waiting location \(o_l\); directly represented line-locomotive duties enter at an admissible first modeled service state or through the state reached by an associated inbound movement.
  A direct arc \((v_l^O,v_l^S)\) represents an unused locomotive.
  Terminal arcs $((n,t),v_l^S)$ are included from every admissible
  duty-completion state. Once a locomotive has completed all assigned requests,
  it may enter the sink without prescribing or optimizing its terminal physical
  location; post-completion idle time is not charged.
\end{itemize}

For each locomotive \(l\), let \(\mathcal A_l^T\subseteq\mathcal A^T\) contain all shared arcs available to that locomotive and only its own virtual and locomotive-specific arcs. For a node \(u\), let \(\mathcal A_l^+(u)\) and \(\mathcal A_l^-(u)\) denote the arcs in \(\mathcal A_l^T\) leaving and entering \(u\), respectively.

For each $r\in\mathcal{R}$, the request-service subnetwork $\mathcal{A}_r^{\mathrm{load}}\subset\mathcal{A}^T$ contains the service-movement arcs generated from admissible route chains in \(\mathcal{P}_r\). The superscript ``load'' denotes request service for both consist-hauling and locomotive-only movements.
Each service-movement arc carries the first route of a selected chain, with its traversal duration and circuit--time resource-occupation set \(\Omega(\alpha)\); the linked delivery arc carries any remaining routes and inter-route waiting.

A complete realization of one request therefore follows a pickup service arc, one service-movement arc, and a delivery service arc in that order. The set \(\mathcal K_r\) contains these admissible service triplets \(k=(\alpha^p,\alpha^m,\alpha^d)\), whose linked elements are selected by the constraints below.
For each pair $(r,r')$, the repositioning subnetwork $\mathcal{A}_{r,r'}^{\mathrm{repo}}\subset\mathcal{A}^T$ is defined analogously over the route-chain set \(\mathcal{P}_{r,r'}\).
All subnetworks use arcs in $\mathcal{A}^T$ and contribute to the same circuit-occupation constraint through their resource-occupation sets.

\newcommand{\mipnotationtable}{%
\begin{table}[htbp!]
\centering
\begin{threeparttable}
\caption{Notation used in the integrated MIP formulation (M1)}
\label{tab:notation}
\footnotesize
\begin{tabularx}{\textwidth}{@{}>{\raggedright\arraybackslash}p{0.30\textwidth}X@{}}
\toprule
\multicolumn{2}{l}{\textbf{Sets and indices}} \\
\midrule
$\mathcal{L}$ & The set of locomotives (index $l$)\\
$\mathcal{R}$ & The set of operational requests requiring locomotive service (index $r$) \\
$\Gamma \subseteq \mathcal{L}\times\mathcal{R}$ & Compatible locomotive--request pairs \\
$\mathcal{V}$ & The physical nodes of infrastructure\\
$\mathcal{E}$ & The directed physical edges of infrastructure\\
$\mathcal{C}$ & Track circuits \\
$\mathcal{N}\subseteq\mathcal{C}$ & Locomotive state locations at route-chain endpoints and permitted waiting circuits \\
$\mathcal{N}^{\mathrm{wait}}\subseteq\mathcal{N}$ & State locations at which waiting is allowed \\
$\mathcal{T}=\{0,\dots,T\}$ & Discrete time indices \\
$\mathcal{N}^T=\mathcal{N}\times\mathcal{T}$ & Time--space nodes \\
$\mathcal{A}^T$ & All time-expanded arcs \\
$\mathcal{A}_l^T$ & Time-expanded arcs admissible for locomotive \(l\) \\
$\mathcal{A}_l^+(u),\ \mathcal{A}_l^-(u)$ & Arcs in $\mathcal{A}_l^T$ leaving, entering node $u$ \\
\multicolumn{2}{l}{\quad\emph{(Arc subsets below are all subsets of $\mathcal{A}^T$)}} \\
$\mathcal{A}_{r,p}^{\mathrm{serv}},\ \mathcal{A}_{r,d}^{\mathrm{serv}}$ & Pickup, delivery service arcs of request $r$ \\
$\mathcal{A}_r^{\mathrm{load}}$ & Service-movement macro arcs generated from route chains in $\mathcal{P}_r$; ``load'' denotes request service \\
$\mathcal{K}_r$ & Service triplets $k=(\alpha^p_{r,k},\alpha^m_{r,k},\alpha^d_{r,k})$ linking pickup, service movement, and delivery arcs of request $r$ \\
$\mathcal{A}^{\mathrm{repo}}$ & Repositioning arcs between admissible service endpoints \\
$\mathcal{A}_{l,r,\beta}^{\mathrm{return}}$ & Return arcs available to locomotive $l$ after delivery arc $\beta$ of request $r$ \\
$\mathcal{B}_{l,r}^{\mathrm{return},0}$ & Delivery arcs of request $r$ that require a return movement for locomotive $l$ but have no feasible return arc \\
\addlinespace
\multicolumn{2}{l}{\textbf{Parameters}} \\
\midrule
$\mathcal{V}_r^p,\ \mathcal{V}_r^d$
  & Admissible pickup and delivery location sets of request $r$ \\
$e_r$
  & Earliest pickup/service-start time of request $r$ \\
$\ell_r$
  & Planned latest completion time of request $r$; a soft stage-plan target, not a hard deadline \\
$D^{\max}$
  & Maximum completion-delay allowance defining the bounded computational domain \\
$\mathcal{T}_r^{\mathrm{serv}}$
  & Enumerated service-start domain of request $r$ in the computational model \\
$\mathcal{P}_r$
& Admissible service route-chain set of request $r$, with chain-specific endpoints in $\mathcal{V}_r^p$ and $\mathcal{V}_r^d$ \\
$\mathcal{P}_{r,r'}$
& Admissible repositioning route-chain set between the selected endpoint locations of consecutive requests \\
$P_r$
  & Service route chain selected from $\mathcal{P}_r$ within a schedule \\
$P_{r,r'}$
  & Repositioning route chain selected from $\mathcal{P}_{r,r'}$ within a schedule \\
$o_l$
  & Given initial state location of locomotive $l$ \\
$v_l^O,\ v_l^S$
  & Virtual source and sink nodes of locomotive $l$ \\
$\tau_{n,n'}$
  & Traversal time of an admissible movement from state location \(n\) to \(n'\) \\
$c_\alpha$
  & Operating-time contribution of arc $\alpha$ \\
$\Omega(\alpha)\subseteq\mathcal{C}\times\mathcal{T}$
  & Circuit--time pairs locked or occupied by arc $\alpha$ under the RLSR mechanism \\
\addlinespace
\multicolumn{2}{l}{\textbf{Decision variables}} \\
\midrule
$x_{l,r} \in \{0,1\}$
  & $1$ if locomotive $l$ serves request $r$ \\
$y_{l,\alpha} \in \{0,1\}$
  & $1$ if locomotive $l$ traverses arc $\alpha$ \\
$s_{l,r,k} \in \{0,1\}$
  & $1$ if locomotive $l$ serves request $r$ through service triplet $k$ \\
\bottomrule
\end{tabularx}
\end{threeparttable}
\end{table}
}

\newcommand{\mipformulationdetails}{%
\subsection{Arc-based MIP formulation (M1)}
\label{subsec:arc_mip_formulation}

Let \(x_{l,r}\) equal 1 if locomotive \(l\) serves request \(r\), \(y_{l,\alpha}\) equal 1 if locomotive \(l\) traverses arc \(\alpha\), and \(s_{l,r,k}\) equal 1 if locomotive \(l\) serves request \(r\) through service triplet \(k\). All three variables are binary.
Each request is assigned to one compatible locomotive, whose continuous trajectory links service, waiting, repositioning, return, and terminal movements. The selected arcs determine the pickup--delivery realization, operating-time contribution, and RLSR circuit--time occupation. Request coverage and circuit capacity couple these trajectories across locomotives. The full notation is summarized in Appendix~\ref{app:m1_details}.

\paragraph{Objective.}
\begin{equation}
  \min \sum_{l\in\mathcal{L}}\sum_{\alpha\in\mathcal{A}_l^T} c_\alpha\, y_{l,\alpha}
  \label{eq:obj}
\end{equation}
The coefficient \(c_\alpha\) is the operating-time contribution of
arc \(\alpha\). Charged movement, service, and waiting arcs contribute
their durations. For a return-to-depot request linked to an inbound
arrival, the dwell arc has zero cost, and the pickup arc charges
only the delay beyond the latest start that allows the selected
route chain, including minimum inter-route waits, to finish by the
planned latest completion time. Source and terminal arcs have zero
cost.

\paragraph{Constraints.}

\subparagraph{Group I: Request assignment.}
\begin{align}
  &\sum_{l\in\mathcal{L}} x_{l,r} = 1
  && \forall\, r\in\mathcal{R}
  \label{eq:req_cover} \\
  &x_{l,r} = 0
  && \forall\, (l,r)\notin\Gamma
  \label{eq:compat} \\
  &y_{l,\alpha}=0
  && \forall\, l\in\mathcal L,\ \alpha\in\mathcal A^T\setminus\mathcal A_l^T
  \label{eq:arc_admissibility}
\end{align}
Each request is covered by exactly one compatible locomotive
(\cref{eq:req_cover,eq:compat}), while \cref{eq:arc_admissibility} excludes virtual, locomotive-specific, or otherwise unavailable arcs from locomotive \(l\)'s trajectory.

\subparagraph{Group II: Time--space network constraints.}
\begin{align}
  &\sum_{\alpha\in\mathcal{A}_l^+(u)} y_{l,\alpha}
   -\sum_{\alpha\in\mathcal{A}_l^-(u)} y_{l,\alpha} = 0
  && \forall\, l\in\mathcal{L},\ u\in\mathcal{N}^T
  \label{eq:flow_balance} \\
  &\sum_{\alpha\in\mathcal{A}_l^+(v_l^O)} y_{l,\alpha} = 1
  && \forall\, l\in\mathcal{L}
  \label{eq:source_out} \\
  &\sum_{\alpha\in\mathcal{A}_l^-(v_l^S)} y_{l,\alpha} = 1
  && \forall\, l\in\mathcal{L}
  \label{eq:sink_in}
\end{align}
\Cref{eq:flow_balance,eq:source_out,eq:sink_in} impose a flow from $v_l^O$ to $v_l^S$, ensuring a time-consistent trajectory over $\mathcal{A}_l^T$ for each locomotive.

\newcommand{\mipservicelinkingdetails}{%
\subparagraph{Group III: Service execution.}

For locomotive \(l\), request \(r\), and an admissible delivery arc \(\beta\in\mathcal A_{r,d}^{\mathrm{serv}}\cap\mathcal A_l^T\),
let \(\mathcal A_{l,r,\beta}^{\mathrm{return}}\) contain the feasible arcs that start at the terminal time--space node of \(\beta\) and perform the required return to \(l\)'s prescribed waiting line.
Let \(\mathcal B_{l,r}^{\mathrm{return},0}\) contain those delivery arcs for which this return is required but
\(\mathcal A_{l,r,\beta}^{\mathrm{return}}=\emptyset\).

\begin{align}
  &\sum_{k\in\mathcal{K}_r} s_{l,r,k} = x_{l,r}
  && \forall\, l\in\mathcal{L},\ r\in\mathcal{R}
  \label{eq:pick_one_start} \\
  &s_{l,r,k} \le y_{l,\alpha^p}
  && \forall\, l\in\mathcal{L},\ r\in\mathcal{R},\
     k=(\alpha^p,\alpha^m,\alpha^d)\in\mathcal{K}_r
  \label{eq:start_implies_traverse} \\
  &\sum_{\alpha\in\mathcal{A}_{r,p}^{\mathrm{serv}}} y_{l,\alpha} = x_{l,r}
  && \forall\, l\in\mathcal{L},\ r\in\mathcal{R}
  \label{eq:pickup_once} \\
  &\sum_{\alpha\in\mathcal{A}_r^{\mathrm{load}}} y_{l,\alpha} = x_{l,r}
  && \forall\, l\in\mathcal{L},\ r\in\mathcal{R}
  \label{eq:load_once} \\
  &\sum_{\alpha\in\mathcal{A}_{r,d}^{\mathrm{serv}}} y_{l,\alpha} = x_{l,r}
  && \forall\, l\in\mathcal{L},\ r\in\mathcal{R}
  \label{eq:delivery_once} \\
  &y_{l,\alpha} \le x_{l,r}
  && \forall\, l\in\mathcal{L},\ r\in\mathcal{R},\
     \alpha\in
      \mathcal{A}_{r,p}^{\mathrm{serv}}
      \cup \mathcal{A}_{r,d}^{\mathrm{serv}}
      \cup \mathcal{A}_r^{\mathrm{load}}
  \label{eq:only_if_assigned} \\
  &y_{l,\alpha^m} \ge s_{l,r,k}
  && \forall\, l\in\mathcal{L},\ r\in\mathcal{R},\
     k=(\alpha^p,\alpha^m,\alpha^d)\in\mathcal{K}_r
  \label{eq:triplet_load} \\
  &y_{l,\alpha^d} \ge s_{l,r,k}
  && \forall\, l\in\mathcal{L},\ r\in\mathcal{R},\
     k=(\alpha^p,\alpha^m,\alpha^d)\in\mathcal{K}_r
  \label{eq:triplet_delivery} \\
  &\sum_{\alpha\in\mathcal{A}_{l,r,\beta}^{\mathrm{return}}} y_{l,\alpha} \ge y_{l,\beta}
  && \forall\, l\in\mathcal{L},\ r\in\mathcal{R},\
     \beta\in\mathcal{A}_{r,d}^{\mathrm{serv}}:
     \mathcal{A}_{l,r,\beta}^{\mathrm{return}}\neq\emptyset
  \label{eq:push_return} \\
  &y_{l,\beta}=0
  && \forall\, l\in\mathcal{L},\ r\in\mathcal{R},\
     \beta\in\mathcal{B}_{l,r}^{\mathrm{return},0}
  \label{eq:push_return_unavailable}
\end{align}
\Cref{eq:pick_one_start,eq:start_implies_traverse,eq:pickup_once,eq:load_once,eq:delivery_once,eq:triplet_load,eq:triplet_delivery} select one service triplet for each assigned request and activate its linked pickup, service-movement, and delivery arcs.
The service-movement equality in \cref{eq:load_once} is over the service-movement arc set \(\mathcal A_r^{\mathrm{load}}\): each selected \(\alpha^m\) represents the first route of a service chain, while the linked delivery arc represents any remaining routes. Both arcs contribute their circuit--time occupation through \(\Omega(\alpha)\) in \cref{eq:circuit_capacity}.
\Cref{eq:only_if_assigned} restricts request-specific arcs to assigned pairs.

Different route chains or delivery realizations correspond to distinct \(k\in\mathcal K_r\), even when they share the same physical pickup location and start time. The variable \(s_{l,r,k}\) therefore selects one complete service realization.
\Cref{eq:push_return,eq:push_return_unavailable} enforce required return movements after delivery arcs that must return to a waiting line.
The timing of pickup, service movement, delivery, waiting, return, and repositioning is encoded directly by the selected time-expanded arcs and by flow conservation.
}

\mipservicelinkingdetails

\subparagraph{Group IV: Global track-circuit capacity.}
\begin{align}
  \sum_{l\in\mathcal{L}}
  \sum_{\substack{\alpha\in\mathcal{A}_l^T\\(c,t)\in\Omega(\alpha)}}
  y_{l,\alpha} \le 1
  && \forall\,(c,t)\in\mathcal{C}\times\mathcal{T}
  \label{eq:circuit_capacity}
\end{align}
Each circuit--time cell is occupied by at most one locomotive. The constraint acts on all admissible arcs in $\mathcal{A}_l^T$, so service, return, repositioning, deadheading, and waiting movements are treated uniformly. For a route arc, \(\Omega(\alpha)\) contains the circuit--time pairs locked from route setting until their corresponding section-release times. Capacity is thus applied to the full RLSR lock interval, including times when the locomotive occupies another position along the route.

\newcommand{\mipdomainconstraints}{%
\subparagraph{Domain constraints.}
\begin{align}
  &x_{l,r} \in \{0,1\} && \forall\, l\in\mathcal{L},\ r\in\mathcal{R} \label{eq:domain_x} \\
  &y_{l,\alpha} \in \{0,1\} && \forall\, l\in\mathcal{L},\ \alpha\in\mathcal{A}^T \label{eq:domain_y} \\
  &s_{l,r,k} \in \{0,1\} && \forall\, l\in\mathcal{L},\ r\in\mathcal{R},\ k\in\mathcal{K}_r \label{eq:domain_s}
\end{align}
}

\mipdomainconstraints
}

\mipformulationdetails

\subsection{Decomposition motivation}
\label{subsec:decomposition_motivation}

The arc-flow variables \(y_{l,\alpha}\) in M1 connect request assignment to its microscopic execution. Assigning another request to a locomotive changes the possible service orders and the movements needed to connect them. Their duration and circuit--time occupation depend on the selected routes and service times, so evaluating an assignment or service order still requires constructing its microscopic schedule. Lagrangian relaxation of request-covering or circuit--time capacity constraints leaves locomotive path construction in the subproblems. Benders-like frameworks have been used for train dispatching and integrated yard planning \citep{Lamorgese2016,HAN2025partb}. In an assignment-based Benders decomposition of STARP, the routing subproblem would still coordinate multiple locomotive trajectories because their movements compete for the same circuit--time resources.

We use complete locomotive schedules as columns so that each candidate duty carries its own feasible routing realization and operating-time contribution. This representation places locomotive continuity and the joint construction of service sequences, routes, and times within the pricing subproblem. The selected routes and movement times determine which circuit--time cells each schedule occupies. The master uses these occupations to enforce shared track capacity across locomotives while selecting schedules that cover all requests. Assignment and sequencing remain endogenous through this selection: changing a selected schedule can change both the requests served by that locomotive and their execution order.

\section{Solution approach}
\label{sec:algo}

We reformulate M1 using complete locomotive schedules as columns and solve the resulting model by branch-price-and-cut. The master
coordinates request coverage and shared track-circuit capacity, while pricing constructs schedules for individual locomotives.

\newcommand{\algorithmnotationtable}{%
\begin{table}[htbp!]
\centering
\begin{threeparttable}
\caption{Additional notation used in the solution approach}
\label{tab:alg_notation}
\small
\begin{tabularx}{\textwidth}{@{}>{\raggedright\arraybackslash}p{0.32\textwidth}X@{}}
\toprule
\multicolumn{2}{l}{\textbf{Path-based reformulation and master problem (\Cref{subsec:model2})}} \\
\midrule
$\mathcal{F}_l$ & Set of all feasible schedules for locomotive $l$ \\
$\mathcal{F}'_l$ & Current column pool of locomotive $l$ in the RMP \\
$a_{r,f}$ & $1$ if schedule $f$ serves request $r$, and $0$ otherwise \\
$b_{c,t,f}$ & $1$ if schedule $f$ occupies circuit--time cell $(c,t)$, and $0$ otherwise \\
\(\Omega_f\) & Circuit--time resource-occupation set of schedule column \(f\); equivalently, \(b_{c,t,f}=1\) if \((c,t)\in\Omega_f\) \\
$c_f$ & Total operating-time contribution of schedule $f$ \\
$\lambda_{l,f}$ & $1$ if schedule $f\in\mathcal{F}_l$ is selected for locomotive $l$ \\
\addlinespace
\multicolumn{2}{l}{\textbf{Dual variables and reduced costs (\Cref{subsubsec:path M2,sec:cg framework})}} \\
\midrule
$\pi_r$ & Dual variable associated with the RMP request-covering row \\
$\mu_{c,t}$ & Dual variable associated with the RMP circuit--time capacity row \\
$\sigma_l$ & Dual variable associated with the RMP locomotive-convexity row \\
$\bar c_{l,f}$ & Reduced cost of schedule $f$ for locomotive $l$ \\
\(\Delta\bar c\) & Reduced-cost increment induced by a schedule extension in the pricing algorithm \\
\addlinespace
\multicolumn{2}{l}{\textbf{Pricing problem and labeling (\Cref{subsubsec:exact_schedule_pricing})}} \\
\midrule
$\mathcal{R}^C$ & Set of requests already completed in a partial schedule label \\
$\mathcal{S}$ & Sequence of schedule steps already selected in a partial label \\
$\Omega$ & Circuit--time resource-occupation set accumulated by a partial label \\
\(\Omega^{\mathrm{eff}}_t\) & Effective resource-occupation set after discarding circuit--time pairs earlier than time \(t\) \\
$L=(v,t,\mathcal{R}^C,\mathcal{S},\Omega,\gamma,\bar c)$ & Schedule-prefix label used in the dynamic programming algorithm \\
\(h(L)\) & Number of remaining compatible requests used to bound the tail length \\
\(c_r^{\min},U_r^\mu\) & Lower bound on charged service cost and upper bound on positive resource-price contributions for request \(r\) \\
\(G_r^{\max}\) & Optimistic independent reduced-cost gain from serving request \(r\) \\
\(\underline B(L,e)\) & Reduced-cost lower bound for completions of label \(L\) starting with extension \(e\) \\
\addlinespace
\multicolumn{2}{l}{\textbf{Conflict-guided cut separation and pricing (\Cref{subsec:cut_separation})}} \\
\midrule
\(W,q,\kappa(W)\) & Compact circuit--time resource set, integer divisor, and residual occupation capacity used in a rounded resource cut \\
\(\alpha_{W,q}(f)\) & Coefficient of schedule \(f\) in the rounded resource cut induced by \((W,q)\) \\
\(G^n=(V^n,E^n),Q,\chi(f)\) & Node-local conflict graph, clique of mutually incompatible path patterns, and path pattern represented by schedule \(f\) \\
\(\beta_Q(f)\) & Coefficient of schedule \(f\) in the local path-clique cut induced by clique \(Q\) \\
\(\eta_{W,q}\) & Dual value of an active rounded resource cut induced by \((W,q)\) \\
\(\rho_Q\) & Dual value of a retained node-local path-clique row, evaluated for completed columns or matching path patterns \\
\addlinespace
\multicolumn{2}{l}{\textbf{Branching (\Cref{subsec:branching})}} \\
\midrule
$x_{l,r}$ &  Induced assignment value \\
$\varphi_{r,r'}$ & Value indicating whether requests $r$ and $r'$ are jointly covered by the same locomotive schedule in the current fractional RMP solution \\
\(\zeta_{c,t}\) & Induced occupation value of circuit--time pair \((c,t)\) in the current fractional RMP solution \\
\addlinespace
\multicolumn{2}{l}{\textbf{Root incumbent construction (\Cref{subsec:root_incumbent})}} \\
\midrule
$\mathcal{L}_r$ & Eligible locomotive set for request $r$, i.e.,
$\mathcal{L}_r := \{\, l \in \mathcal{L} : (l,r)\in \Gamma \,\}$ \\
\bottomrule
\end{tabularx}
\end{threeparttable}
\end{table}
}

\subsection{Dantzig--Wolfe reformulation}
\label{subsec:model2}

\subsubsection{Structure of feasible locomotive schedules}

Let \(\mathcal F_l\) consist of all source-to-sink trajectories satisfying the locomotive-specific constraints of M1 on the same
bounded time-expanded domain, with the same admissible route chains
and transitions. Each trajectory occupies any circuit--time cell
at most once across its component arcs, as required by \eqref{eq:circuit_capacity}.
Each column specifies which requests locomotive \(l\) serves, their order, their route chains and timing, and all intervening movements and waits. Its objective coefficient is the sum of the operating-time contributions of these time-expanded steps. Columns serving the same request subset may have different service orders or routing realizations, with different objective contributions and circuit--time occupations. Each schedule is feasible for its locomotive; compatibility with the schedules of other locomotives is enforced by the master. The set also contains an idle column \(f_l^{\emptyset}\), which serves no request, occupies no circuit--time resource, and has zero duration. This column represents an unused locomotive and is included in the initial column pool of the restricted master problem (RMP) for locomotive \(l\).
\Cref{fig:path_like_column} illustrates how service and repositioning paths form one complete locomotive schedule.

\newcommand{\schedulecolumnfigure}{%
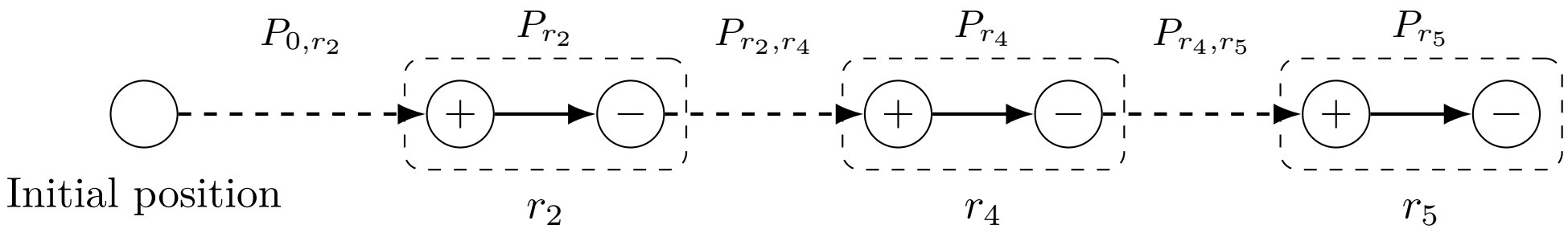
\begin{figure}[htbp!]
\centering
\begin{tikzpicture}[
  font=\small,
  milestone/.style={circle, draw, inner sep=0pt, minimum size=5.5mm},
  reqbox/.style={draw, dashed, rounded corners, inner sep=5pt},
  seg/.style={-Latex, thick},
  det/.style={-Latex, thick, dashed},
  note/.style={font=\footnotesize, align=center}
]

\node[milestone] (s) at (0,0) {};
\node[below=3pt of s, align=center] {Initial position};

\node[milestone] (r2p) at (2.6,0) {$+$};
\node[milestone] (r2d) at (4.0,0) {$-$};
\draw[seg] (r2p) -- node[above=12pt, font=\footnotesize] {$P_{r_2}$} (r2d);
\node[reqbox, fit=(r2p)(r2d)] (box2) {};
\node[below=3pt of box2] {$r_2$};

\node[milestone] (r4p) at (6.2,0) {$+$};
\node[milestone] (r4d) at (7.6,0) {$-$};
\draw[seg] (r4p) -- node[above=12pt, font=\footnotesize] {$P_{r_4}$} (r4d);
\node[reqbox, fit=(r4p)(r4d)] (box4) {};
\node[below=3pt of box4] {$r_4$};

\node[milestone] (r5p) at (9.8,0) {$+$};
\node[milestone] (r5d) at (11.2,0) {$-$};
\draw[seg] (r5p) -- node[above=12pt, font=\footnotesize] {$P_{r_5}$} (r5d);
\node[reqbox, fit=(r5p)(r5d)] (box5) {};
\node[below=3pt of box5] {$r_5$};

\draw[det] (s) -- node[above=10pt, font=\footnotesize] {$P_{0,r_2}$} (r2p);
\draw[det] (r2d) -- node[above=10pt, font=\footnotesize] {$P_{r_2,r_4}$} (r4p);
\draw[det] (r4d) -- node[above=10pt, font=\footnotesize] {$P_{r_4,r_5}$} (r5p);

\end{tikzpicture}
\caption{Service and repositioning paths in a locomotive schedule.
Symbols \(+\) and \(-\) denote pickup and delivery events.
Solid arrows represent service paths, and dashed arrows represent repositioning paths.}
\label{fig:path_like_column}
\end{figure}
}

\schedulecolumnfigure

\subsubsection{Path-based model (M2)}
\label{subsubsec:path M2}

Each feasible locomotive schedule supplies the master with the coverage, resource use, and cost of one joint assignment, sequencing, and routing choice.
Define the following parameters:
\begin{itemize}
    \item $a_{r,f} = 1$ if schedule $f$ serves request $r \in \mathcal{R}$, and $0$ otherwise,
    \item $b_{c,t,f} = 1$ if schedule $f$ occupies circuit--time pair $(c,t) \in \mathcal{C} \times \mathcal{T}$, and $0$ otherwise,
    \item \(c_f\) is the operating-time contribution of schedule \(f\), computed using the arc costs defined in \Cref{subsec:arc_mip_formulation}.
\end{itemize}

Introduce binary variable $\lambda_{l,f}$ equal to 1 if locomotive $l$ selects schedule $f$.
The path-based master problem under the Dantzig--Wolfe (DW) reformulation is:

\begin{align}
\min \quad
    & \sum_{l \in \mathcal{L}} \sum_{f \in \mathcal{F}_l} c_f \lambda_{l,f} \label{eq:m2_obj}\\
\text{s.t.} \quad
    & \sum_{l \in \mathcal{L}} \sum_{f \in \mathcal{F}_l} a_{r,f} \lambda_{l,f} = 1
    && \forall r \in \mathcal{R} \label{eq:mp_assign}\\
    & \sum_{l \in \mathcal{L}} \sum_{f \in \mathcal{F}_l} b_{c,t,f} \lambda_{l,f} \le 1
    && \forall (c,t) \in \mathcal{C} \times \mathcal{T} \label{eq:mp_capacity}\\
    & \sum_{f \in \mathcal{F}_l} \lambda_{l,f} = 1
    && \forall l \in \mathcal{L} \label{eq:mp_loco}\\
    & \lambda_{l,f} \in \{0,1\}
    && \forall l\in\mathcal L,\ f\in\mathcal F_l \label{eq:m2_domain}.
\end{align}

The objective \eqref{eq:m2_obj} minimizes the total operating-time contribution of the selected schedules. \Cref{eq:mp_assign} ensures that each request is served exactly once, and \cref{eq:mp_loco} selects one schedule for each locomotive, including the idle option. Together, these constraints determine the locomotive assigned to each request; its service order, route, and timing follow from the selected column. \Cref{eq:mp_capacity} enforces circuit--time capacity under RLSR, coordinating these duty choices across locomotives. This column representation applies to humping, pull-out, and line locomotives. Their feasible duties, route-chain sets, and duration parameters determine which schedules are available to each locomotive. Line locomotive arrival or departure duties use the same schedule-column convention.

\subsubsection{Equivalence to M1}
\label{subsubsec:m1_m2_equivalence}

The model with objective \eqref{eq:m2_obj} and constraints
\eqref{eq:mp_assign}--\eqref{eq:m2_domain}, denoted M2, is the integer Dantzig--Wolfe master problem. Each column is a complete feasible locomotive path over the time-expanded network used by M1, making M2 a path-based reformulation of that model.
Under the same bounded discrete computational domain, including the same time-expanded network, service-start domains, route-chain sets, and finite time horizon, M1 and M2 have the same optimal objective value.

\newcommand{\proofmipdw}{%
Each selected column \(f\in\mathcal F_l\) defines a feasible time-expanded path for locomotive \(l\). Since each circuit--time
cell is occupied by at most one arc of this path, \(b_{c,t,f}=\sum_{\alpha\in f}\mathbf{1}\{(c,t)\in\Omega(\alpha)\}\).
To construct the corresponding M1 solution, set \(y_{l,\alpha}=1\) for the arcs in \(f\), \(x_{l,r}=1\) for the requests served by \(f\),
and \(s_{l,r,k}=1\) for its selected service triplets. Set all remaining variables for locomotive \(l\) to zero. This construction
preserves request coverage, circuit--time occupation, and operating cost.
The idle column \(f_l^{\emptyset}\) corresponds exactly to the direct source--sink arc \((v_l^O,v_l^S)\) in M1.

Conversely, consider an integer feasible M1 solution. Temporarily set aside the zero-duration pickup and delivery self-loops, which
contribute equally to the incoming and outgoing flow at their nodes.
All other physical arcs advance time, so the unit source--sink flow forms a single trajectory for each locomotive. The selected service
triplets place the pickup and delivery arcs back at their corresponding nodes on that trajectory. The resulting trajectories are schedules in
\(\mathcal F_l\). Selecting them in M2 preserves request coverage, circuit--time occupation, and operating cost.
}
\proofmipdw

\subsection{Column generation framework}
\label{sec:cg framework}

\subsubsection{Restricted master problem}

At each BPC node, the RMP restricts M2 to the current column pools \(\mathcal F'_l\subseteq\mathcal F_l\) and relaxes the column variables
to \(\lambda_{l,f}\ge 0\). It replaces the exact request-coverage constraints \eqref{eq:mp_assign} with
\[
\sum_{l\in\mathcal L}\sum_{f\in\mathcal F'_l}
a_{r,f}\lambda_{l,f}\ge 1
\qquad \forall r\in\mathcal R.
\]
Node-specific branch restrictions and active cut rows are appended to this core RMP.

Let $\pi_r$ denote the dual variable associated with the request-covering row, $\mu_{c,t}$ the dual variable associated with the circuit--time capacity row, and $\sigma_l$ the dual variable associated with the locomotive convexity row. Under this minimization convention, $\pi_r\ge0$, $\mu_{c,t}\le0$, and $\sigma_l$ is free; duals of active cut rows written with a ``$\le$'' sense are likewise nonpositive. For the core RMP without active cut or branch rows, the reduced cost of a schedule $f \in \mathcal{F}_l$ is

\begin{equation}
\bar c_{l,f} = c_f - \sum_{r \in \mathcal{R}} \pi_r a_{r,f}
-
\sum_{(c,t) \in \mathcal{C} \times \mathcal{T}}  \mu_{c,t} b_{c,t,f}
-
\sigma_l. \label{eq:reduced cost}
\end{equation}

For each locomotive \(l\), pricing minimizes reduced cost over \(\mathcal F_l\). Negative reduced-cost schedules are added to the RMP; its objective is used as a node lower bound only after exact pricing finds none.

\subsubsection{Rounded time--space resource cuts}
\label{subsubsec:global_rounded_resource_cuts}

Let \(W\subseteq \mathcal C\times\mathcal T\) be a compact set of circuit--time resources and let \(\kappa(W)\) denote its residual occupation capacity after fixed input occupations outside the remaining column selection are deducted. These fixed occupations are unchanged throughout the BPC tree. Writing \(u_{c,t}\in\{0,1\}\) for the residual capacity available to these columns gives \(\kappa(W)=\sum_{(c,t)\in W}u_{c,t}\). Occupations represented by columns still in the master remain on the left-hand side and are not deducted again. The set \(W\) need not be a single connected time window. It may represent a temporal extension of one circuit, such as \(\{(c,t),(c,t+1),\ldots,(c,t+h)\}\), or a cross-space bottleneck set containing several circuit--time resources that are repeatedly visited by the same fractional schedules. This construction allows \(W\) to capture the coupled occupation of several circuits over time under RLSR movements.

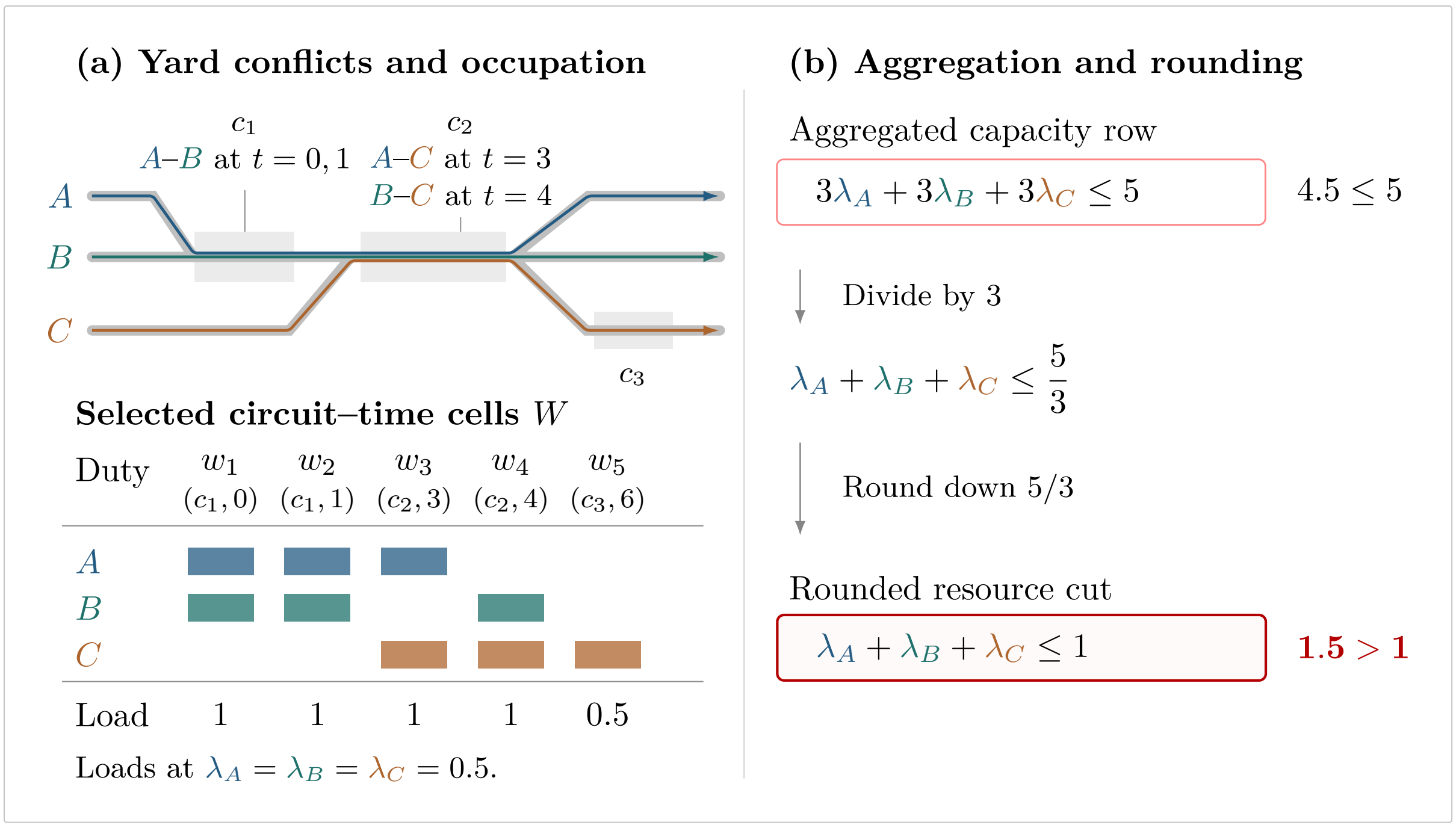
\begin{figure}[htbp]
\centering
\colorlet{cutA}{starpBlue}
\colorlet{cutB}{starpTeal!82!black}
\colorlet{cutC}{starpOrange!84!black}
\def\cutLamA{\textcolor{cutA}{\lambda_A}}
\def\cutLamB{\textcolor{cutB}{\lambda_B}}
\def\cutLamC{\textcolor{cutC}{\lambda_C}}
\resizebox{\linewidth}{!}{%
\begin{tikzpicture}[
  x=1cm,y=1cm,font=\small,
  rail/.style={black!25,line width=3.05pt,line cap=round},
  duty/.style={
    -{Latex[length=1.7mm,width=1.1mm]},line width=0.85pt,rounded corners=1pt
  },
  roundingarrow/.style={-{Latex[length=1.5mm]},line width=0.45pt,black!48},
  cutrule/.style={black!45,line width=0.35pt},
  cutbox/.style={
    draw=red!70!black,line width=0.75pt,rounded corners=2pt,
    inner xsep=4mm,inner ysep=1.90mm,text width=4.25cm,align=left
  }
]
\node[anchor=west,font=\small\bfseries] at (0,7.56)
  {(a) Yard conflicts and occupation};
\node[anchor=west,font=\small\bfseries] at (7.37,7.56)
  {(b) Aggregation and rounding};
\draw[black!18,line width=0.35pt] (7.05,0.18) -- (7.05,7.30);

\fill[black!8] (1.37,5.31) rectangle (2.40,5.83);
\fill[black!8] (3.09,5.31) rectangle (4.59,5.83);
\fill[black!8] (5.50,4.62) rectangle (6.31,5.00);
\draw[rail] (0.31,6.20) -- (0.94,6.20) -- (1.36,5.57);
\draw[rail] (0.31,5.57) -- (6.80,5.57);
\draw[rail] (0.31,4.81) -- (2.35,4.81) -- (2.99,5.57);
\draw[rail] (4.65,5.57) -- (5.44,6.20) -- (6.80,6.20);
\draw[rail] (4.65,5.57) -- (5.42,4.81) -- (6.80,4.81);

\draw[duty,cutA] (0.31,6.20) -- (0.94,6.20) -- (1.36,5.61)
  -- (4.65,5.61) -- (5.44,6.20) -- (6.80,6.20);
\draw[duty,cutB] (0.31,5.57) -- (6.80,5.57);
\draw[duty,cutC] (0.31,4.81) -- (2.35,4.81) -- (2.99,5.53)
  -- (4.65,5.53) -- (5.42,4.81) -- (6.80,4.81);

\node[anchor=east,text=cutA] at (0.25,6.20) {\(A\)};
\node[anchor=east,text=cutB] at (0.25,5.57) {\(B\)};
\node[anchor=east,text=cutC] at (0.25,4.81) {\(C\)};

\draw[cutrule] (1.89,5.83) -- (1.89,6.26);
\node[anchor=south,align=center,font=\footnotesize] at (1.89,6.29) {%
  \(c_1\)\\
  \textcolor{cutA}{\(A\)}--\textcolor{cutB}{\(B\)} at \(t=0,1\)};
\draw[cutrule] (4.12,5.83) -- (4.12,5.98);
\node[anchor=south,align=center,font=\footnotesize] at (4.12,5.97) {%
  \(c_2\)\\
  \textcolor{cutA}{\(A\)}--\textcolor{cutC}{\(C\)} at \(t=3\)\\
  \textcolor{cutB}{\(B\)}--\textcolor{cutC}{\(C\)} at \(t=4\)};
\node[anchor=north,font=\footnotesize] at (5.90,4.55) {\(c_3\)};

\node[anchor=west,font=\small\bfseries] at (0,3.96)
  {Selected circuit--time cells \(W\)};
\node[anchor=west] at (0,3.34) {Duty};
\foreach \j/\ct in {
  1/{(c_1,0)},2/{(c_1,1)},3/{(c_2,3)},4/{(c_2,4)},5/{(c_3,6)}
}{
  \pgfmathsetmacro{\xx}{1.64+1.00*(\j-1)}
  \node at (\xx,3.42) {\(w_{\j}\)};
  \node[font=\scriptsize] at (\xx,3.05) {\(\ct\)};
}
\draw[cutrule] (0,2.79) -- (6.63,2.79);
\foreach \sched/\yy/\tone in {A/2.42/cutA,B/1.94/cutB,C/1.46/cutC}{
  \node[anchor=west,text=\tone] at (0,\yy) {\(\sched\)};
}
\foreach \j/\yy/\tone in {
  1/2.42/cutA,2/2.42/cutA,3/2.42/cutA,
  1/1.94/cutB,2/1.94/cutB,4/1.94/cutB,
  3/1.46/cutC,4/1.46/cutC,5/1.46/cutC}{
  \pgfmathsetmacro{\xx}{1.64+1.00*(\j-1)}
  \fill[\tone!75] ({\xx-0.34},{\yy-0.14})
    rectangle ({\xx+0.34},{\yy+0.14});
}
\draw[cutrule] (0,1.18) -- (6.63,1.18);
\node[anchor=west] at (0,0.84) {Load};
\foreach \j/\load in {1/1,2/1,3/1,4/1,5/0.5}{
  \pgfmathsetmacro{\xx}{1.64+1.00*(\j-1)}
  \node at (\xx,0.84) {\(\load\)};
}
\node[anchor=west,font=\footnotesize] at (0,0.28)
  {Loads at \(\cutLamA=\cutLamB=\cutLamC=0.5\).};

\node[anchor=west] at (7.38,6.86) {Aggregated capacity row};
\node[cutbox,draw=red!48!white,line width=0.5pt,anchor=west] at (7.38,6.24)
  {\(3\cutLamA+3\cutLamB+3\cutLamC\le 5\)};
\node[anchor=west] at (12.63,6.24) {\(4.5\le 5\)};

\draw[roundingarrow] (7.63,5.44) -- (7.63,4.87);
\node[anchor=west,font=\footnotesize] at (7.93,5.15)
  {Divide by \(3\)};
\node[anchor=west] at (7.38,4.31)
  {\(\cutLamA+\cutLamB+\cutLamC\le \dfrac{5}{3}\)};
\draw[roundingarrow] (7.63,3.65) -- (7.63,2.69);
\node[anchor=west,font=\footnotesize] at (7.93,3.17)
  {Round down \(5/3\)};

\node[anchor=west] at (7.38,2.15) {Rounded resource cut};
\node[cutbox,fill=red!2,anchor=west] at (7.38,1.53)
  {\(\cutLamA+\cutLamB+\cutLamC\le 1\)};
\node[anchor=west,text=red!70!black] at (12.63,1.53)
  {\(\mathbf{1.5>1}\)};
\draw[black!23,line width=0.35pt,rounded corners=0.8pt]
  ([xshift=-3mm,yshift=-3mm]current bounding box.south west)
  rectangle
  ([xshift=3mm,yshift=3mm]current bounding box.north east);
\end{tikzpicture}%
}
\caption{A rounded resource cut for three locomotive duties.
The yard schematic marks pairwise conflicts, and the matrix shows the
cells locked in \(W\).}
\label{fig:rounded_resource_example}
\end{figure}

For a schedule column \(f\), let \(\Omega_f\subseteq \mathcal C\times\mathcal T\) be its microscopic circuit--time resource-occupation set. Given an integer divisor \(q\ge 2\), the coefficient of \(f\) in the rounded resource cut is
\[
    \alpha_{W,q}(f)
    =
    \left\lfloor
        \frac{|\Omega_f\cap W|}{q}
    \right\rfloor .
\]
The corresponding rounded resource cut is
\begin{equation}
    \sum_{l\in\mathcal L}
    \sum_{f\in\mathcal F_l}
        \alpha_{W,q}(f)\lambda_{l,f}
    \le
    \left\lfloor
        \frac{\kappa(W)}{q}
    \right\rfloor .
    \label{eq:global_rounded_resource_cut}
\end{equation}
In any integer feasible schedule selection, the total occupation of
\(W\) by the selected columns is at most \(\kappa(W)\). After division by \(q\), rounding down each column's occupation count before summing gives a value no greater than rounding down the total, which yields the Chv\'atal--Gomory inequality \eqref{eq:global_rounded_resource_cut}.
The construction is analogous to subset-row inequalities derived from machine--time capacity rows in open-shop scheduling \citep{EmdeLysgaard2026}.
The fractional schedule selection in \Cref{fig:rounded_resource_example}
satisfies all five individual circuit--time capacity constraints.
The rounded inequality for \(q=3\) excludes this selection.

Let \(\eta_{W,q}\le 0\) denote the dual variable of
\eqref{eq:global_rounded_resource_cut}. The cut contributes
\(-\eta_{W,q}\alpha_{W,q}(f)\) to the reduced cost of schedule \(f\).
The capacity constraints used to derive \eqref{eq:global_rounded_resource_cut} are common to all BPC nodes,
so the cut is valid throughout the tree. During pricing, its coefficient is computed from the number of distinct circuit--time cells in \(W\) occupied by the schedule.

\Cref{subsubsec:feedback_guided_cut_management} describes how
violated path cliques guide the selection of \(W\) and \(q\).

\subsubsection{Exact schedule-pricing algorithm}
\label{subsubsec:exact_schedule_pricing}

For each locomotive \(l\in\mathcal L\), the pricing subproblem finds a feasible schedule of minimum reduced cost under the current node restrictions. Pricing adds the dual contributions of active cuts and branching rows to the reduced cost in \eqref{eq:reduced cost}. With the RMP duals, active cuts, and node restrictions fixed for each pricing call, the subproblems are independent across locomotives.

\newcommand{\pricingrecursiondetails}{%
The pricing problem has the structure of an elementary shortest path problem with resource constraints. We explore its finite schedule domain by label setting.
Each label records a partial locomotive duty and the information
needed to extend and score it. A bundled extension selects an
admissible service path from pickup through delivery and records the
occupation induced by all appended schedule steps. The network
topology enforces pickup--delivery precedence, and the set of
completed requests enforces elementarity. A schedule prefix is
defined as
\begin{align}
    L = (v,t,\mathcal{R}^C,\mathcal{S},\Omega,\gamma,\bar c),
\end{align}
where
\begin{itemize}
    \item \((v,t) \in \mathcal{N}^T\) is the current time--space node,
    \item \(\mathcal{R}^C \subseteq \mathcal R\) is the set of completed requests,
    \item \(\mathcal{S}\) is the sequence of schedule steps already selected,
    \item \(\Omega\subseteq\mathcal C\times\mathcal T\) is the circuit--time resource-occupation set induced by the prefix,
    \item \(\gamma\) is the accumulated operating-time contribution,
    \item \(\bar c\) is the accumulated reduced cost.
\end{itemize}

The recursion applies to dynamically priced locomotive blocks,
whose admissible task variants reflect the relevant humping, pull-out, or line-locomotive duties. Blocks represented by directly enumerated admissible schedule sets use the same complete-column reduced-cost evaluation.

The algorithm starts from the initial label
\begin{align}
    L^0 = (o_l,0,\emptyset,\emptyset,\emptyset,0,-\sigma_l),
\end{align}
where \(o_l\) is the initial waiting location of a dynamically priced yard-locomotive block and \(\sigma_l\) is the dual value of its convexity constraint.

Given a label \(L=(v,t,\mathcal{R}^C,\mathcal{S},\Omega,\gamma,\bar c)\), let \(e\) be an admissible extension that appends one task variant and produces label \(L'\). Let \(\gamma_e\) be the total operating-time contribution of the schedule steps appended by \(e\), and define the newly completed requests and newly occupied resources as
\begin{equation}
    \mathcal R_e = \mathcal R^{C'}\setminus\mathcal R^C \qquad \text{and}\qquad
    \Omega_e = \Omega'\setminus\Omega.
\end{equation}
For a service extension completing request \(r\), \(\mathcal R_e=\{r\}\),
so the request-covering dual \(\pi_r\) enters the reduced-cost update once.

Let \(\delta_e\) denote the incremental dual adjustment of active pricing-compatible cut or master rows that is evaluable from the label prefix and has not already been absorbed into the effective request or resource prices. The resulting label is
\begin{align}
    L'=(v',t',\mathcal{R}^{C'},\mathcal{S}',\Omega',\gamma',\bar c'),
\end{align}
where the operating-time contribution and reduced cost are updated by
\begin{align}
    \gamma' &= \gamma + \gamma_e,\\
    \bar c' &= \bar c + \gamma_e
    - \sum_{r'\in\mathcal R_e}\pi_{r'}
    - \sum_{(h,\tau)\in\Omega_e}\mu_{h,\tau}
    - \delta_e.
\end{align}
For the base pricing recursion, \(\delta_e=0\). Active rounded resource cuts contribute to \(\delta_e\) through the sum of each prefix-evaluable cut-coefficient change multiplied by its dual price. Contributions that depend on a complete path pattern, including retained path-clique rows, are evaluated only when a completed label is converted into a schedule column.
The completed-request set is updated as
\begin{align}
\mathcal{R}^{C'}=
\begin{cases}
\mathcal{R}^C \cup \{r\}, & \text{if request }r\text{ is completed by the extension},\\
\mathcal{R}^C, & \text{otherwise.}
\end{cases}
\end{align}
Each service extension selects a request outside \(\mathcal R^C\), so each request is served at most once.
The step sequence \(\mathcal S\) records the service order and the associated routes and timing.

The label extension process continues until no unchecked candidate label remains. Each nonempty label that satisfies the node's complete-schedule restrictions can be converted into a schedule column, and any such column with negative reduced cost is an improving column for the restricted master problem. 
}
\pricingrecursiondetails

\subsubsection{Cut-compatible dominance and pricing bounds}
\label{subsubsec:pricing_acceleration}

\paragraph{Future-occupation dominance.}
Under RLSR, circuits that remain locked can restrict later movements.
Earlier occupation can still affect the rounded-cut coefficient
in \eqref{eq:global_rounded_resource_cut}, as in subset-row pricing
\citep{Jepsen2008}. For \(q=3\), prefix counts of \(2\) and \(1\)
in \(W\) both give a coefficient of zero. Adding one cell in \(W\)
raises only the first coefficient to one.

\newcommand{\waitdominancestatement}{%
To compare two labels at the same location, align their times by
feasible waiting. At the aligned time \(t\), define
\[
    \Omega^{\mathrm{eff}}_t(\Omega)
    := \{(h,\tau)\in\Omega:\tau\ge t\}.
\]
Rounded cuts use the full aligned occupation sets, including the
waiting cells. For shunting locomotives, the oracle compares the
occupied subsets within \(W\), which implies equality of counts.

\begin{proposition}[Future-occupation dominance]
\label{prop:wait_effective_dominance}
Consider two labels in the same locomotive block and duty type,
\[
    L^a=(v^a,t^a,\mathcal R^{C,a},\mathcal S^a,\Omega^a,\gamma^a,\bar c^a),
    \qquad
    L^b=(v^b,t^b,\mathcal R^{C,b},\mathcal S^b,\Omega^b,\gamma^b,\bar c^b).
\]
Let \(v^a=v^b\), \(t^a\le t^b\), and
\(\mathcal R^{C,a}=\mathcal R^{C,b}\). For a prescribed service order,
the ordered served-request sequences also agree. Suppose \(L^a\)
can wait until \(t^b\) using ordinary waiting arcs that respect
fixed occupations and node restrictions. The aligned labels have
the same continuation eligibility under active assignment,
pair-order, task-precedence, occupation, and residual
column-eligibility restrictions, and the same branch-row dual
increments for each common continuation.

Let
\[
    \Omega_{a,b}^{\mathrm{wait}}:=\{(v^a,\tau):t^a\le \tau<t^b\}
\]
and let \(\bar c^{a\rightarrow b}\) be the reduced cost after the
wait under the pricing recursion. Require
\[
    \bar c^{a\rightarrow b}\le \bar c^b,
    \qquad
    \Omega^{\mathrm{eff}}_{t^b}(\Omega^a\cup\Omega_{a,b}^{\mathrm{wait}})
    \subseteq \Omega^{\mathrm{eff}}_{t^b}(\Omega^b).
\]
For each active rounded resource cut \((W,q)\) with nonzero dual,
require
\[
    |(\Omega^a\cup\Omega_{a,b}^{\mathrm{wait}})\cap W|
    =|\Omega^b\cap W|.
\]
When pricing accounts for a retained path-clique row with a
nonzero dual that can affect this block, additionally require
identical ordered served-request sequences and
\[
    \Omega^a\cup\Omega_{a,b}^{\mathrm{wait}}=\Omega^b,
    \qquad
    \gamma^a+(t^b-t^a)=\gamma^b.
\]
Under these conditions, \(L^a\) dominates \(L^b\).
\end{proposition}
}

\waitdominancestatement

\newcommand{\proofwaitdominance}{%
\begin{proof}[Proof of Proposition~\ref{prop:wait_effective_dominance}]
Let \(E\) be a feasible continuation of \(L^b\). Its occupation
set \(\Omega(E)\) uses only cells at or after \(t^b\) and is disjoint
from \(\Omega^{\mathrm{eff}}_{t^b}(\Omega^b)\). The
effective-occupation inclusion and the matching service and
branching conditions make \(E\) feasible after the wait from \(L^a\).

For a rounded cut, let \(k\) be the common count in the aligned
prefixes and \(d=|\Omega(E)\cap W|\) the number of new cells.
The coefficient increases by
\[
    \left\lfloor\frac{k+d}{q}\right\rfloor
    -\left\lfloor\frac{k}{q}\right\rfloor
\]
for both labels. The matching conditions for retained path-clique
rows give identical completed patterns \(\chi(f)\) and coefficients
\(\beta_Q(f)\) (Section~\ref{subsubsec:local_path_clique_cuts}).
The common continuation also gives equal operating-time, request,
resource, and branch-row increments. The total reduced-cost increment
\(\Delta\bar c(E)\) is therefore the same for both labels, giving
\[
    \bar c^{a\rightarrow b}+\Delta\bar c(E)
    \le \bar c^b+\Delta\bar c(E).
\]
Each completion from \(L^b\) thus has a feasible counterpart
from \(L^a\) with no greater reduced cost.
\end{proof}
}
\proofwaitdominance

\paragraph{Reduced-cost continuation pruning.}

Continuation pruning tests further extensions of a single prefix without requiring a dominating label. Let \(L\) be a label with reduced cost \(\bar c(L)\) and \(h(L)\) remaining compatible requests. For an admissible first service extension \(e\), let \(\Delta\bar c_e\) be its reduced-cost increment. For each still-available request \(r\), define the optimistic independent gain
\begin{equation}
G_r^{\max}
=
\max\left\{0,
\pi_r+U_r^{\mu}-c_r^{\min}
\right\},
\label{eq:task_gain}
\end{equation}
where \(c_r^{\min}\) is a lower bound on the charged service cost and \(U_r^{\mu}\ge0\) bounds the positive part of the resource-price contribution of any admissible extension serving request \(r\). For the unmodified capacity-row duals \(\mu_{c,t}\le0\), we take \(U_r^{\mu}=0\): this omits a nonnegative reduced-cost penalty. Continuation pruning applies only when the gain bounds cover all active branch- and cut-row contributions that can decrease the reduced cost. Path-clique coefficients are evaluated on complete columns. 
Sorting the gains after \(e\) gives
\begin{equation}
\underline B(L,e)
=
\bar c(L)+\Delta\bar c_e
-
\sum_{j=1}^{h(L)-1}G_{(j)}^{\max}.
\label{eq:continuation_bound}
\end{equation}
The route-aware version conditions the first tail request on the endpoint and completion time of \(e\), then applies the same relaxation to later positions.

\begin{lemma}[Validity of continuation pruning]
\label{lem:continuation_bound_validity}
For every feasible completion \(E\) of \(L\) whose first extension is \(e\), \(\underline B(L,e)\le \bar c(L\oplus E)\). Hence, if every admissible first extension satisfies \(\underline B(L,e)\ge0\), further extensions of \(L\) can be pruned without removing a negative reduced-cost schedule, provided that any admissible complete column represented by \(L\) is retained.
\end{lemma}

\begin{proof}
The relaxation underestimates charged service cost and overestimates the possible dual contribution for each later request, while ignoring nonnegative repositioning cost, resource conflicts, temporal interactions, and incompatibility among independently best realizations. Subject to the conservative treatment of active row contributions stated above, it therefore cannot underestimate the maximum reduced-cost improvement attainable by a feasible tail. Subtracting the \(h(L)-1\) largest gains yields a lower bound, so a nonnegative value rules out a negative reduced-cost completion beginning with \(e\).
\end{proof}

\paragraph{Exact-pricing certificate and integer node lower bound.}
At node \(n\), let \(\mathcal F_l^n\subseteq\mathcal F_l\) denote
the admissible schedules for locomotive \(l\). With complete
extension coverage before pruning and exact feasibility checks,
Proposition~\ref{prop:wait_effective_dominance} and
Lemma~\ref{lem:continuation_bound_validity} preserve the clipped
minimum
\[
    m_l=\min\left\{0,\min_{f\in\mathcal F_l^n}\bar c_{l,f}\right\}
    \qquad \forall l\in\mathcal L,
\]
where complete-column reduced costs include all active master and
cut rows. Exhausting the surviving labels determines \(m_l\).
Omitting nonnegative path-clique penalties gives a relaxation that
can certify \(m_l=0\). A negative value of \(m_l\) requires exact
pricing with all active rows included.

Once every block is certified under the current RMP duals and
node restrictions, the Lagrangian lower bound \citep{Marco2005} is
\[
    LB^{\mathrm{Lag}}=z^{\mathrm{RMP}}+\sum_{l\in\mathcal L}m_l.
\]
If all \(m_l=0\), no improving column exists and the bound equals
\(z^{\mathrm{RMP}}\). The one-minute discretization gives integral
schedule costs, so the node can be fathomed when
\(\lceil LB^{\mathrm{Lag}}\rceil\ge UB\), where \(UB\) is the
incumbent upper bound.

\subsection{Conflict-guided cut separation}
\label{subsec:cut_separation}

Even with a fully priced master relaxation, fractional combinations of RLSR schedules can satisfy individual circuit--time capacity rows while violating valid inequalities over resource groups or incompatible path patterns. The rounded time--space resource cuts introduced in \Cref{subsubsec:global_rounded_resource_cuts} aggregate occupations over circuit--time resource sets. Path-clique cuts identify incompatible patterns in the fractional schedule pool at a branch-and-bound node and guide resource-cut construction.

\subsubsection{Path-clique conflict cuts}
\label{subsubsec:local_path_clique_cuts}

At a branch-and-bound node \(n\), the current fractional schedule pool induces a conflict graph \(G^n=(V^n,E^n)\). For a completed schedule \(f\), its path pattern \(\chi(f)\) is the tuple comprising its locomotive, duty type, ordered served-request sequence, charged cost \(c_f\), and full occupation set \(\Omega_f\). Each vertex represents a pattern in the current pool. Two vertices are adjacent when their occupation sets intersect, so their schedules cannot be selected together. A future column matches a retained pattern only if all components of this tuple agree. For a clique \(Q\subseteq V^n\), define the schedule coefficient
\[
    \beta_Q(f)
    =
    \begin{cases}
    1, & \text{if } \chi(f)\in Q,\\
    0, & \text{otherwise.}
    \end{cases}
\]
The local path-clique cut is
\begin{equation}
    \sum_{l\in\mathcal L}
    \sum_{f\in\mathcal F_l}
        \beta_Q(f)\lambda_{l,f}
    \le 1 .
    \label{eq:local_path_clique_cut}
\end{equation}

Any two distinct patterns in \(Q\) share a circuit--time cell, so a
feasible descendant solution of node~\(n\) can select columns from
at most one pattern in \(Q\). Columns matching the same pattern
belong to the same locomotive, and \eqref{eq:mp_loco} permits at most one of them, establishing \eqref{eq:local_path_clique_cut}.

Unlike the prefix-evaluable rounded-cut coefficient, \(\beta_Q(f)\) depends on a complete path pattern. We retain only a small budget of node-local clique rows: their dual term \(-\rho_Q\beta_Q(f)\) is evaluated for completed columns, whereas rounded-cut terms enter label recursion and dominance. Together with the dominance restrictions in Proposition~\ref{prop:wait_effective_dominance}, completed-column evaluation preserves exact pricing without expanding the dynamic-programming state; it also differs from MIP pricing, where clique membership can be represented by auxiliary variables \citep{Makik2025TS}.

\subsubsection{Conflict-guided cut management}
\label{subsubsec:feedback_guided_cut_management}

At each separation round, violated path cliques seed compact rounded resource sets. For each seed clique, we rank candidate circuit--time cells by the sum of the fractional values of the seed columns occupying them.
For each \(q\in\{2,3\}\), we construct \(W\) greedily. Each candidate
cell is scored by summing the fractional values of the seed columns
that occupy it and whose current counts are below \(q\). A column's
contribution to the score is doubled if adding the cell brings its
count to \(q\).
We evaluate the resulting cuts at the current RMP solution and
rank them by violation before applying the selection filters.
We select violated rounded cuts first. We then retain violated
path-clique cuts subject to the cut budget, sparsity requirements, and circuit--time overlap limits.

\subsection{Branching strategy}
\label{subsec:branching}

The implementation partitions the remaining schedule choices through assignment, request-pair, circuit--time occupation, and schedule-column disjunctions, and carries the resulting restrictions into subsequent pricing calls. For the current RMP solution, define
\[
x_{l,r}:=\sum_{f\in\mathcal F'_l}a_{r,f}\lambda_{l,f},\qquad
\varphi_{r,r'}:=\sum_{l\in\mathcal L}\sum_{f\in\mathcal F'_l:a_{r,f}=a_{r',f}=1}\lambda_{l,f},\qquad
\zeta_{c,t}:=\sum_{l\in\mathcal L}\sum_{f\in\mathcal F'_l:(c,t)\in\Omega_f}\lambda_{l,f}.
\]

\paragraph{Branching on request--locomotive assignments.}
If \(x_{l,r}\in(0,1)\), the children impose \(x_{l,r}=1\) and \(x_{l,r}=0\), respectively. This disjunction fixes whether locomotive \(l\) serves request \(r\) by restricting its admissible schedules and leaves the time-expanded network unchanged.

\paragraph{Ryan--Foster-type branching on request pairs.}
For \(\varphi_{r,r'}\in(0,1)\), a Ryan--Foster-type disjunction \citep{ryan1981} requires requests \(r,r'\) either to occur together or apart. Pricing enforces the apart child by excluding schedules containing both requests and the together child by requiring \(a_{r,f}=a_{r',f}\) in every admissible schedule. Under locomotive convexity, integral assignment projections imply integral request-pair projections.

\paragraph{Branching on circuit--time occupation.}
If \(\zeta_{c,t}\in(0,1)\), the children impose \(\zeta_{c,t}=1\) and \(\zeta_{c,t}=0\). The former adds a master row whose dual enters pricing; the latter excludes schedules occupying \((c,t)\).

\paragraph{Residual branching on schedule columns.}
If all three projections are integral but a schedule variable remains fractional, the residual disjunction \(\lambda_{l,f}=1\) versus \(\lambda_{l,f}=0\) preserves completeness over the finite schedule domain.

\paragraph{Branching-rule selection policy.}
The full BPC configuration used in the component comparisons prioritizes assignment candidates, followed by circuit--time candidates and residual column branching. Circuit--time candidates are ranked by fractionality and dual magnitude; at shallow depths, a restricted-LP probe selects the candidate with the best balanced child-bound lift. Open nodes are processed primarily by best valid lower bound, with depth as a tie-breaker.

The covering relaxation can also leave a request served by more than one selected schedule. If no fractional branching candidate exists but a request is covered more than once, we branch on its assignment to one of the locomotives serving it. One child assigns the request exclusively to that locomotive; the other prohibits that assignment. Both children exclude the multiply covered solution.

\subsection{Root incumbent construction}
\label{subsec:root_incumbent}

Before tree search, we generate a schedule pool by column generation on a coarse timing grid with a limited pricing search. The computational study uses a five-minute grid.
We solve the integer master over the coarse pool. If it yields no feasible schedule, we expand the pool locally around gaps in request coverage or resource conflicts. If the construction finds a feasible solution, the best such solution initializes the incumbent and provides the initial upper bound. In this case, the generated column pool is used to warm-start the tree search. Algorithmic details are given in Appendix~\ref{app:algorithmic_details}.

\newcommand{\rootincumbentalgorithm}{%
\begin{algorithm}[htbp]
\caption{Coarse root-incumbent and warm-start construction}
\label{alg:root_incumbent}
\DontPrintSemicolon
\KwIn{Required requests $\mathcal{R}$, locomotives $\mathcal{L}$, coarse timing grid, maximum completion-delay allowance, warm-start limits}
\KwOut{A root incumbent and a warm-start column pool, if a feasible incumbent is found}

Generate an initial bounded pool $\mathcal{F}'$ of feasible schedule columns\;
Run coarse root column generation over the restricted schedule-pricing domain\;
Solve the integer master over the generated column pool\;

\If{the integer master is feasible}{
    \Return{the selected schedules as incumbent and the current column pool}\;
}

\For{each warm-start expansion round allowed by the limits}{
    Identify gaps in request coverage or resource conflicts in the current column pool\;
    \If{no expansion target is found}{
        break\;
    }
    Generate additional feasible schedule columns in a bounded local neighborhood of these patterns\;
    Add newly generated columns to the warm-start pool\;
    Solve the integer master over the enlarged column pool\;
    \If{the enlarged integer master finds the first feasible schedule or improves the incumbent}{
        Record the selected schedules as the current best incumbent\;
    }
    \If{no new column is added for the prescribed number of rounds}{
        break\;
    }
}

\If{an integer incumbent has been recorded}{
    \Return{the recorded incumbent and the warm-start column pool}\;
}
\Return{no root incumbent}\;
\end{algorithm}
}

\subsection{Overall BPC procedure}
\label{subsec:bp_procedure}

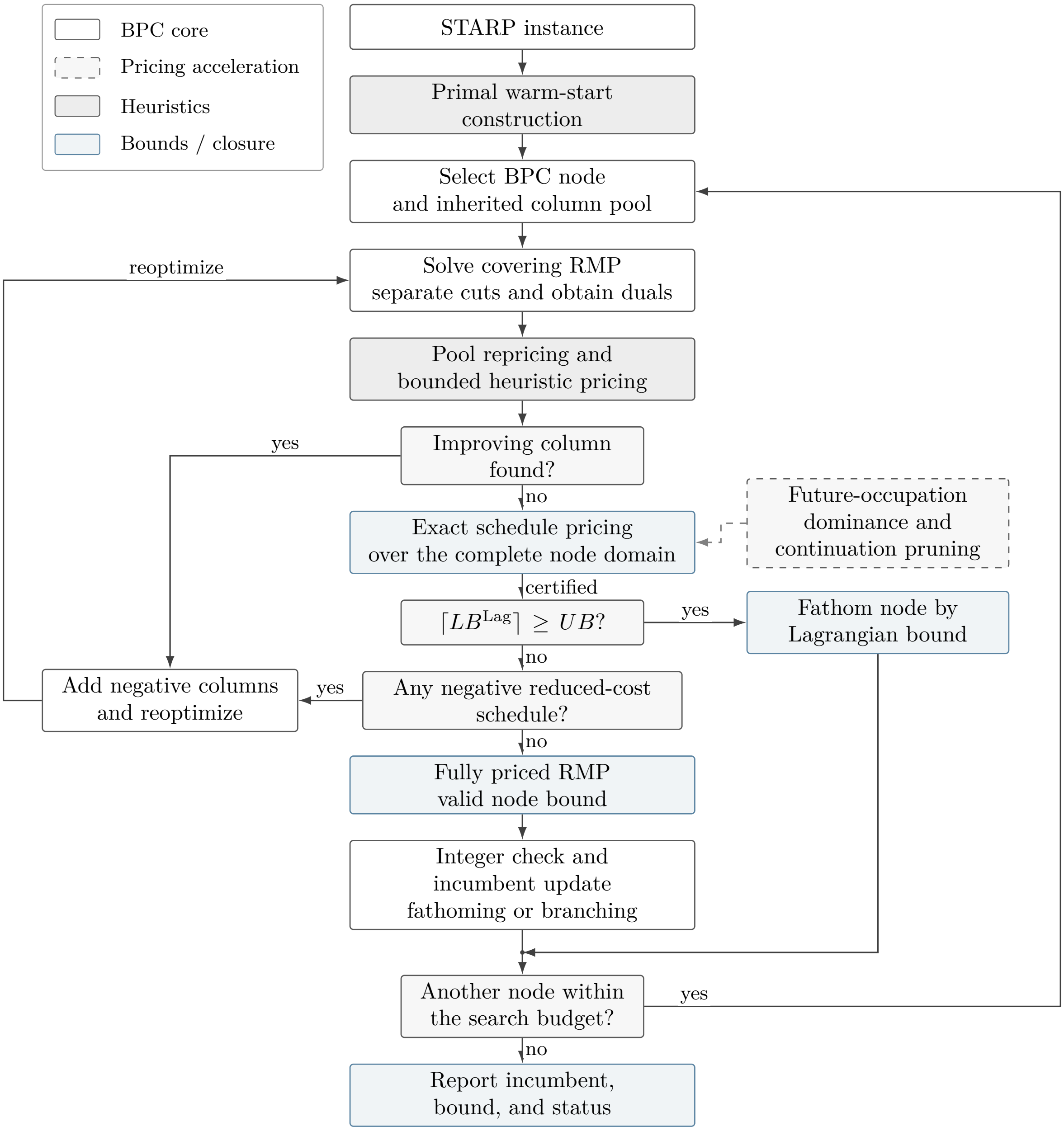
\begin{figure}[htbp!]
\centering
\resizebox{0.98\textwidth}{!}{%
\begin{tikzpicture}[
  font=\small,
  node distance=4mm and 8mm,
  core/.style={draw=black!65, line width=.55pt, rounded corners=1.5pt, align=center, text width=50mm, minimum width=54mm, minimum height=7mm, inner sep=1.2mm},
  accel/.style={core, dashed, text width=37mm, minimum width=41mm, fill=black!3},
  heuristic/.style={core, fill=black!7},
  cert/.style={core, draw=starpBlue!75, fill=starpBlue!7},
  decision/.style={core, text width=34mm, minimum width=38mm, fill=black!3},
  legend/.style={draw=black!40, line width=.45pt, rounded corners=1.5pt, align=left, inner sep=2mm, font=\footnotesize},
  legendcore/.style={draw=black!65, line width=.45pt, rounded corners=1pt, minimum width=7mm, minimum height=3.2mm},
  legendaccel/.style={legendcore, dashed, fill=black!3},
  legendheuristic/.style={legendcore, fill=black!7},
  legendcert/.style={legendcore, draw=starpBlue!75, fill=starpBlue!7},
  flow/.style={-{Latex[length=2mm,width=1.4mm]}, draw=black!75, line width=.65pt},
  sideflow/.style={flow, dashed, draw=black!50},
  edge label/.style={font=\footnotesize, fill=white, inner sep=1pt, text=black}
]
\node[core] (inst) {STARP instance};
\node[heuristic, below=of inst] (root) {Primal warm-start\\construction};
\node[core, below=of root] (node) {Select BPC node\\and inherited column pool};
\node[core, below=of node] (rmp) {Solve covering RMP\\separate cuts and obtain duals};
\node[heuristic, below=of rmp] (reprice) {Pool repricing and\\bounded heuristic pricing};
\node[decision, below=of reprice] (heurfound) {Improving column\\found?};
\node[cert, below=of heurfound] (pricing) {Exact schedule pricing\\over the complete node domain};
\node[accel, anchor=west] (inside) at ($(pricing.east)+(8mm,3mm)$) {Future-occupation\\dominance and\\continuation pruning};
\node[decision, below=of pricing] (lagtest) {\(\lceil LB^{\mathrm{Lag}}\rceil\ge UB\)?};
\node[cert, text width=37mm, minimum width=41mm, anchor=west] (fathom) at (inside.west |- lagtest.center) {Fathom node by\\Lagrangian bound};
\node[decision, text width=46mm, minimum width=50mm, below=of lagtest] (negtest) {Any negative reduced-cost\\schedule?};
\coordinate (addanchor) at ($(rmp.west)+(-8mm,0)$);
\node[core, text width=36mm, minimum width=40mm, anchor=east] (add) at (addanchor |- negtest.center) {Add negative columns\\and reoptimize};
\node[cert, below=of negtest] (certnode) {Fully priced RMP\\valid node bound};
\node[core, below=of certnode] (branch) {Integer check and incumbent update\\fathoming or branching};
\node[decision, below=7mm of branch] (continue)
  {Another node within\\the search budget?};
\node[cert, below=of continue] (status)
  {Report incumbent,\\bound, and status};
\node[legend, anchor=north west, minimum width=44mm, minimum height=26mm] (legendbox) at (add.west |- inst.north) {};
\node[legendcore, anchor=west] at ($(legendbox.north west)+(2mm,-4mm)$) {};
\node[anchor=west, font=\footnotesize] at ($(legendbox.north west)+(11mm,-4mm)$) {BPC core};
\node[legendaccel, anchor=west] at ($(legendbox.north west)+(2mm,-10mm)$) {};
\node[anchor=west, font=\footnotesize] at ($(legendbox.north west)+(11mm,-10mm)$) {Pricing acceleration};
\node[legendheuristic, anchor=west] at ($(legendbox.north west)+(2mm,-16mm)$) {};
\node[anchor=west, font=\footnotesize] at ($(legendbox.north west)+(11mm,-16mm)$) {Heuristics};
\node[legendcert, anchor=west] at ($(legendbox.north west)+(2mm,-22mm)$) {};
\node[anchor=west, font=\footnotesize] at ($(legendbox.north west)+(11mm,-22mm)$) {Bounds / closure};
\coordinate (merge) at ($(branch.south)!0.5!(continue.north)$);
\coordinate (returnlane) at ($(inside.east)+(8mm,0)$);
\coordinate (reoptlane) at ($(add.west)+(-6mm,0)$);

\draw[flow] (inst) -- (root);
\draw[flow] (root) -- (node);
\draw[flow] (node) -- (rmp);
\draw[flow] (rmp) -- (reprice);
\draw[flow] (reprice) -- (heurfound);
\draw[flow] (heurfound) -- node[edge label, right] {no} (pricing);
\draw[flow] (heurfound.west) -| node[edge label, pos=0.25, above] {yes} (add.north);
\draw[sideflow] (inside.west) -- ++(-4mm,0) |- (pricing.east);
\draw[flow] (pricing) -- node[edge label, right] {certified} (lagtest);
\draw[flow] (lagtest) -- node[edge label, above] {yes} (fathom);
\draw[flow] (lagtest) -- node[edge label, right] {no} (negtest);
\draw[flow] (negtest) -- node[edge label, above] {yes} (add);
\draw[flow] (negtest) -- node[edge label, right] {no} (certnode);
\draw[flow] (certnode) -- (branch);
\draw[flow] (branch) -- (continue);
\draw[flow] (fathom.south) |- (merge);
\fill[black!75] (merge) circle (1pt);
\draw[flow] (continue) -- node[edge label, right] {no} (status);
\draw[flow] (continue.east) -- node[edge label, above, pos=.12] {yes} (returnlane |- continue.east)
  -- (returnlane |- node.east) -- (node.east);
\draw[flow] (add.west) -- (reoptlane) -- (reoptlane |- rmp.west)
  -- node[edge label, above] {reoptimize} (rmp.west);
\end{tikzpicture}
}
\caption{BPC architecture and bound-validation logic.}
\label{fig:bp_architecture}
\end{figure}

\Cref{fig:bp_architecture} shows how RMP optimization, cut separation, and pricing are coordinated during the BPC search.
Algorithm~\ref{alg:branch_price} gives the node-processing steps, including fathoming and branching. If the initial RMP at a node is infeasible, Phase I column generation seeks a feasible column pool and certifies infeasibility only after complete pricing. 
With an available incumbent, the global lower bound at termination is the minimum of its value and the last valid lower bounds of all open nodes, including deferred nodes. 
The incumbent is optimal once every remaining node has been fathomed by certified infeasibility or by a lower bound that rules out improvement.

Heuristic pricing first reprices schedules from the node-local and tree-wide column pools that satisfy the current branching restrictions and fixed occupations. It can then run a bounded dual-guided search for additional columns. If improving columns are found, we add them
to the RMP and reoptimize. Otherwise, we price every locomotive block exactly. When \(\lceil z^{\mathrm{RMP}}\rceil\ge UB\), the algorithm can proceed directly to exact pricing to validate the node bound.

\newcommand{\bpcpseudocode}{%
\begin{algorithm}[htbp]
\caption{Overall BPC procedure}
\label{alg:branch_price}
\DontPrintSemicolon
\small
\KwIn{STARP instance}
\KwOut{Incumbent, global lower bound, and termination status}

Run Algorithm~\ref{alg:root_incumbent} to construct a root incumbent and warm-start pool. 
Set \(UB\) to the incumbent value or \(+\infty\)
if no incumbent is found\;
Initialize the root RMP with seed columns and any returned
warm-start columns\;
Initialize the open-node list with the root\;

\While{a node can be processed within the search budget}{
    Select an open node and apply its branching restrictions\;

    \Repeat{the node is fully priced, fathomed, or deferred}{
        Solve the RMP, using Phase I at node entry if needed\;
        \lIf{Phase I certifies infeasibility or is interrupted}
            {fathom or defer the node, respectively, and \textbf{break}}

        Separate cuts and re-solve the RMP\;
        \lIf{the RMP becomes infeasible}
            {defer the node and \textbf{break}}

        Run heuristic pricing when applicable\;
        \If{heuristic pricing is skipped or finds no improving column}{
            Price every locomotive block exactly\;
            \lIf{pricing is interrupted}
                {defer the node and \textbf{break}}
            Compute \(LB^{\mathrm{Lag}}\)\;
            \lIf{\(\lceil LB^{\mathrm{Lag}}\rceil \ge UB\)}
                {fathom the node and \textbf{break}}
            \lIf{no negative reduced-cost column exists}
                {record \(z^{\mathrm{RMP}}\) as the node bound and \textbf{break}}
        }
        Add improving columns to the RMP and column pool\;
    }

    \If{the node is fully priced and remains open}{
        Solve the integer master, optionally with primal completion,
        and update the incumbent\;
        Fathom by bound or branch and enqueue the children\;
    }
}
\Return{the incumbent, global lower bound, and termination status}\;
\end{algorithm}
}

\bpcpseudocode
\FloatBarrier

\section{Computational experiments}
\label{sec:case study}

Using real-yard infrastructure, routes, running times, and task records, we compare BPC with the arc-based formulation, quantify the operating-time effects of fixing assignments and priorities, and examine how the algorithmic components affect pricing and tree search. 

The implementation
uses Python~3.13 and Gurobi~12.0.3 on a laptop with an Intel Core Ultra 9~275HX CPU at 2.7~GHz and 32~GB RAM.
First-feasible and termination times are measured from the start of root incumbent construction for BPC and from the start of model construction for MIP. The BPC time limit applies to tree search and is checked between node evaluations. The MIP time limit applies to the solve phase. Total elapsed times can therefore exceed the nominal time limits. Component times are cumulative wall-clock times measured within each run.

\subsection{Instance setup}
\label{subsec: setup}

\begin{figure}[htbp!]
    \centering\includegraphics[width=\textwidth,height=0.62\textheight,keepaspectratio]{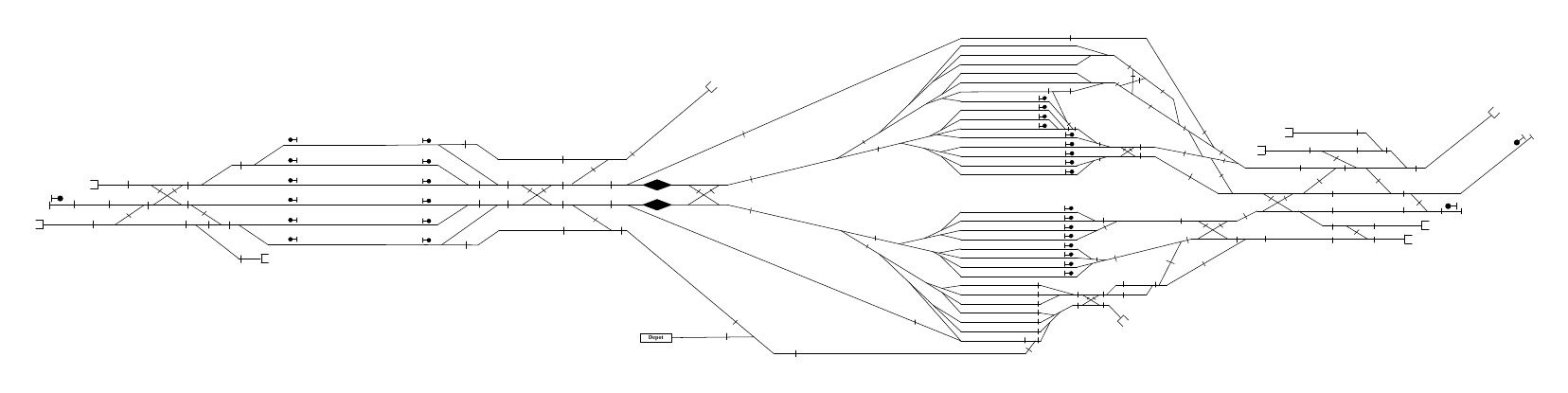}
    \caption{The layout of the marshalling yard}
    \label{fig:yg_yard}
\end{figure}

The case study uses data from Yuguo Yard in Shenyang, a major marshalling yard serving the railway network of northeastern China. Yuguo has an integrated classification--departure yard in which some classification tracks also serve as departure tracks. Locomotive pull-out and depot movements can therefore compete with departing trains for shared track circuits. \Cref{fig:yg_yard} shows the modeled layout.

The modeled yard contains 6 receiving tracks and 31 classification--departure tracks, of which 17 support departure operations. The physical infrastructure is represented as a directed network for one operating direction, with 220 nodes and 290 links. These links are aggregated into 147 track circuits, which are the elementary infrastructure resources used to model route occupation and conflict avoidance. All instances use a one-minute grid for final optimization. The five-minute grid is used to construct the root incumbent. The maximum completion-delay allowance is \(D^{\max}=60\) min, consistent with \citet{Zhao2024} and \citet{xiang2026}.

The 15 instances are organized into five groups and share the yard infrastructure, track-circuit definitions, route database, and
running-time parameters. Each group contains receiving-side (R), departure-side (D), and full-yard (F) instances. Within each group,
the full-yard instance combines the receiving-side and departure-side task sets. \Cref{tab:case_composition} reports the task counts and composition of all five groups. Each receiving-side instance has two humping locomotives, each departure-side instance has two pull-out locomotives,
and each full-yard instance has all four yard locomotives.

\begin{table}[htbp!]
\centering
\small
\caption{Task counts and composition of the computational instances}
\label{tab:case_composition}
\begin{threeparttable}
\setlength{\tabcolsep}{3pt}
\begin{tabular*}{\textwidth}
{@{\extracolsep{\fill}}crrrrrrrrr@{}}
\toprule
 & \multicolumn{4}{c}{Receiving-side (R)}
 & \multicolumn{4}{c}{Departure-side (D)}
 & \shortstack{Full-yard\\(F)} \\
\cmidrule(lr){2-5}
\cmidrule(lr){6-9}
\cmidrule(lr){10-10}
Group
 & \shortstack{Inbound\\arrival}
 & Push
 & \shortstack{Depot\\return}
 & Total
 & Shunting
 & \shortstack{Depot\\dispatch}
 & \shortstack{Outbound\\departure}
 & Total
 & Total \\
\midrule
1 & 7 & 7 & 7 & 21 & 4 & 6 & 6 & 16 & 37 \\
2 & 5 & 5 & 5 & 15 & 4 & 4 & 4 & 12 & 27 \\
3 & 6 & 6 & 6 & 18 & 4 & 5 & 5 & 14 & 32 \\
4 & 4 & 4 & 4 & 12 & 7 & 4 & 4 & 15 & 27 \\
5 & 7 & 7 & 7 & 21 & 8 & 3 & 3 & 14 & 35 \\
\bottomrule
\end{tabular*}
\begin{tablenotes}[flushleft]
\footnotesize
\item[] \textit{Note:}
Inbound arrivals and outbound departures are included in the task totals.
\end{tablenotes}
\end{threeparttable}
\end{table}

\subsection{Comparison with the arc-based MIP baseline}
\label{subsec:mip_bp_consistency}

We compare the arc-based MIP and schedule-based BPC across the 15 yard
instances. For each instance, both methods use the same task data,
yard infrastructure, route database, and running-time parameters. 
\Cref{tab:mip_bpc_benchmark} reports the objective value and elapsed time of the first feasible solution, together with the final incumbent, lower bound, optimality gap, and elapsed time at termination.
The relative optimality gap is computed as
\((\mathrm{UB}-\mathrm{LB})/\mathrm{UB}\).
The nominal solve limits are up to \(7{,}200\)~s for receiving-side
and departure-side instances and \(18{,}000\)~s for full-yard instances.

\begin{table}[p]
\centering
\small
\setlength{\tabcolsep}{2.5pt}
\renewcommand{\arraystretch}{1.05}
\caption{Comparison between the arc-based MIP baseline and BPC across yard instances}
\label{tab:mip_bpc_benchmark}
\begin{threeparttable}
\begin{tabular}{@{}lcllrrrrrr@{}}
\toprule
Case & Tasks & Method & Status & \multicolumn{2}{c}{First feasible} & \multicolumn{4}{c}{At termination} \\
\cmidrule(lr){5-6}\cmidrule(l){7-10}
 & & & & Value & Time (s) & UB & LB & Gap (\%) & Time (s) \\
\midrule
\multirow{2}{*}{Yard-R1} & \multirow{2}{*}{21} & BPC & Certified & 513 & 758.44 & 468 & 468.00 & 0.00 & 5310.93 \\
 & & MIP & Certified & 522 & 550.17 & 468 & 468.00 & 0.00 & 786.41 \\
\multirow{2}{*}{Yard-D1} & \multirow{2}{*}{16} & BPC & Certified & 348 & 568.03 & 348 & 348.00 & 0.00 & 3771.58 \\
 & & MIP & Certified & 350 & 872.23 & 348 & 348.00 & 0.00 & 974.47 \\
\multirow{2}{*}{Yard-F1} & \multirow{2}{*}{37} & BPC & Time limit & 859 & 748.44 & 852 & 803.43 & 5.70 & 18349.94 \\
 & & MIP & Time limit & 943 & 16967.60 & 864 & 751.51 & 13.02 & 18053.81 \\
\midrule
\multirow{2}{*}{Yard-R2} & \multirow{2}{*}{15} & BPC & Certified & 408 & 5.48 & 290 & 290.00 & 0.00 & 126.86 \\
 & & MIP & Certified & 290 & 532.29 & 290 & 290.00 & 0.00 & 532.43 \\
\multirow{2}{*}{Yard-D2} & \multirow{2}{*}{12} & BPC & Certified & 311 & 8.80 & 251 & 251.00 & 0.00 & 109.89 \\
 & & MIP & Certified & 251 & 646.29 & 251 & 251.00 & 0.00 & 1276.05 \\
\multirow{2}{*}{Yard-F2} & \multirow{2}{*}{27} & BPC & Certified & 719 & 31.81 & 541 & 541.00 & 0.00 & 352.49 \\
 & & MIP & Certified & 541 & 1339.95 & 541 & 541.00 & 0.00 & 1440.60 \\
\midrule
\multirow{2}{*}{Yard-R3} & \multirow{2}{*}{18} & BPC & Certified & 498 & 19.51 & 354 & 354.00 & 0.00 & 947.98 \\
 & & MIP & Certified & 359 & 253.70 & 354 & 354.00 & 0.00 & 347.03 \\
\multirow{2}{*}{Yard-D3} & \multirow{2}{*}{14} & BPC & Certified & 300 & 51.86 & 300 & 300.00 & 0.00 & 51.87 \\
 & & MIP & Certified & 300 & 514.06 & 300 & 300.00 & 0.00 & 4652.41 \\
\multirow{2}{*}{Yard-F3} & \multirow{2}{*}{32} & BPC & Certified & 664 & 62.09 & 654 & 654.00 & 0.00 & 11445.75 \\
 & & MIP & Time limit & 654 & 15313.14 & 654 & 624.64 & 4.49 & 18056.85 \\
\midrule
\multirow{2}{*}{Yard-R4} & \multirow{2}{*}{12} & BPC & Certified & 368 & 2.78 & 253 & 253.00 & 0.00 & 85.49 \\
 & & MIP & Certified & 261 & 315.30 & 253 & 253.00 & 0.00 & 331.23 \\
\multirow{2}{*}{Yard-D4} & \multirow{2}{*}{15} & BPC & Certified & 378 & 123.95 & 297 & 297.00 & 0.00 & 342.11 \\
 & & MIP & Time limit & 322 & 747.33 & 297 & 271.60 & 8.55 & 7222.06 \\
\multirow{2}{*}{Yard-F4} & \multirow{2}{*}{27} & BPC & Certified & 550 & 9.41 & 550 & 550.00 & 0.00 & 44.69 \\
 & & MIP & Time limit & 587 & 2562.04 & 587 & 515.31 & 12.21 & 18064.88 \\
\midrule
\multirow{2}{*}{Yard-R5} & \multirow{2}{*}{21} & BPC & Time limit & 497 & 270.79 & 464 & 442.00 & 4.74 & 7791.48 \\
 & & MIP & Certified & 565 & 610.10 & 464 & 464.00 & 0.00 & 2310.58 \\
\multirow{2}{*}{Yard-D5} & \multirow{2}{*}{14} & BPC & Time limit & 367 & 88.24 & 367 & 331.50 & 9.67 & 7779.43 \\
 & & MIP & Time limit & -- & -- & -- & 301.67 & -- & 7217.50 \\
\multirow{2}{*}{Yard-F5} & \multirow{2}{*}{35} & BPC & Time limit & 869 & 173.30 & 831 & 790.67 & 4.85 & 18229.02 \\
 & & MIP & Time limit & -- & -- & -- & 690.43 & -- & 18103.40 \\
\bottomrule
\end{tabular}
\begin{tablenotes}[flushleft]
\footnotesize
\item[] \textit{Note:} Dashes denote unavailable entries.
\end{tablenotes}
\end{threeparttable}
\end{table}

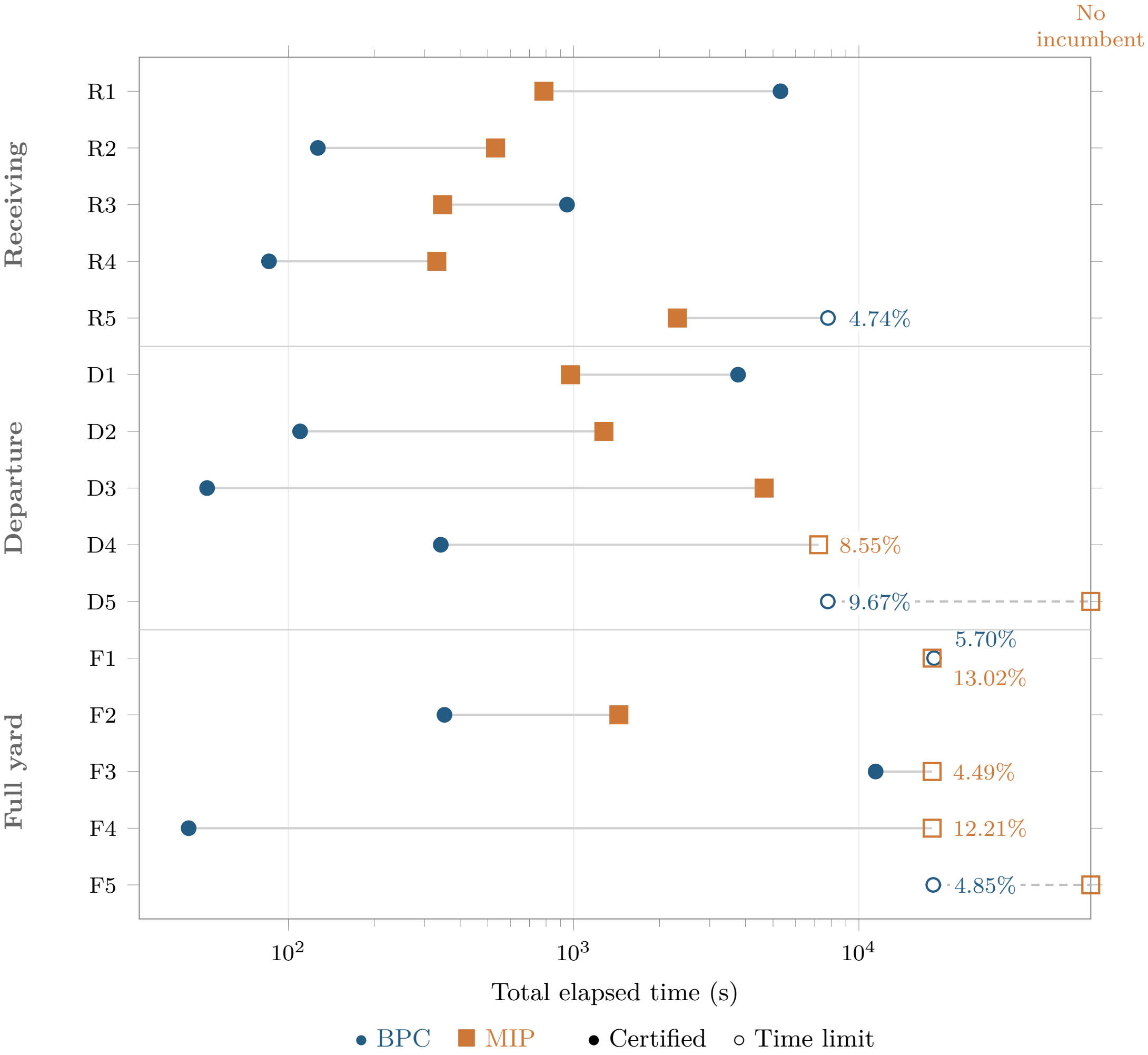
\begin{figure}[htb!]
\centering
\begin{tikzpicture}
\begin{axis}[name=outcomes,width=.85\textwidth,height=12.4cm,axis line style={black!45},tick style={black!45},tick align=outside,tick label style={font=\scriptsize},label style={font=\footnotesize},title style={font=\footnotesize\bfseries},grid style={black!8},clip=false,xmode=log,xmin=30,xmax=65000,xtick={100,1000,10000},ymin=.4,ymax=15.6,y dir=reverse,ytick={1,2,3,4,5,6,7,8,9,10,11,12,13,14,15},yticklabels={R1,R2,R3,R4,R5,D1,D2,D3,D4,D5,F1,F2,F3,F4,F5},xlabel={Total elapsed time (s)},xmajorgrids]
\addplot[black!18,line width=.8pt] coordinates {(5310.93,1) (786.41,1)};
\addplot[only marks,mark=*,mark size=2.4pt,draw=starpBlue,fill=starpBlue,line width=.8pt] coordinates {(5310.93,1)};
\addplot[only marks,mark=square*,mark size=3pt,draw=starpOrange,fill=starpOrange,line width=.8pt] coordinates {(786.41,1)};
\addplot[black!18,line width=.8pt] coordinates {(126.86,2) (532.43,2)};
\addplot[only marks,mark=*,mark size=2.4pt,draw=starpBlue,fill=starpBlue,line width=.8pt] coordinates {(126.86,2)};
\addplot[only marks,mark=square*,mark size=3pt,draw=starpOrange,fill=starpOrange,line width=.8pt] coordinates {(532.43,2)};
\addplot[black!18,line width=.8pt] coordinates {(947.98,3) (347.03,3)};
\addplot[only marks,mark=*,mark size=2.4pt,draw=starpBlue,fill=starpBlue,line width=.8pt] coordinates {(947.98,3)};
\addplot[only marks,mark=square*,mark size=3pt,draw=starpOrange,fill=starpOrange,line width=.8pt] coordinates {(347.03,3)};
\addplot[black!18,line width=.8pt] coordinates {(85.49,4) (331.23,4)};
\addplot[only marks,mark=*,mark size=2.4pt,draw=starpBlue,fill=starpBlue,line width=.8pt] coordinates {(85.49,4)};
\addplot[only marks,mark=square*,mark size=3pt,draw=starpOrange,fill=starpOrange,line width=.8pt] coordinates {(331.23,4)};
\addplot[black!18,line width=.8pt] coordinates {(7791.48,5) (2310.58,5)};
\addplot[only marks,mark=*,mark size=2.4pt,draw=starpBlue,fill=white,line width=.8pt] coordinates {(7791.48,5)};
\node[anchor=west,font=\scriptsize,text=starpBlue,fill=white,inner sep=1.5pt] at (axis cs:8882.287199999999,5) {4.74\%};
\addplot[only marks,mark=square*,mark size=3pt,draw=starpOrange,fill=starpOrange,line width=.8pt] coordinates {(2310.58,5)};
\addplot[black!18,line width=.8pt] coordinates {(3771.58,6) (974.47,6)};
\addplot[only marks,mark=*,mark size=2.4pt,draw=starpBlue,fill=starpBlue,line width=.8pt] coordinates {(3771.58,6)};
\addplot[only marks,mark=square*,mark size=3pt,draw=starpOrange,fill=starpOrange,line width=.8pt] coordinates {(974.47,6)};
\addplot[black!18,line width=.8pt] coordinates {(109.89,7) (1276.05,7)};
\addplot[only marks,mark=*,mark size=2.4pt,draw=starpBlue,fill=starpBlue,line width=.8pt] coordinates {(109.89,7)};
\addplot[only marks,mark=square*,mark size=3pt,draw=starpOrange,fill=starpOrange,line width=.8pt] coordinates {(1276.05,7)};
\addplot[black!18,line width=.8pt] coordinates {(51.87,8) (4652.41,8)};
\addplot[only marks,mark=*,mark size=2.4pt,draw=starpBlue,fill=starpBlue,line width=.8pt] coordinates {(51.87,8)};
\addplot[only marks,mark=square*,mark size=3pt,draw=starpOrange,fill=starpOrange,line width=.8pt] coordinates {(4652.41,8)};
\addplot[black!18,line width=.8pt] coordinates {(342.11,9) (7222.06,9)};
\addplot[only marks,mark=*,mark size=2.4pt,draw=starpBlue,fill=starpBlue,line width=.8pt] coordinates {(342.11,9)};
\addplot[only marks,mark=square,mark size=3pt,draw=starpOrange,line width=.8pt] coordinates {(7222.06,9)};
\node[anchor=west,font=\scriptsize,text=starpOrange,fill=white,inner sep=1.5pt] at (axis cs:8233.1484,9) {8.55\%};
\addplot[black!25,densely dashed,line width=.8pt] coordinates {(7779.43,10) (65000,10)};
\addplot[only marks,mark=*,mark size=2.4pt,draw=starpBlue,fill=white,line width=.8pt] coordinates {(7779.43,10)};
\node[anchor=west,font=\scriptsize,text=starpBlue,fill=white,inner sep=1.5pt] at (axis cs:8868.5502,10) {9.67\%};
\addplot[only marks,mark=square,mark size=3pt,draw=starpOrange,line width=.8pt] coordinates {(65000,10)};
\addplot[black!18,line width=.8pt] coordinates {(18349.94,11) (18053.81,11)};
\addplot[only marks,mark=*,mark size=2.4pt,draw=starpBlue,fill=white,line width=.8pt] coordinates {(18349.94,11)};
\node[anchor=south west,font=\scriptsize,text=starpBlue,fill=white,inner sep=1.5pt,yshift=2pt] at (axis cs:20918.931599999996,11) {5.70\%};
\addplot[only marks,mark=square,mark size=3pt,draw=starpOrange,line width=.8pt] coordinates {(18053.81,11)};
\node[anchor=north west,font=\scriptsize,text=starpOrange,fill=white,inner sep=1.5pt,yshift=-2pt] at (axis cs:20581.343399999998,11) {13.02\%};
\addplot[black!18,line width=.8pt] coordinates {(352.49,12) (1440.6,12)};
\addplot[only marks,mark=*,mark size=2.4pt,draw=starpBlue,fill=starpBlue,line width=.8pt] coordinates {(352.49,12)};
\addplot[only marks,mark=square*,mark size=3pt,draw=starpOrange,fill=starpOrange,line width=.8pt] coordinates {(1440.6,12)};
\addplot[black!18,line width=.8pt] coordinates {(11445.75,13) (18056.85,13)};
\addplot[only marks,mark=*,mark size=2.4pt,draw=starpBlue,fill=starpBlue,line width=.8pt] coordinates {(11445.75,13)};
\addplot[only marks,mark=square,mark size=3pt,draw=starpOrange,line width=.8pt] coordinates {(18056.85,13)};
\node[anchor=west,font=\scriptsize,text=starpOrange,fill=white,inner sep=1.5pt] at (axis cs:20584.808999999997,13) {4.49\%};
\addplot[black!18,line width=.8pt] coordinates {(44.69,14) (18064.88,14)};
\addplot[only marks,mark=*,mark size=2.4pt,draw=starpBlue,fill=starpBlue,line width=.8pt] coordinates {(44.69,14)};
\addplot[only marks,mark=square,mark size=3pt,draw=starpOrange,line width=.8pt] coordinates {(18064.88,14)};
\node[anchor=west,font=\scriptsize,text=starpOrange,fill=white,inner sep=1.5pt] at (axis cs:20593.9632,14) {12.21\%};
\addplot[black!25,densely dashed,line width=.8pt] coordinates {(18229.02,15) (65000,15)};
\addplot[only marks,mark=*,mark size=2.4pt,draw=starpBlue,fill=white,line width=.8pt] coordinates {(18229.02,15)};
\node[anchor=west,font=\scriptsize,text=starpBlue,fill=white,inner sep=1.5pt] at (axis cs:20781.0828,15) {4.85\%};
\addplot[only marks,mark=square,mark size=3pt,draw=starpOrange,line width=.8pt] coordinates {(65000,15)};
\node[anchor=south,font=\scriptsize,text=starpOrange,align=center] at (axis cs:65000,.4) {No\\incumbent};
\draw[black!20] (axis cs:30,5.5)--(axis cs:65000,5.5);
\draw[black!20] (axis cs:30,10.5)--(axis cs:65000,10.5);
\node[anchor=center,rotate=90,font=\footnotesize\bfseries,text=black!60] at (axis description cs:-.13,.829) {Receiving};
\node[anchor=center,rotate=90,font=\footnotesize\bfseries,text=black!60] at (axis description cs:-.13,.5) {Departure};
\node[anchor=center,rotate=90,font=\footnotesize\bfseries,text=black!60] at (axis description cs:-.13,.171) {Full yard};
\end{axis}
\node[anchor=north,font=\footnotesize] at ($(outcomes.south)+(0,-1.25cm)$) {\textcolor{starpBlue}{$\bullet$ BPC}\quad\textcolor{starpOrange}{$\blacksquare$ MIP}\qquad $\bullet$ Certified\quad $\circ$ Time limit};
\end{tikzpicture}
\caption{BPC and MIP computational outcomes across the 15 yard instances. Filled markers denote certified optimality and open markers denote time-limited termination. Labels beside open markers give final optimality gaps. Runs without an incumbent appear in a separate right-hand status column, connected by dashed lines; their positions do not represent elapsed times. Other positions show total elapsed times, including model or root construction, on a logarithmic scale.}
\label{fig:bpc_gap_across_cases}
\end{figure}

BPC reports zero final gaps on 11 of the 15 instances and finds optimal
solutions on all nine instances for which the arc-based MIP proves optimality (\Cref{tab:mip_bpc_benchmark,fig:bpc_gap_across_cases}).
On Yard-R5, BPC attains the MIP-certified objective value of \(464\) and reaches the time limit with a reported gap of \(4.74\%\).
Among the eight instances with zero final gaps for both methods, MIP terminates sooner on Yard-R1, Yard-D1, and Yard-R3, while BPC
terminates sooner on the other five.

BPC obtains a feasible schedule on all 15 instances, including
Yard-D5 and Yard-F5, where the arc-based MIP terminates without an
incumbent (\Cref{tab:mip_bpc_benchmark}). Among the 13 instances for
which both methods find a feasible solution, BPC does so earlier in
12, with Yard-R1 as the exception. 

On Yard-D1, BPC finds a feasible schedule in \(568.03\)~s, compared with \(872.23\)~s for MIP. The two methods certify the same optimum of \(348\) at \(3{,}771.58\)~s and \(974.47\)~s, respectively.

Yard-F1 shows that an early schedule can also be competitive in cost. This instance combines receiving- and departure-side movements over a common planning horizon and shared resources, with part of the cross-stage timing relationship specified by the stage plan. BPC's first schedule costs 859 at 748.44 s, already below the MIP's final value of 864. Further BPC search reduces the cost to 852. Both methods remain time-limited, with BPC finishing with a better incumbent and a tighter lower bound. The final gaps are 5.70\% for BPC and 13.02\% for MIP. 

The progress made after first feasibility also differs sharply between instances with the same task count. Yard-D3 and Yard-D5 each contain 14 optimized tasks, and BPC finds their first schedules within 90 s. On Yard-D3, that first schedule is certified optimal almost immediately, at 51.87 s. On Yard-D5, the incumbent remains at its initial value of 367 and the run ends with a 9.67\% gap. Both runs retain their first incumbent, so the contrasting outcomes concern bound closure; task count alone does not explain this difference in computational difficulty.

\FloatBarrier
\subsection{Operational value of integration}
\label{subsec:integrated_planning_value}

We compare Full BPC with two dispatching policies elicited from dispatchers at the studied yard: balanced task assignment (BA) and dispatcher priority (DP). Under these rules, selected
locomotive--request assignments or service priorities are fixed, while BPC optimizes the remaining microscopic schedules using the same instance data and objective. Full BPC jointly optimizes task assignment, service sequencing, routing, and timing.

Under \emph{balanced task assignment} (BA), requests requiring assignment to yard locomotives are ordered lexicographically by earliest service-start time, planned latest completion time, and request identifier. Each request is then assigned to a compatible shunting locomotive with the fewest requests already assigned; ties are broken by locomotive identifier. The resulting task--locomotive assignments are fixed, whereas BPC remains free to determine each locomotive's service sequence and microscopic schedule.

The \emph{dispatcher-priority policy} (DP) processes requests sequentially using the operational time reference of the corresponding yard stage rather than joint look-ahead. Receiving-side requests are considered in earliest-service-start order and assigned to the compatible locomotive with the earliest estimated completion under the partial duties already constructed. Departure-side requests are prioritized by planned latest completion time, and the associated dispatcher duty fixes their assignment and relative order. In both cases, BPC optimizes service times, route chains,
repositioning, and waiting subject to circuit--time capacity constraints.

\paragraph{Primary operating-time objective.}
We evaluate BA and DP on Yard-R1 and Yard-D1 using the operating-time objective of the main formulation. In \Cref{tab:integrated_planning_value},
every restricted-policy lower bound exceeds the corresponding integrated optimum. The four comparisons therefore certify strict losses from fixing assignments or priorities, with minimum losses ranging from \(2.45\%\) to \(27.87\%\).

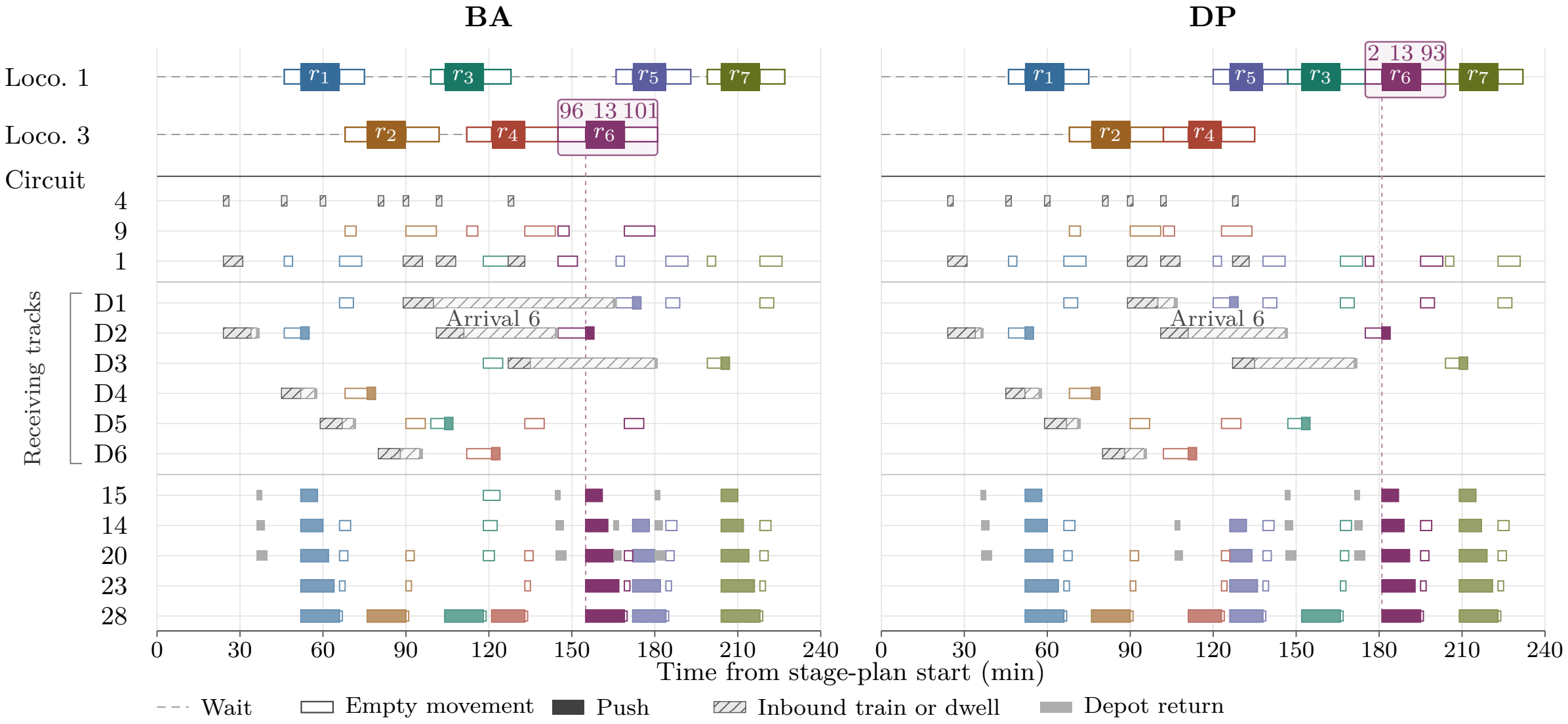
\begin{figure}[htbp]
\centering
\resizebox{\linewidth}{!}{%
\begin{tikzpicture}[x=1pt,y=1pt,font=\footnotesize]

\definecolor{starpR1}{HTML}{356C9A}
\definecolor{starpR2}{HTML}{9B6222}
\definecolor{starpR3}{HTML}{197865}
\definecolor{starpR4}{HTML}{AA4434}
\definecolor{starpR5}{HTML}{5A5D9E}
\definecolor{starpR6}{HTML}{82346C}
\definecolor{starpR7}{HTML}{64721F}
\tikzset{
  starpGrid/.style={black!12,line width=.32pt},
  starpWait/.style={black!44,densely dashed,line width=.38pt},
  starpInbound/.style={
    preaction={fill=black!9,draw=black!65,line width=.33pt},
    pattern={Lines[angle=45,distance=2.15pt,line width=.32pt]},
    pattern color=black!65},
  starpDwell/.style={
    preaction={fill=black!3,draw=black!43,line width=.33pt},
    pattern={Lines[angle=45,distance=2.5pt,line width=.32pt]},
    pattern color=black!43},
  starpDepot/.style={fill=black!32}
}
\def\SRtracks{4,9,1,D1,D2,D3,D4,D5,D6,15,14,20,23,28}
\pgfkeys{/starpY/.cd,
  4/.initial=171,9/.initial=160.55,1/.initial=150.10,
  D1/.initial=135.65,D2/.initial=125.20,D3/.initial=114.75,
  D4/.initial=104.30,D5/.initial=93.85,D6/.initial=83.40,
  15/.initial=68.95,14/.initial=58.50,20/.initial=48.05,
  23/.initial=37.60,28/.initial=27.15}

\pgfkeys{/starpRoute/.cd,
  1/.initial={1/3,D1/6},2/.initial={1/3,D2/6},
  3/.initial={1/3,D3/5},5/.initial={D5/5},
  7/.initial={1/7,4/2,D1/11},8/.initial={1/7,4/2,D2/10},
  9/.initial={1/6,4/2,D3/8},9A/.initial={4/2,D4/7},
  10/.initial={4/2,D5/8},11/.initial={4/2,D6/8},
  12/.initial={14/6,20/8,23/10,28/12,D1/3},
  13/.initial={14/8,15/6,20/10,23/12,28/14,D2/3},
  14/.initial={14/8,15/6,20/10,23/12,28/14,D3/3},
  15/.initial={28/14,D4/3},16/.initial={28/14,D5/3},
  17/.initial={28/12,D6/3},18/.initial={14/2,20/3,D1/1},
  19/.initial={14/3,15/2,20/4,D2/1},
  20/.initial={14/3,15/2,20/4,D3/1},
  21/.initial={D4/1},22/.initial={D5/1},23/.initial={D6/1},
  93/.initial={1/8,14/4,20/3,23/2,28/1,D1/5},
  94/.initial={1/9,14/5,15/6,20/4,28/1,D3/7},
  96/.initial={1/7,9/4,D2/10},98/.initial={9/4,D4/8},
  100/.initial={9/4,D6/9},
  101/.initial={20/3,23/2,28/1,9/11,D5/7}}

\newcommand{\SRbar}[5]{%
  \path[#5] ({#2},{#1-#4}) rectangle ({#3},{#1+#4});}
\newcommand{\SRfootprint}[4]{%
  \edef\SRcells{\pgfkeysvalueof{/starpRoute/#1}}%
  \foreach \SRcircuit/\SRoffset in \SRcells {%
    \edef\SRrow{\pgfkeysvalueof{/starpY/\SRcircuit}}%
    \SRbar{\SRrow}{#2}{#2+\SRoffset}{#3}{#4}%
  }}

\newcommand{\SRduty}[2]{%
  \foreach \SRkind/\SRstart/\SRend/\SRjob/\SRroute in {#2} {%
    \edef\SRcolour{starpR\SRjob}%
    \def\SRfill{!66}\def\SRstroke{!75}%
    \ifnum\SRjob=6\relax\def\SRfill{}\def\SRstroke{}\fi
    \ifcase\SRkind\relax
      \draw[starpWait] (\SRstart,#1) -- (\SRend,#1);
    \or
      \SRbar{#1}{\SRstart}{\SRend}{2.5}
        {fill=white,draw=\SRcolour,line width=.54pt}
      \SRfootprint{\SRroute}{\SRstart}{1.72}
        {fill=white,draw=\SRcolour\SRstroke,line width=.45pt}
    \or
      \SRbar{#1}{\SRstart}{\SRend}{4.8}{fill=\SRcolour}
      \node[inner sep=0pt,font=\scriptsize,text=white]
        at ({(\SRstart+\SRend)/2},#1) {$r_{\SRjob}$};
      \SRfootprint{\SRroute}{\SRstart}{2.12}
        {fill=\SRcolour\SRfill,draw=\SRcolour\SRstroke,line width=.45pt}
    \fi
    \ifnum\SRjob=6\relax
      \node[anchor=south,inner sep=0pt,font=\scriptsize,text=starpR6]
        at ({(\SRstart+\SRend)/2},{#1+5.6}) {\SRroute};
    \fi
  }}

\newcommand{\SRtraffic}[1]{%
  \foreach \SRin/\SRa/\SRtrack/\SRb/\SRba/\SRdp/\SRback in {
    8/24/D2/34/36/36/19,9A/45/D4/52/57/57/21,
    10/59/D5/67/71/71/22,11/80/D6/88/95/95/23,
    7/89/D1/100/165/106/18,8/101/D2/111/144/146/19,
    9/127/D3/135/180/171/20%
  }{%
    \def\SRstartback{\SRba}%
    \ifnum#1=1\relax\def\SRstartback{\SRdp}\fi
    \edef\SRrow{\pgfkeysvalueof{/starpY/\SRtrack}}%
    \SRfootprint{\SRin}{\SRa}{1.78}{starpInbound}
    \SRbar{\SRrow}{\SRb}{\SRstartback}{1.78}{starpDwell}
    \SRfootprint{\SRback}{\SRstartback}{1.72}{starpDepot}
  }%
  \node[inner sep=.48pt,fill=white,text=black!72,font=\scriptsize]
    at (121.5,130.45) {Arrival 6};
}

\newcommand{\SRpanel}[5]{%
  \node[font=\small\bfseries] at (120,235) {#1};
  \foreach \SRt in {0,30,...,240}{%
    \draw[starpGrid] (\SRt,22) -- (\SRt,224);
    \draw[black!66,line width=.43pt] (\SRt,22) -- (\SRt,19.9);
    \node[anchor=north,inner sep=0pt,font=\scriptsize]
      at (\SRt,18.3) {\SRt};
  }%
  \foreach \SRtrack in \SRtracks {%
    \edef\SRrow{\pgfkeysvalueof{/starpY/\SRtrack}}%
    \draw[starpGrid] (0,\SRrow) -- (240,\SRrow);
  }%
  \foreach \SRrow in {214,194}
    \draw[starpGrid] (0,\SRrow) -- (240,\SRrow);
  \foreach \SRrow in {142.875,76.175}
    \draw[black!25,line width=.4pt] (0,\SRrow) -- (240,\SRrow);
  \foreach \SRrow in {179.5,22}
    \draw[black!66,line width=.48pt] (0,\SRrow) -- (240,\SRrow);
  \draw[starpR6!60,dash pattern=on 1.4pt off 1.6pt,line width=.48pt]
    (#4,{#2-7.2}) -- (#4,27.15);
  \path[fill=starpR6!6,draw=starpR6!80,line width=.55pt,
        rounded corners=1.2pt]
    (#3,{#2-7.2}) rectangle (#5,{#2+12.1});
}

\path[use as bounding box] (-3,-11) rectangle (544,247);
\node[anchor=west,inner sep=0pt] at (0,214) {Loco.\ 1};
\node[anchor=west,inner sep=0pt] at (0,194) {Loco.\ 3};
\node[anchor=west,inner sep=0pt] at (0,178.5) {Circuit};
\foreach \SRtrack in \SRtracks {
  \edef\SRrow{\pgfkeysvalueof{/starpY/\SRtrack}}%
  \node[anchor=east,inner sep=0pt] at (43,\SRrow) {\SRtrack};
}
\draw[black!55,line width=.42pt] (27,139) -- (23,139)
  -- (23,80) -- (27,80);
\node[rotate=90,inner sep=0pt,font=\scriptsize,text=black!82]
  at (10.5,109.5) {Receiving tracks};

\begin{scope}[xshift=53pt,x=.958333333pt]
\SRpanel{BA}{194}{145}{155}{181}
\SRduty{214}{
  0/0/46/0/0, 1/46/52/1/2, 2/52/66/1/13, 1/66/75/1/93,
  0/75/99/0/0, 1/99/104/3/5, 2/104/118/3/16, 1/118/128/3/94,
  0/128/166/0/0, 1/166/172/5/1, 2/172/184/5/12, 1/184/193/5/93,
  0/193/199/0/0, 1/199/204/7/3, 2/204/218/7/14, 1/218/227/7/93%
}
\SRduty{194}{
  0/0/68/0/0, 1/68/76/2/98, 2/76/90/2/15, 1/90/102/2/101,
  0/102/112/0/0, 1/112/121/4/100, 2/121/133/4/17, 1/133/145/4/101,
  1/145/155/6/96, 2/155/169/6/13, 1/169/181/6/101%
}
\SRtraffic{0}
\end{scope}

\begin{scope}[xshift=304pt,x=.958333333pt]
\SRpanel{DP}{214}{175}{181}{204}
\SRduty{214}{
  0/0/46/0/0, 1/46/52/1/2, 2/52/66/1/13, 1/66/75/1/93,
  0/75/120/0/0, 1/120/126/5/1, 2/126/138/5/12, 1/138/147/5/93,
  1/147/152/3/5, 2/152/166/3/16, 1/166/175/3/93, 1/175/181/6/2,
  2/181/195/6/13, 1/195/204/6/93, 1/204/209/7/3, 2/209/223/7/14,
  1/223/232/7/93%
}
\SRduty{194}{
  0/0/68/0/0, 1/68/76/2/98, 2/76/90/2/15, 1/90/102/2/101,
  1/102/111/4/100, 2/111/123/4/17, 1/123/135/4/101%
}
\SRtraffic{1}
\end{scope}

\node[inner sep=0pt] at (293.5,7.3) {Time from stage-plan start (min)};
\draw[starpWait] (53,-4.4) -- (64,-4.4);
\SRbar{-4.4}{103}{114}{1.9}{fill=white,draw=black!72,line width=.5pt}
\SRbar{-4.4}{190}{201}{2.5}{fill=black!75}
\SRbar{-4.4}{246}{257}{1.9}{starpInbound}
\SRbar{-4.4}{359}{370}{1.9}{starpDepot}
\foreach \SRx/\SRlabel in {
  68/Wait,118/Empty movement,205/Push,
  261/Inbound train or dwell,374/Depot return}{
  \node[anchor=west,inner sep=0pt,font=\scriptsize]
    at (\SRx,-4.4) {\SRlabel};
}
\end{tikzpicture}%
}
\caption{Locomotive duties and track-circuit occupation under BA and DP
on Yard-R1. The boxes highlight the movements associated with
request~6. Both schedules use route~13 for the push. The empty approach
and return use routes~96 and~101 under BA and routes~2 and~93 under DP,
respectively. The vertical dashed lines mark the start of the push.}
\label{fig:yard_r1_request6}
\end{figure}

On Yard-R1, BA and DP differ only in assigning request 6 to locomotive 3 or locomotive 1; both then optimize service sequences and routes. \Cref{fig:yard_r1_request6} shows the empty approach and return movements associated with request~6 under BA and DP. The feasible DP schedule costs \(486\), below the BA lower bound of \(498\), so changing this assignment and reoptimizing the schedules saves at least 12 minutes relative to any BA schedule. 

Full BPC retains further assignment flexibility and attains the optimum \(468\), below the DP lower bound. Locomotive operating time depends on where and when successive requests are served, including the repositioning and waiting needed to connect them. Task-by-task assignment or priority rules can therefore overlook how a local decision affects later connections and shared-resource use.

\begin{table}[htbp!]
\centering
\small
\caption{Effects of fixed task assignments and priorities}
\label{tab:integrated_planning_value}
\begin{threeparttable}
\begin{tabular}{@{}llcrrrr@{}}
\toprule
Case & Planning policy & Status & UB & LB & Observed loss (\%) & Minimum loss (\%) \\
\midrule
Yard-R1 & Full BPC & Certified & 468 & 468.00 & -- & -- \\
Yard-R1 & BA & Time limit & 527 & 498.00 & 12.61 & 6.41 \\
Yard-R1 & DP & Time limit & 486 & 479.45 & 3.85 & 2.45 \\
\midrule
Yard-D1 & Full BPC & Certified & 348 & 348.00 & -- & -- \\
Yard-D1 & BA & Certified & 445 & 445.00 & 27.87 & 27.87 \\
Yard-D1 & DP & Time limit & 375 & 362.00 & 7.76 & 4.02 \\
\bottomrule
\end{tabular}
\begin{tablenotes}[flushleft]
\footnotesize
\item[] \textit{Note:} Losses are relative to the Full BPC optimum, using the policy UB (observed) or LB (minimum).
\end{tablenotes}
\end{threeparttable}
\end{table}

In \Cref{tab:integrated_planning_value}, the UB measures the quality of the best feasible schedule found under each policy, with smaller values indicating better schedules. The minimum loss gives a certified lower bound on the percentage increase in operating time caused by fixing assignments or service priorities. The UB and LB in each row refer to the optimum under the corresponding planning policy. A policy LB above the Full BPC UB therefore certifies that even the optimal schedule under that policy incurs a positive loss relative to integrated optimization.

\paragraph{Complementary objectives.}

On Yard-D1, we also compare the three planning policies under
the non-service-time and completion-deviation objectives.
\Cref{tab:complementary_objectives} reports the best available
feasible objective value and valid lower bound for each policy.

The non-service-time objective measures empty movements to the
first request and between requests, explicitly modeled waiting
after duty entry, and required return-to-waiting movements.
It excludes request service, initial idle time before the first
duty-related movement, and post-completion idle time.
Full BPC and BA both obtain a feasible value of \(74\), while
the DP lower bound is \(108.72\). Using unrounded bounds, DP
therefore incurs a loss of at least \(34.7182\) min relative
to Full BPC.

The completion-deviation objective sums each request's positive
deviation from its planned latest completion time with equal
weights. The same maximum-delay constraints remain in force.
Full BPC and BA both obtain a feasible value of \(27\), while
the DP lower bound is \(60.15\). The unrounded bounds certify
a loss of at least \(33.1539\) min under DP relative to Full BPC.
The bounds place BA's optimum loss in \([0,6]\) min under the
non-service-time objective and in \([0,14]\) min under the
completion-deviation objective. The corresponding upper bounds
on the DP losses are \(46\) and \(94\) min, respectively.

\begin{table}[htbp!]
\centering
\small
\caption{Policy comparison on Yard-D1 under the complementary objectives}
\label{tab:complementary_objectives}
\begin{threeparttable}
\setlength{\tabcolsep}{3pt}
\begin{tabular*}{\textwidth}
{@{\extracolsep{\fill}}lcrrrcrrr@{}}
\toprule
 & \multicolumn{4}{c}{Non-service time}
 & \multicolumn{4}{c}{Completion deviation} \\
\cmidrule(lr){2-5}
\cmidrule(lr){6-9}
Planning policy
 & Status & UB & LB & Gap (\%)
 & Status & UB & LB & Gap (\%) \\
\midrule
Full BPC
 & Time limit & 74.00  & 68.00  & 8.11
 & Time limit & 27.00  & 13.00  & 51.85 \\
BA
 & Time limit & 74.00  & 69.00  & 6.76
 & Time limit & 27.00  & 14.92  & 44.73 \\
DP
 & Time limit & 114.00 & 108.72 & 4.63
 & Time limit & 107.00 & 60.15  & 43.78 \\
\bottomrule
\end{tabular*}
\begin{tablenotes}[flushleft]
\footnotesize
\item[] \textit{Note:}
UB and LB are in minutes and displayed to two decimal places.
Gaps and policy losses are calculated from unrounded bounds.
\end{tablenotes}
\end{threeparttable}
\end{table}

\FloatBarrier
\subsection{Computational role of the algorithmic components}
\label{subsec:algorithmic_components_results}

\subsubsection{Pricing effort}
\label{subsec:pricing_pruning_results}

On Yard-R1 and Yard-D1, pricing accounts for about 70\% of elapsed time (\Cref{tab:pricing_workload}). To assess the contribution of continuation pruning and future-occupation dominance, we replay the fixed states of all 33 calls in which the full oracle completed full-domain pricing and certified the absence of negative reduced-cost schedules: 18 from Yard-R1 and 15 from Yard-D1. Each state is held fixed while either continuation pruning or the combined future-occupation dominance rule is disabled. For these replays, all variants use the same interruption threshold of 100{,}000 labels per locomotive block; the reported label counts are summed across blocks and calls.

\begin{table}[htbp!]
\centering
\small
\setlength{\tabcolsep}{4pt}
\renewcommand{\arraystretch}{1.10}
\caption{Pricing workload in the full BPC runs}
\label{tab:pricing_workload}
\begin{tabular*}{\linewidth}{@{\extracolsep{\fill}}lrrrrrrr@{}}
\toprule
& & & \multicolumn{4}{c}{Time (s)} & \\
\cmidrule(lr){4-7}
Case & Optimum & Nodes & Total & Pricing & Master & Cut separation
& Pricing share (\%) \\
\midrule
Yard-R1 & 468 & 35 & 5310.93 & 3729.93 & 19.38 & 88.02 & 70.23 \\
Yard-D1 & 348 & 31 & 3771.58 & 2601.70 & 13.14 & 131.50 & 68.98 \\
\bottomrule
\end{tabular*}
\end{table}

\begin{table}[htbp!]
\centering
\small
{
\setlength{\tabcolsep}{3pt}
\begin{threeparttable}
\caption{Ablation of the exact pricing oracle}
\label{tab:pricing_replay_ablation}
\begin{tabular}{@{}llrrrrrr@{}}
\toprule
Case & Variant & Calls & Time (s) & Time/full & Labels & Labels/full & Cap hits \\
\midrule
Yard-R1 & Full oracle & 18 & 236.77 & 1.00 & 56{,}846 & 1.00 & 0/18 \\
Yard-R1 & No continuation pruning & 18 & 191.74 & 0.81 & 58{,}376 & 1.03 & 0/18 \\
Yard-R1 & No future-occupation dominance & 18 & 447.04 & 1.89 & 3{,}604{,}683 & 63.41 & 18/18 \\
\midrule
Yard-D1 & Full oracle & 15 & 403.18 & 1.00 & 1{,}454 & 1.00 & 0/15 \\
Yard-D1 & No continuation pruning & 15 & 410.93 & 1.02 & 1{,}504 & 1.03 & 0/15 \\
Yard-D1 & No future-occupation dominance & 15 & 607.97 & 1.51 & 1{,}383{,}552 & 951.55 & 13/15 \\
\bottomrule
\end{tabular}
\end{threeparttable}
}
\end{table}

Without future-occupation dominance, 31 of 33 calls reach the label cap, while the full oracle completes all calls (\Cref{tab:pricing_replay_ablation}). The large increase in recorded labels identifies dominance as the main control on label growth in these states. Continuation pruning changes label counts only slightly and has mixed runtime effects. For capped pricing calls, the reported times and label counts measure work up to interruption.

\subsubsection{Tree-search effort}
\label{subsec:cut_management_results}
\label{subsec:pricing_bound_certificate_results}
\label{subsec:branching_selection_results}

The tree-search ablations compare cut separation, Lagrangian-bound fathoming, and branching candidate selection. The cut ablation removes rounded resource cuts and node-local path-clique rows. The bound ablation disables Lagrangian-bound fathoming, leaving node pruning to fully priced RMP bounds. Both ablations certify the same optima as Full BPC, which processes fewer nodes and reaches certification sooner in both cases (\Cref{tab:cut_feedback_effect,tab:pricing_bound_certificate_effect}). The Lagrangian bound permits earlier node pruning once every pricing block has been validated, without requiring the elimination of all negative reduced-cost columns (Section~\ref{subsubsec:pricing_acceleration}).

\begin{table}[htbp!]
\centering
\small
\caption{Effect of conflict-guided cut separation}
\label{tab:cut_feedback_effect}
\begin{tabular}{@{}llrrrrrrr@{}}
\toprule
Case & Variant & Status & UB & LB & Gap (\%) & Nodes & Cuts & Time (s) \\
\midrule
Yard-R1 & Full BPC & Certified & 468 & 468 & 0.00 & 35 & 103 & 5310.93 \\
Yard-R1 & No conflict-guided cuts & Certified & 468 & 468 & 0.00 & 51 & 0 & 10463.84 \\
\midrule
Yard-D1 & Full BPC & Certified & 348 & 348 & 0.00 & 31 & 130 & 3771.58 \\
Yard-D1 & No conflict-guided cuts & Certified & 348 & 348 & 0.00 & 89 & 0 & 6096.41 \\
\bottomrule
\end{tabular}
\end{table}

\begin{table}[htbp!]
\centering
\small
\caption{Effect of Lagrangian-bound node fathoming}
\label{tab:pricing_bound_certificate_effect}
\begin{tabular}{@{}llrrrrrr@{}}
\toprule
Case & Variant & Status & UB & LB & Gap (\%) & Nodes & Time (s) \\
\midrule
Yard-R1 & Full BPC & Certified & 468 & 468 & 0.00 & 35 & 5310.93 \\
Yard-R1 & No Lagrangian-bound fathoming & Certified & 468 & 468 & 0.00 & 93 & 10529.01 \\
\midrule
Yard-D1 & Full BPC & Certified & 348 & 348 & 0.00 & 31 & 3771.58 \\
Yard-D1 & No Lagrangian-bound fathoming & Certified & 348 & 348 & 0.00 & 65 & 9271.04 \\
\bottomrule
\end{tabular}
\end{table}

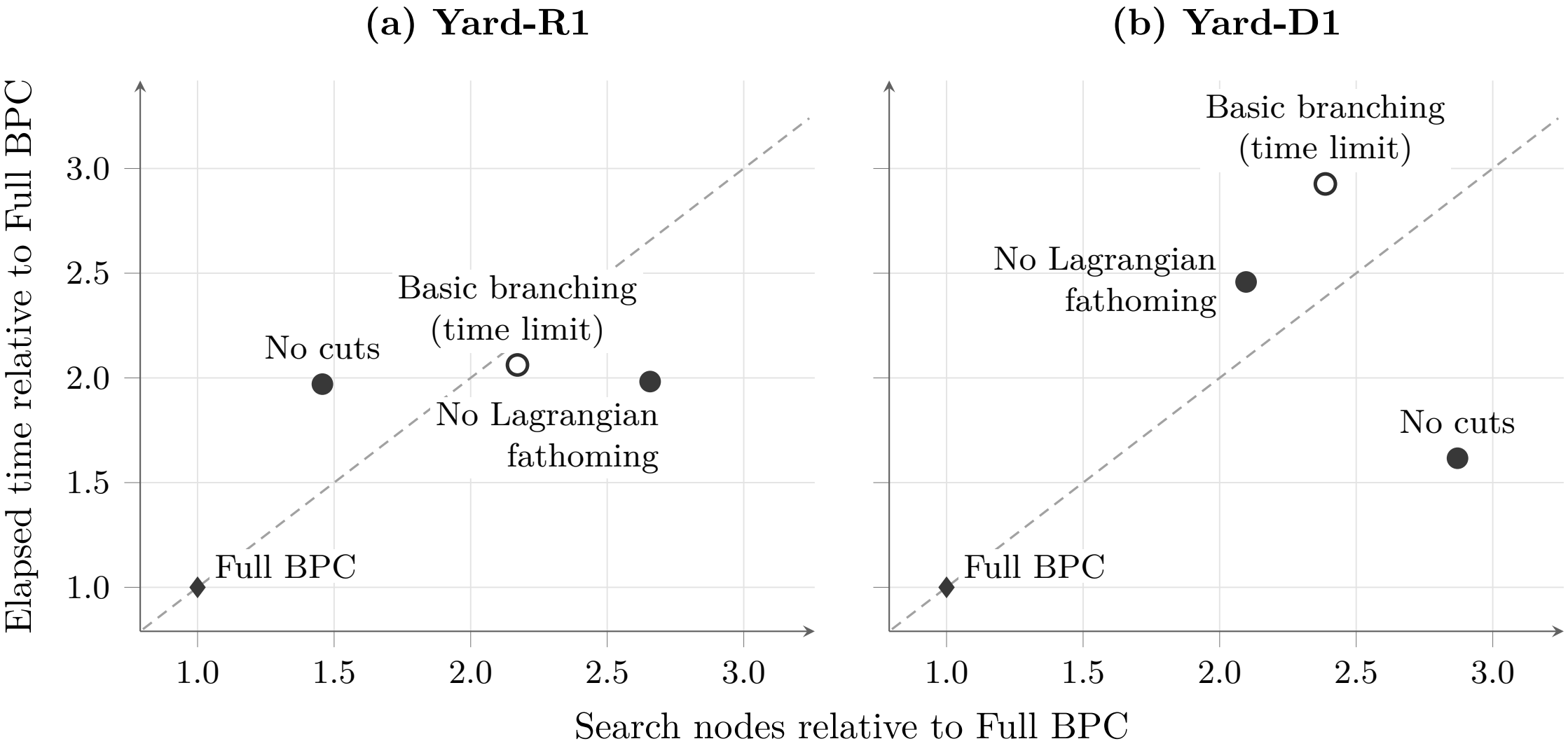
\begin{figure}[htbp!]
\centering
\begin{tikzpicture}
\newcommand{\starpAblationReference}{%
  \draw[black!37,densely dashed,line width=.6pt]
    (axis cs:.80,.80)--(axis cs:3.24,3.24);
  \addplot[only marks,mark=diamond*,mark size=2.6pt,
    mark options={draw=black!78,fill=black!78}] coordinates {(1,1)};
  \node[anchor=south west,font=\footnotesize,xshift=3pt,yshift=1pt,fill=white,inner sep=1.4pt]
    at (axis cs:1,1) {Full BPC};}
\begin{groupplot}[
  group style={group size=2 by 1,horizontal sep=20pt},
  width=.40\linewidth,height=5.2cm,scale only axis,
  xmin=.79,xmax=3.26,ymin=.79,ymax=3.42,
  axis lines=left,axis line style={black!62},clip=false,
  tick align=outside,tick style={black!52},
  xtick={1,1.5,2,2.5,3},ytick={1,1.5,2,2.5,3},
  xticklabels={1.0,1.5,2.0,2.5,3.0},
  yticklabels={1.0,1.5,2.0,2.5,3.0},
  tick label style={font=\footnotesize},label style={font=\small},
  title style={font=\small\bfseries},
  xmajorgrids,ymajorgrids,grid style={draw=black!11,line width=.35pt}
]
\nextgroupplot[title={(a) Yard-R1},ylabel={Elapsed time relative to Full BPC}]
\starpAblationReference
\addplot[only marks,mark=*,mark size=2.7pt,
  mark options={draw=black!78,fill=black!78}]
  coordinates {(1.457143,1.970246) (2.657143,1.982517)};
\addplot[only marks,mark=*,mark size=2.7pt,
  mark options={draw=black!82,fill=white,line width=.95pt}]
  coordinates {(2.171429,2.061860)};
\node[anchor=south,font=\footnotesize,yshift=3pt]
  at (axis cs:1.457143,1.970246) {No cuts};
\node[anchor=north east,font=\footnotesize,align=right,xshift=4pt,yshift=-4pt,fill=white,inner sep=1.4pt]
  at (axis cs:2.657143,1.982517) {No Lagrangian\\fathoming};
\node[anchor=south,font=\footnotesize,align=center,yshift=3pt,fill=white,inner sep=1.4pt]
  at (axis cs:2.171429,2.061860) {Basic branching\\(time limit)};

\nextgroupplot[title={(b) Yard-D1},yticklabels=\empty]
\starpAblationReference
\addplot[only marks,mark=*,mark size=2.7pt,
  mark options={draw=black!78,fill=black!78}]
  coordinates {(2.870968,1.616408) (2.096774,2.458131)};
\addplot[only marks,mark=*,mark size=2.7pt,
  mark options={draw=black!82,fill=white,line width=.95pt}]
  coordinates {(2.387097,2.926208)};
\node[anchor=south,font=\footnotesize,yshift=3pt]
  at (axis cs:2.870968,1.616408) {No cuts};
\node[anchor=east,font=\footnotesize,align=right,xshift=-4pt]
  at (axis cs:2.096774,2.458131) {No Lagrangian\\fathoming};
\node[anchor=south,font=\footnotesize,align=center,yshift=3pt,fill=white,inner sep=1.4pt]
  at (axis cs:2.387097,2.926208) {Basic branching\\(time limit)};
\end{groupplot}
\node[anchor=north,font=\small]
  at ($(group c1r1.south west)!.5!(group c2r1.south east)+(0,-18pt)$)
  {Search nodes relative to Full BPC};
\end{tikzpicture}
\caption{Search nodes and elapsed time at termination for the three
tree-search ablations, each normalized by the corresponding Full BPC
result on the same yard instance. The dashed diagonal marks equal
node-count and time ratios. Filled markers denote certified optimality.
Basic branching reaches the time limit in both instances (open
markers), with final gaps of \(1.85\%\) on Yard-R1 and \(0.72\%\) on
Yard-D1.}
\label{fig:algorithmic_ablation_summary}
\end{figure}

The branching ablation removes dual-aware candidate ranking and the shallow restricted-LP probe while retaining the branching hierarchy. Full BPC and basic branching both use a 10{,}800-s tree-search limit, under which Full BPC certifies both cases and basic branching leaves open nodes at the time limit (\Cref{tab:branching_selection_effect}). On Yard-D1, basic branching finds the same final incumbent earlier but terminates with a \(0.72\%\) gap. For this case, full candidate selection helps close the optimality gap rather than find the incumbent earlier. \Cref{fig:algorithmic_ablation_summary} compares the number of processed nodes and elapsed time at termination for the three tree-search ablations. Both measures are normalized by their
corresponding Full BPC values on the same instance.

\begin{table}[htbp!]
\centering
\small
\setlength{\tabcolsep}{2.5pt}
\renewcommand{\arraystretch}{1.10}
\caption{Effect of branching candidate selection.}
\label{tab:branching_selection_effect}
\begin{threeparttable}
\begin{tabular*}{\linewidth}{@{\extracolsep{\fill}}lllrrrrrrr@{}}
\toprule
& & & \multicolumn{2}{c}{Best incumbent}
& \multicolumn{5}{c}{At termination} \\
\cmidrule(lr){4-5}\cmidrule(lr){6-10}
Case & Variant & Status & Value & Time (s)
& LB & Gap (\%) & Open nodes & Nodes & Time (s) \\
\midrule
\multirow{2}{*}{Yard-R1}
& Full BPC        & Certified  & 468 & 3719.03 & 468.00 & 0.00 &  0 & 35 &  5310.93 \\
& Basic branching & Time limit & 472 & 9483.42 & 463.25 & 1.85 & 45 & 76 & 10950.39 \\
\addlinespace
\multirow{2}{*}{Yard-D1}
& Full BPC        & Certified  & 348 &  568.03 & 348.00 & 0.00 &  0 & 31 &  3771.58 \\
& Basic branching & Time limit & 348 &  227.96 & 345.50 & 0.72 & 41 & 74 & 11036.42 \\
\bottomrule
\end{tabular*}
\begin{tablenotes}[flushleft]
\footnotesize
\item[] \textit{Note:} Incumbent time is the elapsed time to the best solution.
Open nodes are the nodes remaining in the search queue at termination.
\end{tablenotes}
\end{threeparttable}
\end{table}

On Yard-R1, the variants without cuts and without Lagrangian-bound fathoming both take about twice the Full BPC time to certify optimality, processing 51 and 93 nodes, respectively. On Yard-D1, the variant without cuts processes more nodes than the variant without Lagrangian-bound fathoming (89 versus 65) and certifies optimality sooner (6{,}096.41 versus 9{,}271.04~s).

\FloatBarrier

\section{Conclusion and future directions}
\label{sec:conclusion}

This paper has studied STARP, which jointly optimizes compatible locomotive--request assignments, service sequences, and microscopic routing and timing. We develop equivalent arc-based and schedule-column formulations that represent executable locomotive duties and their circuit--time occupation. 
The resulting schedules give dispatchers a conflict-free movement
plan for carrying out the shunting tasks specified in the stage plan.

Across four operating-time comparisons, the tested
fixed-assignment and service-priority policies incur certified minimum losses ranging from \(2.45\%\) to \(27.87\%\) relative to integrated optimization, with routing and timing optimized under each policy. The bounds also certify positive losses for dispatcher priority
under both additional objectives.

BPC constructs complete locomotive duties by label setting and uses violated path cliques to guide the construction of rounded resource cuts. Its dominance conditions preserve improving continuations by accounting for residual circuit locking and the occupation history that affects cut-related reduced costs. Exact pricing supplies the certificates needed for valid node lower bounds.
Across the 33 replayed no-column exact-pricing calls, the full oracle completes every call, whereas removing the combined dominance rule causes 31 label-cap interruptions. In the ablations on Yard-R1 and Yard-D1, Full BPC reaches certification sooner than the variants without cuts or Lagrangian-bound fathoming, while basic branching leaves positive gaps at termination. BPC finds optimal solutions on all nine instances for which the arc-based MIP proves optimality. On Yard-F1, both methods reach the time limit, and BPC finds a lower-cost feasible schedule.

Future work will adapt the schedule-based framework to conventional passenger railway stations and the train unit shunting problem. This extension will link platform allocation in passenger stations and train-unit matching and parking in shunting yards to microscopic routing under interlocking constraints.
We will also investigate a Benders-type decomposition in which the master problem selects locomotive--request assignments and service sequences, and the subproblem determines microscopic routes and movement times. The subproblem would provide feasibility cuts when the master decisions admit no feasible routing, and operating-cost bounds for feasible plans.

\section*{CRediT authorship contribution statement}
\textbf{Peiran Han:} Methodology, Software, Investigation, Writing -- original draft.
\textbf{Lingyun Meng:} Conceptualization, Supervision, Funding acquisition, Resources, Writing -- review \& editing.
\textbf{Xiaojie Luan:} Methodology, Conceptualization, Validation, Writing -- review \& editing.
\textbf{\mbox{Jianrui} Miao:} Conceptualization, Supervision, Writing -- review \& editing.
\textbf{Zhengwen Liao:} Conceptualization, Validation, Writing -- review \& editing.
\textbf{Ranfei Zheng:} Formal analysis, Visualization.
\textbf{Andrea D'Ariano:} Writing -- review \& editing.

\section*{Declaration of competing interest}
The authors declare that they have no known competing financial interests or personal relationships that could have appeared to influence the work reported in this paper.

\section*{Declaration of generative AI and AI-assisted technologies in the manuscript preparation process}
During manuscript preparation, the authors used OpenAI Codex to assist with translation and language editing. The authors reviewed and edited the resulting text and take full responsibility for the published article.

\section*{Acknowledgment}
This work is supported by the Beijing Municipal Education Commission on the Beijing Outstanding Young Scientist Program, China (No. JWZQ20240101011), Fundamental and Interdisciplinary Disciplines Breakthrough Plan of the Ministry of Education of China (No. O25B05100010), and National Natural Science Foundation of China (No. U2368211, U2568221, 52402378, U2568218).

\clearpage
\appendix
\section{Notation for the arc-based formulation}
\label{app:m1_details}

This appendix summarizes the notation used by the arc-based MIP formulation M1.
\mipnotationtable

\section{Supplementary notation and root construction}
\label{app:algorithmic_details}
Table~\ref{tab:alg_notation} summarizes the additional algorithmic notation. The root construction is given in Algorithm~\ref{alg:root_incumbent}.
\algorithmnotationtable
\rootincumbentalgorithm
\FloatBarrier

\clearpage
\bibliographystyle{elsarticle-harv}
\bibliography{ref}

\end{document}